\documentclass[aap,preprint]{imsart}

\RequirePackage{amsthm,amsmath,amsfonts,amssymb}
\RequirePackage{mathtools}
\RequirePackage[numbers,sort&compress]{natbib}
\RequirePackage{booktabs,array,tabularx}
\RequirePackage[shortlabels]{enumitem}
\RequirePackage{needspace}
\RequirePackage{tikz}
\usetikzlibrary{arrows.meta,positioning,calc,decorations.pathreplacing}
\RequirePackage{pgfplots}
\pgfplotsset{compat=1.18}
\RequirePackage{url}
\RequirePackage[colorlinks,citecolor=blue,urlcolor=blue,linkcolor=blue]{hyperref}
\RequirePackage[capitalize,nameinlink]{cleveref}

\startlocaldefs
\numberwithin{equation}{section}
\theoremstyle{plain}
\newtheorem{theorem}{Theorem}[section]
\newtheorem{proposition}[theorem]{Proposition}
\newtheorem{lemma}[theorem]{Lemma}
\newtheorem{corollary}[theorem]{Corollary}
\theoremstyle{definition}
\newtheorem{definition}[theorem]{Definition}
\newtheorem{example}[theorem]{Example}
\theoremstyle{definition}
\newtheorem{remark}[theorem]{Remark}
\crefname{equation}{}{}
\Crefname{equation}{Equation}{Equations}

\newcommand{\R}{\mathbb{R}}
\newcommand{\N}{\mathbb{N}}
\newcommand{\Z}{\mathbb{Z}}
\newcommand{\Q}{\mathbb{Q}}
\newcommand{\E}{\mathbb{E}}
\renewcommand{\P}{\mathbb{P}}
\newcommand{\one}{\mathbf{1}}
\newcommand{\dd}{\mathrm{d}}
\newcommand{\sat}{\operatorname{sat}}
\newcommand{\clip}{\operatorname{clip}}

\newcommand{\sgn}{\operatorname{sgn}}
\newcommand{\inv}{\mathcal{I}}
\newcommand{\pulse}{\mathcal{P}}
\newcommand{\Dom}{\mathcal{D}}
\newcommand{\Core}{\mathcal{C}}
\newcommand{\M}{\mathsf{M}}
\newcommand{\Tm}{\mathsf{T}}
\newcommand{\sym}[1]{\mathtt{#1}}
\newcommand{\halts}{\mathord{\downarrow}}
\newcommand{\nhalts}{\mathord{\uparrow}}
\makeatletter
\g@addto@macro\UrlBreaks{\do\_\do\.}
\renewcommand\nocontentsline{%
  \let\@@addcontentsline\addcontentsline
  \def\addcontentsline##1##2##3{\let\addcontentsline\@@addcontentsline}%
}
\makeatother
\DeclareUrlCommand\lean{\urlstyle{tt}}
\allowdisplaybreaks[2]
\AtBeginDocument{\lefthyphenmin=2\righthyphenmin=3}

\endlocaldefs

\begin{document}

\begin{frontmatter}
\title{Undecidability of stationarity for signed ReLU Hawkes processes}
\runtitle{Undecidable stationarity of Hawkes processes}

\begin{aug}
\author[A]{\fnms{Boris}~\snm{Baeumer}\ead[label=e1]{boris.baeumer@otago.ac.nz}}
\author[A]{\fnms{Conor}~\snm{Kresin}\ead[label=e2]{conor.kresin@otago.ac.nz}}
\address[A]{University of Otago, Dunedin, New Zealand\printead[presep={,\ }]{e1,e2}}
\end{aug}

\begin{abstract}
We show that no algorithm can decide whether a Hawkes process with
inhibition has a stationary regime. For linear Hawkes processes with
nonnegative interactions and positive baseline rates, a spectral-radius
test decides the question; signed interactions with a rectified (ReLU)
intensity make it undecidable. At large scale, such a process follows a piecewise-linear differential
equation, which we make simulate a Turing machine. This simulation
increases the scale of the process fast enough to keep the relative
Poisson fluctuations below the geometrically increasing precision that it
needs. 
The
principal results are formalized in Lean~4.
\end{abstract}



\end{frontmatter}

\tableofcontents

\section{Introduction}
\label{sec:introduction}

When does a network of point processes that excite and inhibit one another
have a stationary regime? For purely excitatory Hawkes processes a
spectral-radius test answers the question. We show that once inhibition is
allowed, no algorithm can answer it. The reason is that at a large scale, such a process is approximately a piecewise-linear differential
equation, which can be made to simulate a Turing machine, and the
simulation can be arranged to increase the scale of the process
geometrically, which keeps the relative Poisson noise below the precision
that the simulation needs, for all time. If the simulated machine halts,
the process has an invariant probability distribution.
If it runs forever, the process escapes to infinity with positive
probability from every initial state, and hence no invariant probability exists.

Hawkes processes \citep{Hawkes1971Biometrika,Hawkes1971JRSSB} are point
processes in which past events change the rate of future events. A
multivariate model distinguishes $d$ types of events and specifies how the
rate of each type depends on the past events of every type. Such models
are used for earthquake aftershocks \citep{Ogata1988}, for order flow in
financial markets \citep{BacryMastromatteoMuzy2015}, and for the spike
trains of interacting neurons \citep{ReynaudBouretEtAl2014}; see
Galves and L{\"o}cherbach~\cite{GalvesLocherbach2013} for a related
discrete-time model of neural networks.

A basic question about such a model is whether it has a stationary
regime: is there a probability distribution of the state that the
dynamics leave unchanged? For linear Hawkes processes with excitatory
(nonnegative) kernels and positive baseline rates the answer is classical:
a stationary version with finite intensities exists if and only if the
spectral radius of the matrix of integrated kernels is less than one.
Sufficiency goes back to the cluster representation of
Hawkes and Oakes~\cite{HawkesOakes1974} and is a special case of
Br{\'e}maud and Massouli{\'e}~\cite[Theorem~7]{BremaudMassoulie1996};
necessity follows from the linear equation satisfied by the mean
intensities \citep{Hawkes1971Biometrika,Hawkes1971JRSSB}. For the unit
exponential kernels considered below, the same condition decides whether
an invariant probability exists, without any moment assumption, and for a
rational matrix it can be checked exactly by solving a system of linear
inequalities (\cref{app:linear}).

Inhibition changes the picture. Events of one type may now reduce the rate
of events of another type, and to keep rates nonnegative, one applies a
nonlinear link function to the linear predictor. A common choice is the
rectified linear (ReLU) link $u\mapsto[u]_+=\max\{u,0\}$
\citep{HansenReynaudBouretRivoirard2015,BonnetHerreraSangnier2021,
SulemRivoirardRousseau2024}. We study the following normalized model with
exponential kernels:
\begin{equation}
 \begin{gathered}
 \dd X_i(t)=-X_i(t)\,\dd t+\dd N_i(t),\\
 \lambda_i(t)=\Bigl[\,1+\sum_{j=1}^d A_{ij}X_j(t-)\Bigr]_+,
 \qquad i=1,\dots,d.
 \end{gathered}
 \label{eq:model}
\end{equation}
Here $N_i$ counts the events of type~$i$, which occur at rate
$\lambda_i(t)$, and $X_i(t)$ is an exponentially fading memory of these
events: each event of type~$i$ increases $X_i$ by one, and between events
every coordinate decays at rate one. The rational $d\times d$ matrix $A$
describes the interactions: $A_{ij}>0$ means that events of type~$j$ excite
events of type~$i$, and $A_{ij}<0$ means that they inhibit them. All decay
rates, jump sizes and baseline rates are equal to one, so only the
dimension and the interaction matrix vary across the models considered
here. Because the kernels are exponential, the memory vector
$X(t)\in\R_+^d$ is a Markov process (for one type of event and a linear
rate this observation goes back to Oakes~\cite{Oakes1975}); it is a
piecewise-deterministic Markov process in the sense of Davis~\cite{Davis1984}.
The precise construction of~\eqref{eq:model} from Poisson random measures
is given in \cref{sec:model}.

Several sufficient conditions for stability of~\eqref{eq:model} are known.
Since the ReLU link is $1$-Lipschitz, the theorem of
Br{\'e}maud and Massouli{\'e}~\cite[Theorem~7]{BremaudMassoulie1996} gives a stationary version when
$\rho(|A|)<1$, where $|A|$ is the entrywise absolute value and $\rho$ the
spectral radius. Because the link is also nondecreasing, the rates are
dominated by those of a linear process built from the positive part
$A^+$ of~$A$, and conditions involving only the excitatory interactions
suffice: see Costa et al.~\cite{CostaGrahamMarsalleTran2020} for one type of event and
Sulem, Rivoirard and Rousseau~\cite[Lemma~2.1]{SulemRivoirardRousseau2024} for networks, both for
kernels of bounded support. For~\eqref{eq:model} the condition
$\rho(A^+)<1$ suffices. Particular models with
inhibition have been analysed in detail, for example a two-population
model with exponential kernels \citep{RaadLocherbach2020} and processes
with one type of event whose kernel is a signed sum of Erlang kernels
\citep{DuarteLocherbachOst2019}. When such a condition fails, it gives no
answer. Our main result is that no algorithm settles the question for all
signed rational matrices.

To state it, write $P_t^A(x,\cdot)$ for the law at time $t$ of the
solution of~\eqref{eq:model} started from $X(0)=x\in\R_+^d$. An
\emph{invariant probability} is a probability measure $\pi$ on $\R_+^d$
such that $\pi P_t^A=\pi$ for every $t\ge 0$. No moment condition is
imposed.

\begin{theorem}\label{thm:main}
There is no algorithm that, given a positive integer $d$ and a matrix
$A\in\Q^{d\times d}$, always terminates and correctly decides whether the
Hawkes process~\eqref{eq:model} has an invariant probability.
\end{theorem}

The input consists of the dimension and the $d^2$ entries of $A$, each a
fraction of integers. The dimension is part of the input, and the
dimensions produced by our reduction grow with the program being encoded;
we do not show undecidability in any fixed dimension. The theorem concerns
exact answers on all inputs. It leaves room for sufficient conditions, for
exact criteria on restricted classes such as the linear case $A\ge0$, and
for procedures that answer correctly on many inputs. It is a statement
about the specified model, not about classifying an observed sequence of
events. An invariant probability gives a stationary process when it is
used as the initial distribution; uniqueness and convergence to
equilibrium are separate questions, which we do not address. Finite-time
non-explosion holds for every matrix in this class.

We prove somewhat more (\cref{cor:main}): the same holds for invariant
probabilities with finite first or second moment, and the set of matrices
for which \emph{no} invariant probability exists is not even
semidecidable. Thus no algorithm can eventually certify the absence of an
invariant probability for every matrix where it is absent, while never
giving a false certificate.

The proof reduces the halting problem to this question. The main
probabilistic difficulty is to keep an encoded computation valid for an
infinite time under Poisson fluctuations, although the precision that the
encoding needs increases geometrically with the number of simulated steps.
The construction compensates by letting the scale of the process grow,
which reduces its relative fluctuations; \cref{sec:toy} shows the
mechanism in a toy model, and \cref{prop:survival} is the general
estimate. The deterministic problem of global attractivity of the
associated fluid equation is also undecidable, but there is an algorithm
that eventually certifies every globally attractive input, so that problem
is $\Sigma^0_1$-complete (\cref{thm:fluid}). Whether the stochastic
problem is semidecidable is open. The principal results have formal
proofs in Lean~4 (\cref{sec:intro-formal}).

\subsection{How the proof works}
\label{sec:idea}

The halting problem asks whether a program eventually stops; even for a
fixed input, no algorithm answers this question for every program
\citep{Turing1937}. We reduce that problem to the question of \cref{thm:main}.
From a program $c$ we construct a matrix $A_c$ by an explicit procedure
that always terminates, without knowing whether $c$ halts. The matrix
satisfies
\[
 c \text{ halts on input } 0 \quad\Longleftrightarrow\quad
 \text{the Hawkes process with matrix } A_c \text{ has an invariant probability.}
\]
An algorithm deciding whether an invariant probability exists would
therefore decide the halting problem.

\begin{figure}[t]
\centering
\begin{tikzpicture}[
  box/.style={draw, rounded corners=2pt, align=center, font=\small,
              inner sep=4pt, text width=#1, minimum height=1.0cm},
  box/.default=4.2cm,
  arr/.style={-{Stealth[length=2.2mm]}, thick},
  lab/.style={font=\footnotesize, inner sep=1.5pt}]
\node[box=2.3cm] (prog) at (0,0) {program $c$};
\node[box=4.2cm] (tm) at (4.4,0)
  {Turing machine $\Tm_c$, mortal\\ if and only if $c$ halts};
\node[box=4.8cm] (mat) at (10.1,0)
  {matrix $A_c$ and fluid equation\\ $\dot x=-x+[A_cx]_+$};
\node[box=5.35cm, minimum height=1.45cm] (h1) at (3.4,-2.3)
  {\textbf{$c$ halts:} every solution of the\\ fluid equation converges to $0$};
\node[box=5.35cm, minimum height=1.45cm] (n1) at (10.1,-2.3)
  {\textbf{$c$ does not halt:} a solution\\ performs an infinite computation\\
   from a finite configuration and grows};
\node[box=5.35cm, minimum height=1.45cm] (h2) at (3.4,-4.6)
  {invariant probability with\\ finite second moment};
\node[box=5.35cm, minimum height=1.45cm] (n2) at (10.1,-4.6)
  {escape to infinity with positive\\ probability from every state;\\
   no invariant probability};
\draw[arr] (prog) -- node[lab, above]{\S\ref{sec:machines}} (tm);
\draw[arr] (tm) -- node[lab, above]{\S\ref{sec:flows}} (mat);
\draw[arr] (mat.south) -- node[lab, right]{\S\ref{sec:flows}} (n1.north);
\draw[arr] (mat.south) ++(0,-0.4) -| (h1.north);
\draw[arr] (h1) -- node[lab, right]{\S\ref{sec:stable}} (h2);
\draw[arr] (n1) -- node[lab, right]{\S\S\ref{sec:survival}, \ref{sec:unstable}} (n2);
\end{tikzpicture}
\caption{Structure of the reduction. The matrix $A_c$ is computed from $c$
before anything is known about the behaviour of $c$.}
\label{fig:pipeline}
\end{figure}
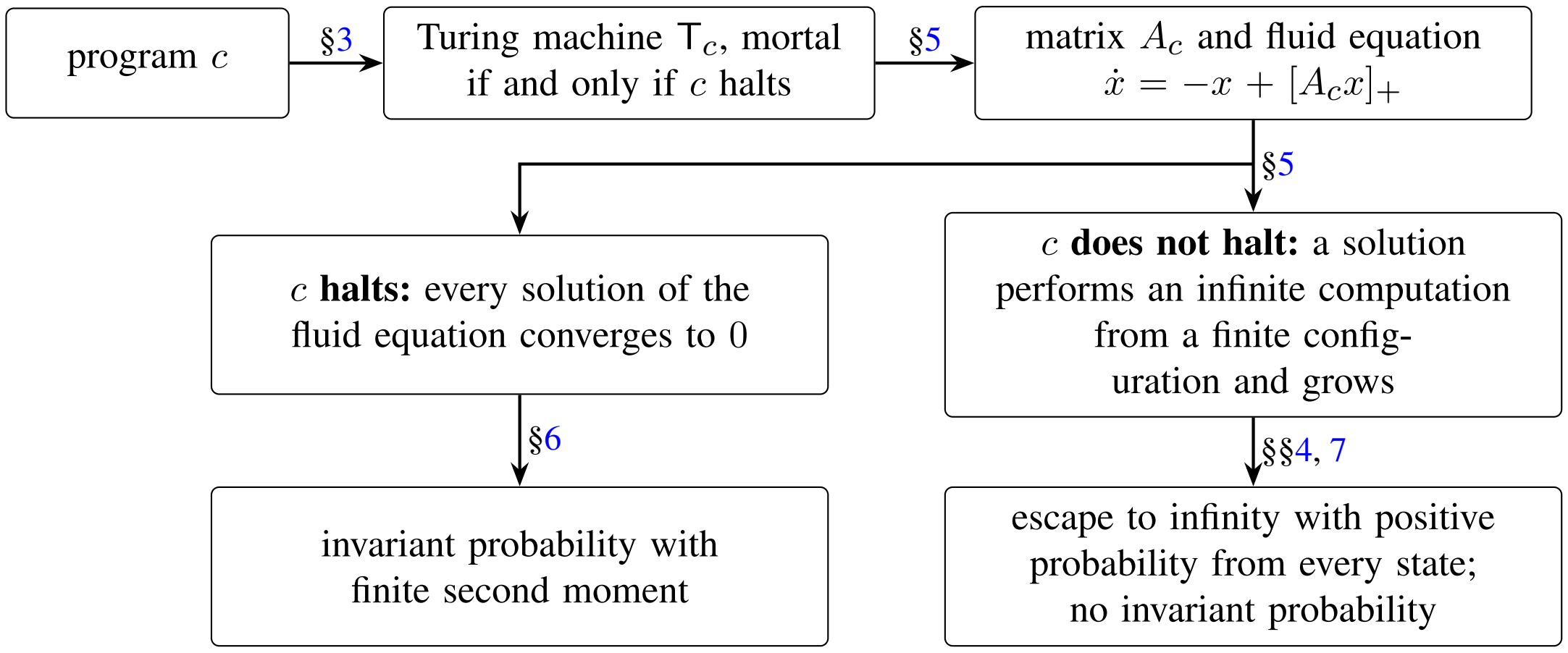

Two facts carry the proof. First, at large scale the process is a small
perturbation of the homogeneous equation $\dot x=-x+[Ax]_+$, and equations
of this form can simulate Turing machines. Second, the simulation can be
made to multiply the scale by a fixed factor at every step, and this
shrinks the relative noise faster than the precision required by the
simulation grows. The rest of the construction makes these two facts hold
for a single matrix, chosen before it is known whether the program halts,
and from every initial state. It has four stages (\cref{fig:pipeline}).

\begin{enumerate}[1.]
\item \emph{A machine that is mortal exactly when $c$ halts}
 (\cref{sec:machines}). A Turing machine is \emph{mortal} if it halts from
 every configuration, that is, from every control state and every
 bi-infinite tape. We construct a machine $\Tm_c$ that is mortal if
 $c$ halts, and that has an infinite run from a tape with only finitely
 many nonblank cells if $c$ does not halt.
\item \emph{A ReLU flow that simulates the machine}
 (\cref{sec:flows}). When $\|X\|$ is large, the baseline $1$ in the rate
 of~\eqref{eq:model} is negligible and the process follows the
 \emph{fluid equation} $\dot x=-x+[Ax]_+$. We construct $A_c$ so that
 this equation simulates $\Tm_c$: a built-in oscillator acts as a clock,
 and each clock period implements a step on a numerical encoding of its
 configuration. A growing coordinate supplies the scale, so the
 normalized variables describe the computation. Additional coordinates
 measure violations of the conditions for valid simulation and suppress
 growth when those violations persist. A trajectory that never enters
 the resulting decay region has normalized error tending to zero. Its
 limit set contains a solution with zero error that is defined for all
 positive and negative times and encodes an infinite computation. Such a
 computation is impossible for a mortal
 machine. Hence, if $\Tm_c$ is mortal, every solution of the
 fluid equation converges to zero; if $\Tm_c$ has an infinite run, some
 solution grows exponentially.
\item \emph{Halting gives an invariant probability} (\cref{sec:stable}).
 If every fluid solution converges to zero, the Hawkes process has an
 invariant probability. This is a version of the fluid-limit approach to
 stability of stochastic networks
 \citep{RybkoStolyar1992,Dai1995,Stolyar1995}.
\item \emph{Non-halting excludes every invariant probability}
 (\cref{sec:survival,sec:unstable}). The encoded infinite computation,
 started in a suitable neighbourhood at sufficiently large scale,
 remains valid under Poisson fluctuations forever with positive
 probability, and the process then escapes to infinity. From every
 initial state there is positive probability of reaching such a
 neighbourhood. This gives positive escape probability from every state,
 which excludes every invariant probability, including those without
 finite moments.
\end{enumerate}

Two features of the problem shape the whole construction.

\paragraph{Every initial state must be controlled} On the halting side we
need \emph{every} solution of the fluid equation to converge to zero, not
only those that start from a carefully prepared encoding of an input. A
state of the flow may encode a corrupted tape, a machine stopped in the
middle of an instruction, or a clock that has stalled. This is why we work
with mortality, which concerns all configurations, rather than with
halting from a single input. The additional coordinates of the flow
ensure that a trajectory which does not decay would yield an infinite
valid computation through the limit-set argument above. Mortality requires more than simulation from a
specified input:
on an arbitrary tape, a simulator that searches for a delimiter may never
find one and run forever without simulating anything. We avoid such runs
with the recursive searches of Hooper~\cite{Hooper1966}.

\paragraph{An infinite computation must tolerate perturbations} On the
non-halting side, the encoded computation must remain valid under random
perturbations forever. Encoding an arbitrary infinite tape may require
infinitely many prescribed digits, and then no open set of nearby numbers
describes the same computation. Our source family instead supplies
an infinite run from a tape with only finitely many nonblank cells. Such a
run has a family of encodings with parameters in an open set. Finiteness
of the tape is a substantive requirement: Jeandel~\cite{Jeandel2012} constructed a Turing machine that runs
forever from some configuration but halts from every computable one. Even
from a finite configuration the encoding becomes more delicate as the
computation proceeds: after $n$ steps the encoded tape tolerates relative
errors of order $B^{-n}$ only, where $B$ is the base of the encoding. An
error of relative size $e$ made at step $n$ is equivalent to an error of
up to $B^ne$ in the initial data of the run, and nothing in the dynamics
corrects such a change in the encoding parameters. The Poisson
fluctuations over one step have a conditional second-moment bound of order
$1/R$ at scale $R$, so at a fixed scale our error estimate stops being
useful after roughly $\frac12\log_BR$ steps. We therefore let the scale
grow. The construction makes it increase by at least a factor
$\gamma>B^2$ per simulated step, so that the $n$th step is carried out at
scale $R_n\ge R_0\gamma^n$, and the errors accumulated in the initial data
are governed by the convergent series
\[
 \sum_{n\ge0}B^nR_n^{-1/2}\ \le\ R_0^{-1/2}\sum_{n\ge0}\Bigl(\frac
 B{\sqrt\gamma}\Bigr)^n=\frac{R_0^{-1/2}}{1-B/\sqrt\gamma},
\]
which is small when $R_0$ is large. Errors in the auxiliary coordinates
also enter the computation. Those that affect the encoding must contract
fast enough for the same weighted sum to converge; the others need weaker
contraction, or only bounded accumulated changes. \Cref{prop:survival}
states these requirements. Its proof bounds a stopped sum of errors that
includes the error of the first cycle that might fail, and it obtains the
moment bound before restricting to the event that this sum is small, so
the argument is not circular. It requires no independence between the
errors of different cycles.

\subsection{Related work}
\label{sec:related}

\paragraph{Undecidability in stochastic networks} Gamarnik~\cite{Gamarnik2002}
proved that stability of constrained homogeneous random walks in the
nonnegative orthant is undecidable, already for deterministic transitions,
and for queueing networks under generalized priority policies; he also
showed that fluid limits cannot be computed in general, since it is
undecidable whether a fluid limit vanishes at a given time
\citep[Theorem~7]{Gamarnik2002}. Gamarnik and Katz~\cite{GamarnikKatz2009} proved that
stability from a given initial state is undecidable for multiclass
queueing networks with deterministic interarrival and service times under
nonpreemptive static buffer priority policies. These works
address the question we address here: how far can exact algorithms go in
classifying the long-run behaviour of a stochastic network? Their
constructions use the dynamics available in random walks and queueing
networks, and do not apply to Hawkes processes, in which all coordinates
decay at the same rate, every event has unit size, and the only control
over the dynamics is through the signs and sizes of the interaction
coefficients. Our proof follows the same broad strategy, namely to embed a
computation in a fluid model and to show that the stochastic system
inherits the required behaviour of the fluid model. For the present
model, this requires a rational matrix construction, a proof covering all
initial states, and control of the Poisson fluctuations over an
infinite time horizon.

\paragraph{Fluid models} That stability of a fluid model implies
stability of the underlying stochastic network goes back to
Rybko and Stolyar~\cite{RybkoStolyar1992}, Dai~\cite{Dai1995} and Stolyar~\cite{Stolyar1995}; see
Bramson~\cite{Bramson2008} for an account. Conversely, divergence of fluid
solutions implies instability under suitable conditions
\citep{Meyn1995,Dai1996}. \Cref{prop:stable} is a version of the first
implication for~\eqref{eq:model}. \Cref{thm:unstable} is a strong form of
the second for the matrices we construct: we show escape from every
initial state, which is what excludes \emph{every} invariant probability.

\paragraph{Computation by dynamical systems} That dynamical systems with
simple laws of motion can simulate Turing machines is well known: see
Moore~\cite{Moore1990,Moore1991} for piecewise-linear and smooth maps of the
plane and smooth flows in three dimensions,
Koiran, Cosnard and Garzon~\cite{KoiranCosnardGarzon1994} for piecewise-linear maps in dimension two,
Siegelmann and Sontag~\cite{SiegelmannSontag1995} for recurrent neural networks with
saturated-linear activation and rational weights, and
Branicky~\cite{Branicky1995}, Asarin, Maler and Pnueli~\cite{AsarinMalerPnueli1995} and
Gra{\c{c}}a, Campagnolo and Buescu~\cite{GracaCampagnoloBuescu2008} for systems in continuous time; the
survey of Bournez and Pouly~\cite{BournezPouly2021} gives an overview. Our stack encoding
(\cref{sec:encoding}) is a variant of the encoding of
Siegelmann and Sontag~\cite{SiegelmannSontag1995}. Undecidability of stability for
discrete-time piecewise-affine and saturated linear systems was proved by
Blondel et al.~\cite{BlondelEtAl2001Affine,BlondelEtAl2001Saturated}; see also the
survey of Blondel and Tsitsiklis~\cite{BlondelTsitsiklis2000}. \Cref{thm:fluid} is a
continuous-time result of this kind for the ReLU flow $\dot x=-x+[Ax]_+$
on the orthant. As in those works, global convergence requires a proof for
every trajectory, including those whose initial states do not encode a
valid configuration.

\paragraph{Mortality of machines} Hooper~\cite{Hooper1966} proved that mortality
of Turing machines is undecidable. His recursive search technique is the
key to treating tapes that do not have the delimiters and other structure
expected by the simulator.
Kari and Ollinger~\cite{KariOllinger2008} adapted the technique to reversible machines and
proved that immortality and periodicity are undecidable for reversible
two-counter machines, reversible Turing machines and reversible
one-dimensional cellular automata.
Jeandel~\cite{Jeandel2012} showed that a Turing machine can be immortal while
halting from every computable configuration. Our machine family
(\cref{sec:machines}) combines Hooper's recursive searches with reversible
counter machines \citep{Morita1996}, made reversible by Bennett's history
technique \citep{Bennett1973}. We prove the properties of this explicit
family, including a primitive recursive construction and an infinite run
from a known finite configuration whenever the program does not halt.

\subsection{Formal verification}
\label{sec:intro-formal}

The proof combines computability theory, ordinary differential equations
and probability on an infinite time horizon, and it contains long case
analyses. It has been formalized in the Lean~4 proof assistant
\citep{deMouraUllrich2021} using the mathlib library
\citep{mathlib2020}. The formalization was written by an AI system; the
Acknowledgments describe how AI systems were used in this work. The formal
version of \cref{thm:main} states that the set of codes of rational
matrices whose Hawkes process has an invariant probability is not
computable. It is stated for the model of \cref{sec:model}, has no further
mathematical hypotheses, and uses only the foundational axioms specified
in \cref{sec:verification}. \Cref{thm:hard-family,cor:main,thm:fluid} are
formalized as well. \Cref{sec:verification} describes the scope of the
formalization and the checks that were run, and \cref{app:formal} lists
the formal counterparts of the results. The checks comprise a source
rebuild, inspection of transitive axiom dependencies, replay of selected
modules by Lean's kernel, and a separate check of selected theorems and
their dependencies by an independently implemented Rust type checker;
their scopes differ and are recorded separately. The mathematical
arguments below are written to be read independently of Lean. The
abstract formulation of \cref{prop:survival}, the general stopping-time
formulation of the strong Markov property in \cref{app:poisson}, and the
linear comparison in \cref{app:linear} are proved here outside the formal
development.

\subsection{Organization}

\Cref{sec:model} constructs the process, states the results and explains
how they follow from four intermediate results. \Cref{sec:machines}
states the result on Turing machines and outlines its proof, which is
given in \cref{app:machines}. \Cref{sec:survival} next states and proves
the probability estimate for maintaining a computation indefinitely,
without requiring the details of the matrix construction.
\Cref{sec:flows} constructs the ReLU flow. \Cref{sec:stable} treats the
halting case, and \cref{sec:unstable} verifies the hypotheses of the
probability estimate and treats the non-halting case.
\Cref{sec:certificates} completes the proof that global
attractivity of the fluid equation is $\Sigma^0_1$-complete.
\Cref{sec:verification} describes the formal verification and
\cref{sec:discussion} discusses the scope of the results.
\Cref{app:linear} treats the linear case, \cref{app:poisson} constructs
the process, \cref{app:formal} lists the formal counterparts of the
results, and \cref{app:notation} collects the notation of
\cref{sec:flows,sec:unstable}.

A reader mainly interested in probability may first read
\cref{sec:model,sec:survival,sec:stable,sec:unstable}, taking the cited
construction lemmas as given. The deterministic facts needed there are
the two alternatives of \cref{thm:flows}, an open family of encodings of
the infinite run, and the contraction estimates for auxiliary variables.
Each is stated where the probabilistic argument uses it.

\Needspace{6\baselineskip}
\section{The model and the results}
\label{sec:model}

\subsection{Notation}

We write $\sigma(u)=[u]_+=\max\{u,0\}$ for the ReLU function and apply it
to vectors componentwise. Inequalities between vectors and the absolute
value $|y|$ of a vector are componentwise; $\one$ is the vector of ones
and $e_i$ the $i$th unit vector. Unless stated otherwise $\|\cdot\|$ is
the Euclidean norm; $\|\cdot\|_1$ is the $\ell^1$ norm. We write $\R_+=[0,\infty)$.
\subsection{Construction of the process}

The process~\eqref{eq:model} is constructed by thinning Poisson random
measures, a standard construction for point processes with stochastic
intensity \citep{LewisShedler1979,Ogata1981,BremaudMassoulie1996}. Fix
$d\ge1$ and $A\in\Q^{d\times d}$, and put
\[
 \lambda_i(y)=\sigma\bigl(1+(Ay)_i\bigr),\qquad y\in\R_+^d,\ i=1,\dots,d.
\]

\begin{definition}[Driving noise]\label{def:noise}
Let $\Pi_1,\dots,\Pi_d$ be independent Poisson random measures on
$(0,\infty)\times[0,\infty)$, each with intensity $\dd s\,\dd z$. A
filtration $(\mathcal F_t)_{t\ge0}$ is \emph{compatible} with
$\Pi=(\Pi_1,\dots,\Pi_d)$ if, for every $t\ge0$, the restrictions of the
$\Pi_i$ to $(0,t]\times[0,\infty)$ are $\mathcal F_t$-measurable and the
restrictions of $(\Pi_1,\dots,\Pi_d)$ to $(t,\infty)\times[0,\infty)$ are
jointly independent of $\mathcal F_t$.
\end{definition}

\begin{definition}[Solution]\label{def:solution}
Let $x\in\R_+^d$, and fix a probability space carrying a driving noise and
a compatible filtration (\cref{def:noise}). A \emph{solution
of~\eqref{eq:model} from $x$} is an adapted process $X$ with values in
$\R_+^d$, whose paths are almost surely right-continuous with left limits,
together with a predictable process $X(t-)$, with $X(0-)=x$, which outside
a single null set equals the left limit of $X$ at every $t>0$. It must
satisfy, almost surely and simultaneously for all $t\ge0$ and
$i=1,\dots,d$,
\begin{equation}
 X_i(t)=e^{-t}x_i+\int_{(0,t]\times[0,\infty)}e^{-(t-s)}\,
 \one\bigl\{z<\lambda_i(X(s-))\bigr\}\,\Pi_i(\dd s,\dd z),
 \label{eq:mild}
\end{equation}
and only finitely many atoms of $\Pi_i$ in $(0,t]\times[0,\infty)$
satisfy $z<\lambda_i(X(s-))$.
\end{definition}

The atoms $(s,z)$ of $\Pi_i$ with $z<\lambda_i(X(s-))$ are the
\emph{accepted} atoms, and their times are the events of type~$i$. If
$N_i(t)$ denotes their number in $(0,t]$, then~\eqref{eq:mild} reads
$X_i(t)=e^{-t}x_i+\int_{(0,t]}e^{-(t-s)}\,\dd N_i(s)$, which is the
integrated form of~\eqref{eq:model}, and $N_i$ has stochastic intensity
$\lambda_i(X(t-))$. Note that independence is required of the driving
measures $\Pi_i$, not of the counting processes $N_i$, which interact
through~$A$.

\begin{proposition}[Well-posedness]\label{prop:wellposed}
Let $d\ge1$, $A\in\Q^{d\times d}$ and $x\in\R_+^d$.
\begin{enumerate}[(a)]
\item There is a probability space carrying a driving noise, a compatible
 filtration and a solution from $x$.
\item Two solutions from $x$ defined on the same probability space and
 driven by the same noise are almost surely equal at all times.
\item All solutions from $x$ have the same law on path space. In
 particular the law of $X(t)$ depends only on $(A,x,t)$; we denote it by
 $P^A_t(x,\cdot)$.
\item $(P^A_t)_{t\ge0}$ is a Markov transition semigroup on $\R_+^d$, and
 solutions have the strong Markov property: if $\tau$ is a stopping time,
 then on the event $\{\tau<\infty\}$ and conditionally on $\mathcal F_\tau$,
 the process $(X(\tau+t))_{t\ge0}$ is a solution from $X(\tau)$ driven by
 the shifted noise, which is again a driving noise independent of
 $\mathcal F_\tau$.
\item $\E\sup_{s\le t}\|X(s)\|_1\le(\|x\|_1+dt)\,e^{\ell t}$, where
 $\ell=\max_j\sum_i|A_{ij}|$.
\end{enumerate}
\end{proposition}

The proof is given in \cref{app:poisson}, where we also show that every
solution has the same path law as the process built jump by jump. One constructs
the solution jump by jump: from a state $y$, the time $S$ of the next event
and its type $I$ have joint law
\[
 \P(S\in\dd s,\ I=i)=\lambda_i(e^{-s}y)\exp\Bigl(-\int_0^s\sum_{k=1}^d
 \lambda_k(e^{-u}y)\,\dd u\Bigr)\dd s,
\]
and after the event the state is $e^{-S}y+e_I$. Linear growth of the rates
rules out explosion. Two solutions driven by the same noise can disagree
only at one of the finitely many atoms below a common height on a bounded
interval, and induction over these atoms gives (b).

\begin{definition}[Invariant probability]\label{def:invariant}
A Borel probability measure $\pi$ on $\R_+^d$ is an \emph{invariant
probability} for $A$ if $\pi P^A_t=\pi$ for every real $t\ge0$, where
$(\pi P_t^A)(E)=\int P^A_t(x,E)\,\pi(\dd x)$. We write $\inv(A)$ for the
statement that an invariant probability exists, and, for $p=1,2$, we write
$\inv_p(A)$ for the statement that there is one with
$\int\|x\|^p\,\pi(\dd x)<\infty$.
\end{definition}

If $\pi$ is invariant and $X(0)$ has law $\pi$ and is independent of the
driving noise, then by the Markov property $X$ is a stationary process.
Existence of an invariant probability does not imply that it is unique,
nor that the process converges to it from a fixed initial state.

\subsection{The fluid equation}

Write $F_A(x)=-x+\sigma(Ax)$. This vector field is globally Lipschitz (with
constant $1+\|A\|$), positively homogeneous ($F_A(cx)=cF_A(x)$ for $c\ge0$),
and it points into the orthant on its boundary: if $x\ge0$ and $x_i=0$
then $F_A(x)_i\ge0$. Hence the \emph{fluid equation}
\begin{equation}
 \dot x=-x+\sigma(Ax)
 \label{eq:fluid}
\end{equation}
generates a flow $(\varphi^A_t)_{t\ge0}$ on $\R_+^d$, and
$\varphi^A_t(cx)=c\,\varphi^A_t(x)$ for $c\ge0$.

\begin{definition}\label{def:attractive}
The matrix $A$ is \emph{globally attractive} if $\varphi^A_t(x)\to0$ as
$t\to\infty$ for every $x\in\R_+^d$.
\end{definition}

The mean drift of the Hawkes process at a state $x$ is
$-x+\sigma(\one+Ax)$, which differs from $F_A(x)$ by a vector of norm at
most $\sqrt d$. At large scales the process therefore follows the fluid
equation: for fixed $x$ and $T$, when started from $Rx$, the root mean
square of $\sup_{t\le T}\|X(t)/R-\varphi^A_t(x)\|$ is $O(R^{-1/2})$
as $R\to\infty$ (\cref{lem:fluid-approx}).

\subsection{Results}

We use three standard notions of computability. A property of finite
inputs is \emph{decidable} if an algorithm always terminates and answers
correctly whether it holds. It is \emph{semidecidable} if an algorithm
terminates exactly on the inputs for which it holds; on other inputs the
algorithm may run forever. A \emph{computable many-one reduction} from a
property $P$ to a property $Q$ is a total computable map $f$ such that
$P(c)$ holds if and only if $Q(f(c))$ holds. Composing $f$ with a decision
algorithm for $Q$ would give one for $P$.

Our parameter maps are \emph{primitive recursive}, a stronger requirement
than total computability. Formally, these are the functions obtained from
zero, successor and coordinate projections by composition and primitive
recursion. Their computations use loops with finite bounds determined by
the inputs and previously computed values, rather than an unbounded search
for a successful outcome. This guarantees that the map producing a matrix
terminates whether or not the program being encoded halts.

We fix a standard numbering of the partial recursive programs and write
$c(0)\halts$ if program $c$ halts on input~$0$, and $c(0)\nhalts$
otherwise. The set $\{c:c(0)\halts\}$ is undecidable \citep{Turing1937}
and is $\Sigma^0_1$-complete: it is semidecidable, and every semidecidable
set reduces to it by a computable many-one reduction \citep{Rogers1967}.
Rational matrices are given by their dimension and the numerators and
denominators of their entries, encoded as natural numbers.

\begin{theorem}[An effective family of hard instances]\label{thm:hard-family}
There is a primitive recursive map $c\mapsto(d_c,A_c)$ with $d_c\ge1$ and
$A_c\in\Q^{d_c\times d_c}$ such that, for every program $c$:
\begin{enumerate}[(a)]
\item if $c(0)\halts$, then $A_c$ is globally attractive and the Hawkes
 process with matrix $A_c$ has an invariant probability with finite second
 moment;
\item if $c(0)\nhalts$, then for every $x\in\R_+^{d_c}$ the Hawkes process
 started from $x$ satisfies $\P\bigl(\|X(t)\|\to\infty\text{ as }
 t\to\infty\bigr)>0$, and the process has no invariant probability.
\end{enumerate}
In particular
\[
 c(0)\halts\iff\inv(A_c)\iff\inv_1(A_c)\iff\inv_2(A_c)
 \iff A_c\text{ is globally attractive}.
\]
\end{theorem}

The equivalence between global attractivity and existence of an invariant
probability is proved only for the matrices $A_c$; we do not claim it for
general $A$. Since a primitive recursive map is in particular total and
computable, \cref{thm:hard-family} has the following consequences.

\begin{corollary}\label{cor:main}
Each of the properties $\inv(A)$, $\inv_1(A)$ and $\inv_2(A)$ of rational
matrices is undecidable; in particular \cref{thm:main} holds. Moreover the
halting problem reduces to each of them by a computable many-one reduction,
so the set of rational matrices without an invariant probability (with or
without moment conditions) is not semidecidable.
\end{corollary}

\begin{proof}
If an algorithm decided $\inv$, then composing it with $c\mapsto A_c$
would decide whether $c(0)\halts$, contradicting Turing~\cite{Turing1937}. The
map $c\mapsto A_c$ is a many-one reduction of $\{c:c(0)\halts\}$ to
$\{A:\inv(A)\}$, and therefore also of its complement to the complement
$\{A:\neg\inv(A)\}$. If the latter were semidecidable, so would be the
set of non-halting programs, which it is not \citep{Rogers1967}. The same
argument applies to $\inv_1$ and $\inv_2$.
\end{proof}

We do not know whether $\inv(A)$ is itself semidecidable. For the fluid
equation the corresponding question has a complete answer.

\begin{theorem}[Global attractivity of the fluid equation]\label{thm:fluid}
The set of rational matrices $A$, of any dimension, that are globally
attractive is $\Sigma^0_1$-complete. In particular it is undecidable but
semidecidable: there is a procedure that halts exactly on the globally
attractive inputs.
\end{theorem}

The hardness part of \cref{thm:fluid} is part of \cref{thm:hard-family};
the semidecision procedure, which searches for a finite certificate of
contraction, is given in \cref{sec:certificates}.

\subsection{Structure of the proof}
\label{sec:structure}

\Cref{thm:hard-family} follows from four results, which correspond to
the labelled arrows in \cref{fig:pipeline} (both arrows labelled
\S\ref{sec:flows} come from \cref{thm:flows}). A \emph{configuration} of a Turing machine is a
control state together with a bi-infinite tape; the machine is
\emph{mortal} if it halts from every configuration, and a configuration
is \emph{finite} if all but finitely many tape cells carry the blank
symbol. Precise definitions are in \cref{sec:machines}.

\begin{itemize}
\item \Cref{prop:machines}: there is a primitive recursive map
 $c\mapsto\Tm_c$ to Turing machines such that $\Tm_c$ is mortal if
 $c(0)\halts$, and $\Tm_c$ has an infinite run from a finite configuration
 if $c(0)\nhalts$.
\item \Cref{thm:flows}: there is a primitive recursive map $\Tm\mapsto
 A_\Tm$ from Turing machines to rational matrices such that $A_\Tm$ is
 globally attractive if $\Tm$ is mortal, and the fluid equation for
 $A_\Tm$ has an exponentially growing solution if $\Tm$ has an infinite
 run.
\item \Cref{prop:stable}: if $A$ is globally attractive, then the Hawkes
 process with matrix $A$ has an invariant probability with finite second
 moment.
\item \Cref{thm:unstable}: if $\Tm$ has an infinite run from a finite
 configuration, then the Hawkes process with matrix $A_\Tm$ escapes to
 infinity with positive probability from every initial state, and has no
 invariant probability.
\end{itemize}

\begin{proof}[Proof of \cref{thm:hard-family}]
Let $A_c=A_{\Tm_c}$, a composition of primitive recursive maps. If
$c(0)\halts$, then $\Tm_c$ is mortal (\cref{prop:machines}), so $A_c$ is
globally attractive (\cref{thm:flows}) and has an invariant probability
with finite second moment (\cref{prop:stable}). If $c(0)\nhalts$, then
$\Tm_c$ has an infinite run from a finite configuration
(\cref{prop:machines}), and \cref{thm:unstable} gives escape from every
state and the absence of invariant probabilities; by \cref{thm:flows} the
fluid equation also has a growing solution, so $A_c$ is not globally
attractive. The displayed equivalences follow, because
$\inv_2\Rightarrow\inv_1\Rightarrow\inv$.
\end{proof}

Two features of the construction deserve to be stated explicitly. First,
the matrix $A_c$ depends only on the finite description of $c$. The
infinite run, the finite configuration from which it starts, and the
constants introduced in \cref{sec:unstable} (the target set, the error
thresholds, the starting scale) are used only in the proofs; the
coefficients of $A_c$ that the analysis of \cref{sec:unstable} relies on,
such as the slowdown factor and the cleanup strength, are computed from
$\Tm_c$ alone. Second, the proof of
\cref{thm:unstable} uses the finite immortal configuration in an essential
way, whereas the deterministic statement in \cref{thm:flows} holds for an
infinite run from an arbitrary configuration.

\section{Turing machines that are mortal exactly when a program halts}
\label{sec:machines}

The reduction needs a machine with two properties. If the input program
halts, the machine must halt from every tape and every control state,
including states in the middle of a simulation. If the program does not
halt, the machine must have an infinite run on a tape that is blank
outside a finite interval. We state the construction, explain how it
achieves both properties, and give its full proof in \cref{app:machines}.

\subsection{Definitions and statement}

A \emph{Turing machine} $\Tm$ consists of a finite set $S$ of control
states, a finite alphabet $\Sigma$ and a partial transition function
$\delta\colon S\times\Sigma\rightharpoonup S\times\Sigma\times\{-1,0,1\}$.
A \emph{configuration} is a pair $(s,t)$ of a state $s\in S$ and a tape
$t\colon\Z\to\Sigma$, with the head on cell~$0$. If
$\delta(s,t(0))=(s',a,\mu)$, one step writes $a$ in cell $0$, moves the
head by $\mu$ (we translate the tape so that the head is again on
cell~$0$) and enters state $s'$. If $\delta(s,t(0))$ is undefined, the
machine \emph{halts}. A \emph{run} is the finite or infinite sequence of
configurations so produced.

\begin{definition}\label{def:mortal}
A Turing machine is \emph{mortal} if every run is finite, that is, if it
halts from every state and every bi-infinite tape. Given a designated
\emph{blank} symbol $\sqcup\in\Sigma$, a tape is \emph{finite} if
$t(k)=\sqcup$ for all but finitely many $k$, and so is a configuration
with such a tape.
\end{definition}

Mortality is a statement about all configurations, including those whose
tapes have infinitely many nonblank cells; finite configurations play a
role only in the non-halting case below.

\begin{proposition}\label{prop:machines}
There is a primitive recursive map $c\mapsto\Tm_c$, from programs to Turing
machines with a designated blank, such that:
\begin{enumerate}[(a)]
\item if $c(0)\halts$, then $\Tm_c$ is mortal;
\item if $c(0)\nhalts$, then $\Tm_c$ has an infinite run from a
 configuration in which all but three tape cells are blank.
\end{enumerate}
\end{proposition}

That mortality is undecidable is a classical theorem of
Hooper~\cite{Hooper1966}; see also Kari and
Ollinger~\cite{KariOllinger2008} for reversible machines. We need more
than undecidability. Part~(b) asks for an infinite run from a
\emph{finite} configuration, which is not implied by immortality
\citep{Jeandel2012}, and the construction must be explicit enough to be
primitive recursive. We therefore give a self-contained construction.

\subsection{The idea of the construction}
\label{sec:machines-idea}

\paragraph{Why mortality is harder than halting} To make a machine halt
exactly when $c(0)$ halts, it would suffice to search for a halting
computation of $c$ from a blank tape. Mortality, however, concerns every
configuration, and an arbitrary tape can make a naive simulator run
forever without simulating anything: a search for a delimiter that the
tape does not contain never ends. When $c(0)$ halts, we must also rule out
infinite runs sustained by malformed tapes, unfinished searches or
arbitrary initial control states. A correctly initialized simulation
alone would not establish mortality.

\paragraph{First layer: a reversible counter machine} We first build a
two-counter machine $\M_c$, with configurations $(s,a,b)$ consisting of a
state and two natural numbers. Each instruction tests which counters are
zero, changes the state and increments, decrements or leaves unchanged
one counter. The machine searches for a halting computation of $c$ and
stops when it finds one. Its run from the start configuration
$z_0=(s_0,0,0)$ is therefore finite exactly when $c(0)$ halts. Two further
properties are arranged. The machine is \emph{reversible}: an inverse
machine $\M_c^{-1}$ undoes each step, from every configuration. This is
achieved by recording the history of the computation in a counter, in the
manner of Bennett~\cite{Bennett1973}. The machine is also
\emph{aperiodic}: no configuration recurs. The history strictly increases
at each completed simulated step, and a progress argument excludes cycles
inside the subroutines. Both properties apply to arbitrary configurations;
\cref{lem:counter} gives the construction and proof.

\paragraph{Second layer: a simulator for arbitrary initial tapes} The
Turing machine $\Tm_c$ stores the counter values $(a,b)$ in a
\emph{frame} $\sym{t}\,\sym{u}^a\,\sym{m}\,\sym{v}^b\,\sym{e}$, a block of
tape bounded by delimiters, and keeps $s$ in its finite control. It
simulates $\M_c$ by moving between the delimiters and editing next to
them. To prevent searches from running
forever, we use the recursive searches of Hooper~\cite{Hooper1966}:
whenever a search has crossed three cells of the same symbol without
finding its delimiter, it overwrites them with a new frame and starts a
fresh simulation of $\M_c$ from $z_0$ there, a \emph{call}. If that
simulation halts, the whole Turing machine halts. If it instead tries to
extend its frame beyond the block, the simulation reverses direction and
runs $\M_c^{-1}$ back to $z_0$, restores the cells it used, and resumes the
search. On a finite block these are the only possibilities: aperiodicity
prevents an infinite forward simulation in bounded space. The nested
calls made during a search use smaller blocks, so induction justifies
their termination or return (\cref{lem:bounded-call}). This use of
reversibility to restore the tape follows Kari and
Ollinger~\cite{KariOllinger2008}.

\paragraph{Why the result is mortal when $c(0)$ halts} In this case the
run of $\M_c$ from $z_0$ halts within some number $H$ of steps, so a call
placed on a block of at least $H+3$ equal symbols halts the whole machine.
Consequently, in a run that never halts, every search finds its delimiter
after finitely many calls, and every frame has length bounded in terms of
$H$. On the other hand, in a run that never halts each completed call
hands back to its caller a block of cells at least as long as the frame
that has just finished, and the caller then works in a longer frame. Frame
lengths would therefore grow without bound, which is impossible; so every
run halts. When $c(0)$ does not halt, the simulation started in the frame
$\sym{t}\,\sym{m}\,\sym{e}$ on an otherwise blank tape never halts: all its
calls return, and it simulates the infinite run of $\M_c$ from $z_0$. This
is the infinite run from a finite configuration required in~(b). All
transition tables are computed from $c$ by bounded finite operations.
The halting time $H$ is used only in the proof of mortality; the
construction does not need to know it.

\section{Controlling errors over infinitely many cycles}
\label{sec:survival}

A finite-time fluid approximation does not by itself show that a
stochastic process can carry out an infinite computation: the errors from
successive steps accumulate, and the accuracy that the encoding requires
increases. This section isolates the argument that controls those errors
forever. It begins with a toy model in which the whole difficulty and its
resolution are visible, then lists what the Hawkes construction adds, and
finally states and proves the general estimate, \cref{prop:survival}. The
construction in \cref{sec:flows} and its analysis in \cref{sec:unstable}
verify the hypotheses of the proposition; none of their details are
needed here.

\subsection{A toy model: digits on a noisy stack}
\label{sec:toy}

Store a stack of digits in base $B\ge2$ in a single real number: pushing
the digit $d\in\{0,\dots,B-1\}$ replaces $x$ by $(x+d)/B$. After the
digits $d_1,\dots,d_n$ have been pushed onto an initial value
$\theta\in(0,1)$, the state is
\[
 x_n=\sum_{k=1}^nd_kB^{-(n-k+1)}+B^{-n}\theta .
\]
The digits can be read back, last one first, by taking the integer part of
$Bx$ and keeping the fractional part; after $n$ such steps the remainder
is $\theta$. Every $\theta\in(0,1)$ encodes the same word. The remainder is
a free parameter of the encoding, and the word is readable exactly as
long as the remainder stays in $(0,1)$.

Now let each push make an error: $x_{n+1}=(x_n+d_{n+1})/B+\xi_n$. Define
the remainder $\theta_n$ of the perturbed state by
$x_n=\sum_{k\le n}d_kB^{-(n-k+1)}+B^{-n}\theta_n$. Then
\[
 \theta_{n+1}=\theta_n+B^{n+1}\xi_n,\qquad\text{so}\qquad
 \theta_n=\theta_0+\sum_{j<n}B^{j+1}\xi_j .
\]
An error made at step $j$ is multiplied by $B^{j+1}$ when it is expressed
as an error in the remainder, and nothing afterwards reduces it. The
stack tolerates errors of size $B^{-n}$ at step $n$, and no more.

Suppose first that the errors are independent and centred with variance
$C/R$ for a fixed scale $R$. Then $\theta_n-\theta_0$ has standard
deviation of order $B^nR^{-1/2}$, which is of order one when
$n\approx\frac12\log_BR$. At a fixed scale the stack is lost after
logarithmically many steps.

Suppose instead that the scale grows: $\E\xi_j^2\le C/R_j$ with
$R_j\ge R_0\gamma^j$ for some $\gamma>B^2$. Minkowski's inequality gives
\[
 \Bigl(\E\Bigl[\Bigl(\sum_{j\ge0}B^{j+1}|\xi_j|\Bigr)^2\Bigr]\Bigr)^{1/2}
 \le B\sum_{j\ge0}B^j\Bigl(\frac C{R_j}\Bigr)^{1/2}
 \le\frac{B\,(C/R_0)^{1/2}}{1-B/\sqrt\gamma},
\]
which is finite because $\gamma>B^2$ and small when $R_0$ is large. If
$\theta_0=\frac12$, the remainder can leave $(0,1)$ only if the sum on the
left is at least $\frac12$, so by Chebyshev's inequality
\[
 \P\bigl(\theta_n\in(0,1)\text{ for every }n\bigr)\ \ge\
 1-\frac{4B^2C}{R_0\,(1-B/\sqrt\gamma)^2}.
\]
For $B=2$, $\gamma=9$, $C=1$ and $R_0=10^6$ the right-hand side is
$1-1.44\times10^{-4}$. No independence between the errors was used.

In the Hawkes construction the stack is the encoded tape, the scale is a
coordinate of the process that grows by a constant factor per simulated
step, and $\xi_n$ is the fluctuation of the jump process around the fluid
equation during one step, whose conditional second moment is of order
$1/R_n$. Three things are missing from the toy model, and they account
for the hypotheses of \cref{prop:survival}.
\begin{enumerate}[(a)]
\item The scale is part of the noisy state. Its growth has to be proved
 along with everything else.
\item The state has other coordinates, and their errors feed into the
 encoding. They are harmless only if they contract fast enough.
\item The bound on the noise holds only while the state is still valid, so
 the argument must not assume the validity that it is meant to prove.
\end{enumerate}

\subsection{What the construction adds}
\label{sec:mechanism}

\paragraph{Scale and encoding parameters}
Suppose a process is observed at the start of successive time intervals,
called \emph{cycles}, each intended to perform one step of a computation.
Let $R_n>0$ be its scale at the start of cycle $n$. Dividing the relevant
state coordinates by $R_n$ gives the normalized state, in which the
computation is represented. Increasing $R_n$ therefore enlarges the
state without changing the configuration it encodes.

As in the toy model, a configuration has several valid real-valued
encodings. For a fixed computation, suppose its configuration at step $n$
has encodings of the form $x^{(n)}(\theta)$, where the \emph{encoding
parameter} $\theta$ ranges over a fixed open set $\Theta$, and an exact
step maps $x^{(n)}(\theta)$ to $x^{(n+1)}(\theta)$ without changing
$\theta$. Assume that an error of size $\delta$ in the normalized state at
step $n$ changes the recovered encoding parameter by at most
$CB^n\delta$, where $B\ge1$ and $C$ does not depend on $n$. Ignoring other
coordinates for the moment, errors of sizes $\xi_j$ then give
\begin{equation}
 \|\theta_n-\theta_0\|\ \lesssim\ \sum_{j<n}B^j\xi_j ,
 \label{eq:heuristic-phase}
\end{equation}
and the perturbed state still encodes the intended computation as long as
this sum keeps $\theta_n$ in $\Theta$.

\paragraph{Noise decreases as scale increases}
For the jump process considered here, when the normalized state ranges
over a fixed bounded region and $R\ge1$, the total jump rate is bounded
by a constant times $R$, while an individual jump changes the normalized
state by at most a constant times $1/R$. On a fixed time interval, the
fluid-approximation estimate bounds the mean square of the normalized
error by $C/R$. If successful cycles increase the scale so that
$R_n\ge R_0\gamma^n$ with $\gamma>B^2$, the sum in
\eqref{eq:heuristic-phase} is controlled exactly as in the toy model.

\paragraph{Other deviations}
The state has additional coordinates whose errors affect later cycles.
The proposition allows three types, according to their error bounds at
successive cycle entrances. A \emph{fast deviation} $F_n$ contracts by a
factor $q_f<1/B$ per cycle in the absence of new noise; this rate is
needed because $F_n$ can affect the encoding parameter with the factor
$B^n$. A \emph{slow deviation} $S_n$ contracts by a factor $q_m<1$ and
may receive errors from $F_n$, but does not affect the encoding parameter.
Finally, the \emph{neutral coordinates} $V_n$ need not contract: their
changes are bounded by sums of the unweighted deviations and noise. Here
fast and slow describe contraction per cycle, not rates of events. The
variables and their dependencies are listed in \cref{tab:cascade}.

\paragraph{Estimates valid only before failure}
The noise bound is available only when a cycle starts in a specified
admissible region. Once the state leaves that region, the scale may stop
growing and the bound may no longer apply. We therefore sum the errors
only over cycles whose entrance states still satisfy the required
conditions, including the first cycle that might end outside the region.
Conditional second moments suffice to bound this stopped sum; errors need
not be independent or centred. A deterministic induction then proves
that every subsequent cycle starts in the admissible region when the
stopped sum is small. The moment estimate is obtained before restricting
to that small-sum event.

\subsection{Statement and proof}
\label{sec:survival-statement}

A cycle that starts in the admissible region and has sufficiently small
noise must satisfy the contraction and growth bounds below. The
proposition shows that, from a sufficiently large initial scale, these
conditions continue to hold forever with positive probability. The two
tolerances have different roles: $e_{\rm adm}$ bounds the deviation at
the entrance to a cycle, while $e_{\rm cyc}$ bounds its noise.

\begin{table}[t]
\caption{Variables in \cref{prop:survival} and the quantities that affect
 their changes over one cycle. The contraction bounds allow the displayed
 error terms; they do not assert exact multiplication by a fixed factor.}
\label{tab:cascade}
\centering\small
\begin{tabularx}{\textwidth}{@{}lXl@{}}
\toprule
Quantity & Bound without incoming errors & Incoming errors\\
\midrule
fast deviation $F_n$ & contraction by $q_f<1/B$ & $\xi_n$\\
slow deviation $S_n$ & contraction by $q_m<1$ & $F_n$, $\xi_n$\\
neutral coordinates $V_n$ & unchanged & $F_n$, $S_n$, $\xi_n$\\
encoding parameter $\theta_n$ & unchanged & $B^nF_n$, $B^n\xi_n$\\
scale $R_n$ & growth by at least $\Gamma>\gamma>B^2$ & $\xi_n$ in $\log R_n$\\
\bottomrule
\end{tabularx}
\end{table}

\begin{proposition}[Survival]\label{prop:survival}
Let $B\ge1$, $q_f\in[0,1/B)$, $q_m\in[0,1)$, $\Gamma>\gamma>B^2$ and
$C\in(0,\infty)$. There is a constant $K\ge1$, depending only on $B$,
$q_f$, $q_m$ and $C$, with the following property.

Let $(\mathcal G_n)_{n\ge0}$ be a filtration on a probability space. For
each $n\ge0$ let $D_n\in\mathcal G_n$ be an event, and let $R_n>0$,
$F_n\ge0$, $S_n\ge0$, $V_n$ and $\theta_n$ be $\mathcal G_n$-measurable
random variables defined on $D_n$, where $V_n$ and $\theta_n$ take values
in Euclidean spaces that do not depend on $n$; let $\xi_n\in[0,\infty]$
be a random variable. Let $e_{\rm adm},e_{\rm cyc}>0$, and let
$\mathcal N$ and $\mathcal T$ be Borel sets in the spaces of the $V_n$ and
of the $\theta_n$. We say that
\emph{cycle $n$ starts in the admissible region} if $D_n$ occurs and
\[
 R_n\ge1,\qquad F_n+S_n\le e_{\rm adm},\qquad V_n\in\mathcal N,\qquad
 \theta_n\in\mathcal T,
\]
and we write $\mathcal A_n\in\mathcal G_n$ for this event. Assume that for
every $n\ge0$ the following hold almost surely.
\begin{enumerate}[(i)]
\item \emph{One cycle.} On $\mathcal A_n\cap\{\xi_n\le e_{\rm cyc}\}$, the
 event $D_{n+1}$ occurs and
 \begin{align*}
  F_{n+1}&\le q_fF_n+C\xi_n, & S_{n+1}&\le q_mS_n+C(F_n+\xi_n),\\
  \|V_{n+1}-V_n\|&\le C(F_n+S_n+\xi_n), &
  \|\theta_{n+1}-\theta_n\|&\le CB^n(F_n+\xi_n),\\
  \log\frac{R_{n+1}}{R_n}&\ge\log\Gamma-C\xi_n .
 \end{align*}
\item \emph{Noise.} On $\mathcal A_n$,
 $\E[\xi_n^2\mid\mathcal G_n]\le C/R_n$.
\end{enumerate}
Let $s>0$ satisfy $s\le e_{\rm cyc}$, $2Ks\le e_{\rm adm}$ and
$Cs<\log(\Gamma/\gamma)$. Suppose that $R_0$ is a constant and that,
almost surely, cycle $0$ starts in the admissible region, $F_0+S_0\le s$, and $\mathcal N$ and
$\mathcal T$ contain the closed balls of radius $2Ks$ about $V_0$ and
$\theta_0$. Then, with probability at least
\[
 1-\frac{C}{R_0\,s^2\,(1-B/\sqrt\gamma)^2},
\]
for every $n\ge0$ cycle $n$ starts in the admissible region, $\xi_n\le e_{\rm cyc}$ and $R_n\ge
R_0\gamma^n$.
\end{proposition}

The event $D_n$ records that the cycle coordinates used in the proposition
are defined. The norms are Euclidean; any norms would do. Hypothesis~(i) is a pathwise
statement about a single cycle, required only for cycles that start in
the admissible region and satisfy $\xi_n\le e_{\rm cyc}$. For the Hawkes process, (i) is the
content of most of \cref{sec:unstable}, and (ii) is a fluid approximation
estimate. The names $e_{\rm adm}$ and $e_{\rm cyc}$ anticipate their roles
there: the first bounds the deviations of admissible states, the second
the noise of a cycle.

\begin{proof}
For $n\ge0$ let
\[
 \Omega_n=\bigcap_{j=0}^n\bigl(\mathcal A_j\cap\{R_j\ge R_0\gamma^j\}\bigr)
 \in\mathcal G_n
\]
be the event that cycles $0,\dots,n$ start in the admissible region
and satisfy the stated lower bound on scale. These events decrease in $n$, and $\Omega_0=\mathcal A_0$ has
probability one. Define the \emph{stopped weighted error sum}
\[
 \Xi=\sum_{n\ge0}B^n\xi_n\one_{\Omega_n}.
\]
Say that cycle $n$ \emph{fails} if $\Omega_n$ occurs but $\Omega_{n+1}$
does not. Each summand is defined to be zero off $\Omega_n$, including
when $\xi_n=\infty$. The sum includes the noise of every cycle whose
entrance satisfies the required conditions,
including the first cycle that fails, if there is one, and ignores the
later cycles, about which the hypotheses say nothing. We show that no cycle
fails on $\{\Xi<s\}$.

\emph{Step 1: a second-moment bound.} Since $\Omega_n\in\mathcal G_n$,
$\Omega_n\subset\mathcal A_n$ and $R_n\ge R_0\gamma^n$ on $\Omega_n$,
hypothesis~(ii) gives
\[
 \E\bigl[\xi_n^2\one_{\Omega_n}\bigr]
 =\E\bigl[\one_{\Omega_n}\E[\xi_n^2\mid\mathcal G_n]\bigr]
 \le C\,\E\bigl[\one_{\Omega_n}R_n^{-1}\bigr]\le\frac C{R_0\gamma^n}.
\]
Apply Minkowski's inequality in $L^2$ to finite sums and then use
monotone convergence. This gives
\begin{equation}
 \bigl(\E\,\Xi^2\bigr)^{1/2}\le\sum_{n\ge0}B^n
 \bigl(\E\bigl[\xi_n^2\one_{\Omega_n}\bigr]\bigr)^{1/2}
 \le\Bigl(\frac C{R_0}\Bigr)^{1/2}\sum_{n\ge0}\Bigl(\frac B{\sqrt\gamma}
 \Bigr)^n=\frac{(C/R_0)^{1/2}}{1-B/\sqrt\gamma}.
 \label{eq:budget}
\end{equation}

\emph{Step 2: a small weighted sum prevents failure.} We show that, outside a
null set, if $\Omega_n$ occurs and $\Xi<s$, then $\Omega_{n+1}$ occurs.
On $\Omega_n$ all indicators $\one_{\Omega_j}$ with $j\le n$ equal one, so
$\xi_j\le B^{-j}\Xi<s\le e_{\rm cyc}$ for $j\le n$, and cycles
$0,\dots,n$ start in the admissible region. Hence~(i) applies to these cycles: the events
$D_1,\dots,D_{n+1}$ occur, and the inequalities of~(i) hold for the
indices $0,\dots,n$. Multiply the inequality for $F_{j+1}$ by $B^{j+1}$,
sum over $j\le n$, and add $F_0$ to both sides; since
$\sum_{j\le n}B^j\xi_j\le\Xi$, this gives $\sum_{j\le n+1}B^jF_j\le
F_0+Bq_f\sum_{j\le n+1}B^jF_j+CB\,\Xi$, that is,
\begin{equation}
 \sum_{j=0}^{n+1}B^jF_j\le\frac{F_0+CB\,\Xi}{1-Bq_f}.
 \label{eq:fast-sum}
\end{equation}
As $B\ge1$, the right-hand side also bounds $F_{n+1}$ and
$\sum_{j\le n+1}F_j$, and $\Xi$ bounds $\sum_{j\le n}\xi_j$. Summing the
inequality for $S_{j+1}$ in the same way gives
\[
 \sum_{j=0}^{n+1}S_j\le\frac1{1-q_m}\Bigl(S_0+C\sum_{j\le n}(F_j+\xi_j)
 \Bigr),
\]
and summing the inequalities for $V$ and $\theta$ gives
\[
 \|V_{n+1}-V_0\|\le C\sum_{j\le n}(F_j+S_j+\xi_j),\qquad
 \|\theta_{n+1}-\theta_0\|\le C\sum_{j\le n}B^j(F_j+\xi_j).
\]
Inserting~\eqref{eq:fast-sum} into these bounds, we find that each of
$F_{n+1}+S_{n+1}$, $\|V_{n+1}-V_0\|$ and $\|\theta_{n+1}-\theta_0\|$ is at
most $K(F_0+S_0+\Xi)$, where $K\ge1$ depends only on $B$, $q_f$, $q_m$
and $C$; for instance $K=3B(1+C)^3/((1-Bq_f)(1-q_m))$ will do. This is the
constant of the statement. Since $F_0+S_0\le s$ and $\Xi<s$, these quantities are
smaller than $2Ks$. By the choice of $s$ and the assumption on the balls
about $V_0$ and $\theta_0$, it follows that $F_{n+1}+S_{n+1}\le e_{\rm
adm}$, $V_{n+1}\in\mathcal N$ and $\theta_{n+1}\in\mathcal T$. Finally,
$C\xi_n<Cs<\log(\Gamma/\gamma)$, so the last inequality of~(i) gives
$R_{n+1}>\gamma R_n\ge R_0\gamma^{n+1}\ge1$. Hence cycle $n+1$ starts in the admissible region,
and $\Omega_{n+1}$ occurs.

\emph{Step 3: conclusion.} By Step~2 and induction on $n$, on the event
$\{\Xi<s\}$ all the events $\Omega_n$ occur, up to a null set. On this
event every cycle starts in the admissible region, $R_n\ge R_0\gamma^n$, and $\xi_n\le
B^{-n}\Xi<s\le e_{\rm cyc}$ for every $n$. By Markov's inequality
and~\eqref{eq:budget}, the complementary event has probability
$\P(\Xi\ge s)\le s^{-2}\,\E\,\Xi^2\le C/\bigl(R_0s^2(1-B/\sqrt\gamma)^2\bigr)$.
\end{proof}

\begin{remark}\label{rem:survival}
The proof uses neither independence nor a martingale structure. Its only
probabilistic input is the conditional second-moment bound at the start
of each cycle. The condition $\gamma>B^2$ makes the weighted sum of the
root mean square bounds finite.

For the Hawkes process, the moment bound follows from a finite-time fluid
approximation. Most of the work in \cref{sec:unstable} proves the pathwise
one-cycle bounds and identifies the deviations to which they apply. The
matrix coefficients in \cref{sec:flows} are chosen so that the required
contraction and growth inequalities hold before an infinite run or an
initial scale is selected.
\end{remark}

\section{From Turing machines to ReLU flows}
\label{sec:flows}

We now construct a fluid equation with the two behaviors required by the
reduction: every trajectory tends to zero when the machine is mortal,
whereas an infinite machine run produces an exponentially growing
trajectory. The machine notions are those of \cref{def:mortal}. All
coefficients are computed from its finite transition table; no information
about whether the machine halts is used.

\begin{theorem}\label{thm:flows}
There is a primitive recursive map $\Tm\mapsto(d_\Tm,A_\Tm)$, from Turing
machines with a designated blank to rational matrices, with the following
properties.
\begin{enumerate}[(a)]
\item If $\Tm$ is mortal, then $A_\Tm$ is globally attractive.
\item If $\Tm$ has an infinite run, then the fluid equation for $A_\Tm$ has
 a solution $X(t)$ with $\|X(t)\|\ge e^{t/4}$ for all $t\ge0$.
\end{enumerate}
\end{theorem}

There are three groups of coordinates. The first stores the machine
configuration. The second performs one machine step per clock period and
contracts errors in the temporary coordinates used for that calculation.
The third controls a common scale: on the intended infinite computation
this scale grows exponentially, while reaching a specified shutdown
region makes the whole system converge to zero. A \emph{register} will
mean a coordinate storing a numerical value; the \emph{workspace} is the
collection of temporary coordinates used during one step. All clocks are
state coordinates of an autonomous differential equation. They introduce
no external periodic forcing or time-dependent Hawkes parameters.

The construction and proof proceed as follows. We first encode a machine
step as an injective piecewise-affine map on four registers
(\cref{sec:encoding}). Elementary ReLU equations perform the arithmetic
of this map in a fixed sequence (\cref{sec:gadgets,sec:system}); rational
bounds determine their coefficients (\cref{sec:parameters}). The main
all-state argument then has two parts. A bounded trajectory of the
normalized system defined for every real time, with zero inhibitor and
zero error signal,
must perform exact machine steps (\cref{sec:robust}). Any trajectory that
avoids shutdown has such a trajectory in its normalized limit set
(\cref{sec:controller}). Mortality rules out this possibility. Finally,
\cref{sec:realization} represents the signed coordinates by nonnegative
ones, giving exactly the required vector field $-X+\sigma(AX)$.
A solution defined for all $t\in\R$ is called an \emph{entire solution}.

\paragraph{Design constraints} Four features of the target equation
explain most of the construction, and the reader may find it useful to
keep them in mind.
\begin{enumerate}[(i)]
\item \emph{One ReLU per coordinate.} Each coordinate of the target field
 contains one ReLU applied to a linear form. Nested nonlinear operations
 must therefore be implemented using additional state coordinates. For
 example, an additional coordinate approximates a bounded function of
 the clock state, allowing that value to enter later equations linearly.
\item \emph{No constants.} The equation is homogeneous: it has no constant
 terms. Every constant that the construction needs is written as a
 multiple of a designated \emph{scale coordinate} $r$. On the intended
 simulation, $r$ grows at a known exponential rate. Dividing the other
 coordinates by $r$ removes this common scale.
\item \emph{Piecewise-linear vector field.} The permitted vector field cannot
 directly contain a product of state coordinates. Instead, we add to a
 register an amount obtained by integrating a rate while its input
 coordinates are held fixed. The elementary operation is a
 \emph{shear} $\vartheta\mapsto\vartheta+c\,\sigma(\ell(\vartheta))$, in
 which the input $\ell$ does not involve the registers being changed.
\item \emph{Temporary errors must contract.} Each exact machine step
 returns its workspace to zero. Separate cleanup terms contract deviations
 from zero once per period; they do not erase them in finite time. To
 obtain the exact return to zero, we compute the next configuration
 $f(x)$ into temporary registers, then erase the old configuration by subtracting
 $\check f(f(x))=x$, where $\check f$ inverts $f$ on encodings, and finally
 move the new configuration into place. This requires $f$ to be
 injective, which is why the encoding carries a record of the
 computation's history. On a bounded trajectory of the normalized core
 defined for all real times with zero inhibitor and zero error, every
 clock period crosses the cleanup interval. Contraction over arbitrarily
 many past periods then forces workspace errors to vanish at the start
 of each cycle. This is the role of such trajectories in the all-state proof.
\end{enumerate}
Throughout, \emph{canonical} means the exact reference evolution of a
component during a correct computation.

\paragraph{A map of the section} The statements can be read in the
following order before any of the proofs.
\begin{description}
\item[\Cref{sec:encoding}] encodes a configuration as a point of a domain
 $\Dom\subset\R^4$ and a machine step as a piecewise-affine map $F_\Dom$.
 An infinite itinerary of $F_\Dom$ in $\Dom$ gives an infinite run of the
 machine (\cref{lem:itinerary}). Conversely, an infinite run has encodings
 that stay in an inner region $\Core$, with free parameters when the
 initial configuration is finite (\cref{lem:encode-run}). ReLU circuits
 compute the step map and an inverse on encodings (\cref{lem:circuits}).
\item[\Cref{sec:gadgets}] shows how a ReLU differential equation performs
 one arithmetic operation while a clock variable sweeps forward and back
 (\cref{lem:shear}), and introduces the clocks that schedule the
 operations.
\item[\Cref{sec:system,sec:parameters}] assemble the signed system and fix
 its rational parameters. Bounded entire solutions of the normalized core
 lie in a fixed box (\cref{lem:apriori}), and a cycle that starts from the
 canonical values performs one exact machine step (\cref{lem:canonical}).
\item[\Cref{sec:robust}] is the first half of the all-state argument. On
 bounded entire solutions the clock, the stall detector, the local clocks
 and the filter are determined
 (\cref{lem:clock,lem:stall,lem:filter}), so such a solution with zero
 error signal performs exact machine steps for all time
 (\cref{prop:entire}).
\item[\Cref{sec:controller}] is the second half. A comparison bound
 controls every solution (\cref{lem:comparison}), a solution that shuts
 down converges to zero (\cref{lem:shutdown}), and a solution that never
 shuts down has a bounded entire solution of the previous kind in its
 limit set (\cref{lem:controller}).
\item[\Cref{sec:realization}] represents the signed coordinates by
 nonnegative ones, which gives a vector field of the required form
 $-X+\sigma(AX)$ (\cref{lem:realization}).
\end{description}

\subsection{Encoding configurations and steps}
\label{sec:encoding}

Let $\Tm$ have state set $S$, alphabet $\Sigma=\{1,\dots,m\}$ and
designated blank $\sqcup\in\Sigma$. A configuration is described by a
\emph{label}, the pair of the current state and the scanned symbol, and
two \emph{stacks}: the symbols to the left of the head, nearest first, and
the symbols to the right of the head, nearest first. We enumerate the
labels as $1,\dots,Q$ with $Q=|S|\,m$, and write $\mathcal J$ for the set
of labels at which the transition function is defined. If $\mathcal J$ is
empty, $\Tm$ halts at once from every configuration; we then put
$d_\Tm=1$ and $A_\Tm=(0)$, for which $\dot x=-x$ is globally attractive,
and \cref{thm:flows} holds. From now on we assume $\mathcal J\neq\emptyset$.

\paragraph{Stacks} Put
\[
 B=8\bigl(m+Q(m+1)^2+1\bigr),\qquad P_i(u)=\frac{4i+u}{B}\quad(i\in\Sigma).
\]
A stack holding the word $i_1i_2\cdots i_n$ (top first) above an empty
bottom is encoded by $P_{i_1}\circ\dots\circ P_{i_n}(\theta)$, where the
\emph{bottom value} $\theta$ lies in the interval
\[
 J_0=\Bigl[\frac1{4B},\frac1{2B}\Bigr]
\]
that represents the empty stack. Symbol $i$ on top corresponds to the band
$J_i=P_i([0,1])=[4i/B,(4i+1)/B]$. The bands $J_0,J_1,\dots,J_m$ lie in
$(0,1)$ and are separated by gaps of length at least $3/B$; their union is
denoted $\mathcal V$. Reading and popping a stack value $u\in\mathcal V$
works as follows: if $u\in J_i$ with $i\ge1$, the top symbol is $i$ and
popping gives $Bu-4i$; if $u\in J_0$, the stack is empty, the symbol read
is the blank, and popping leaves $u$ unchanged. Pushing $i$ is $u\mapsto
P_i(u)$. An infinite stack $i_1i_2\cdots$ is encoded by
$\sum_{k\ge1}4i_kB^{-k}$; we will use such encodings only in the
deterministic part of the argument. This is a variant of the encoding of
Siegelmann and Sontag~\cite{SiegelmannSontag1995}.

\paragraph{The domain $\Dom$} An encoded configuration is a point
$x=(x_1,x_2,x_3,x_4)\in\R^4$, where $x_1$ is the label, represented by any
point of the interval $I_j=[j-\tfrac1{16},j+\tfrac1{16}]$, $x_2$ and $x_3$
are the left and right stack values, and $x_4$ is a \emph{history} value,
explained below. Let
\[
 \Dom=\Bigl(\bigcup_{j\in\mathcal J}I_j\Bigr)\times\mathcal V\times\mathcal V\times[0,1].
\]
For each label $j\in\{1,\dots,Q\}$ and each pair of bands $(J_{i_L},J_{i_R})$
we have a \emph{box} $I_j\times J_{i_L}\times J_{i_R}\times[0,1]$. There are
$Q(m+1)^2$ boxes; we number them $k=1,\dots,Q(m+1)^2$ in a fixed order. The
boxes with $j\in\mathcal J$ partition $\Dom$; boxes with $j\notin\mathcal J$
lie outside $\Dom$. Distinct boxes are at distance at least $1/B$ in some
coordinate.

\paragraph{The step map} On the box with number $k$, label $j\in\mathcal J$
and bands $(i_L,i_R)$, define an affine map $F_k$ as follows. Let the
transition at label $j$ write the symbol $a$, move the head right, left or
not at all, and enter state $s'$.
\begin{itemize}
\item If the head moves right, the written symbol is pushed on the left
 stack, $x_2\mapsto P_a(x_2)$, and the new scanned symbol is popped from
 the right stack: if $i_R\ge1$ then $x_3\mapsto Bx_3-4i_R$ and the new
 scanned symbol is $i_R$; if $i_R=0$ then $x_3$ is unchanged and the new
 scanned symbol is the blank. If the head moves left, the roles of the
 stacks are exchanged. If it does not move, the stacks are unchanged and
 the new scanned symbol is $a$.
\item The label coordinate is translated, $x_1\mapsto x_1+(j'-j)$, where
 $j'$ is the label of $s'$ and the new scanned symbol. Thus the offset of
 $x_1$ within its interval is preserved.
\item The history value records the box: $x_4\mapsto(x_4+4k)/B$.
\end{itemize}
For boxes with $j\notin\mathcal J$ let $F_k$ fix $x_1,x_2,x_3$ and still
apply $x_4\mapsto(x_4+4k)/B$; these boxes lie outside $\Dom$ and are
included only so that the construction below is uniform. Let
$F_\Dom\colon\Dom\to\R^4$ be the map equal to $F_k$ on the box $k$. Each
$F_k$ is affine with a diagonal linear part with positive entries, so it
maps its box onto a box. The images of different boxes have history
coordinates in the disjoint intervals $[4k/B,(4k+1)/B]$, which are
separated by gaps of length $3/B$. Hence $F_\Dom$ is injective: the history
coordinate makes the step map invertible, which ordinary Turing machine
steps are not.

An \emph{itinerary} of a map $F$ is a sequence $x^{(0)},x^{(1)},\dots$ with
$x^{(n+1)}=F(x^{(n)})$ for all $n$; it is an itinerary \emph{in} a set if
all its points lie in that set.
The domain $\Dom$ contains numerical values that do not encode any tape.
The next lemma handles this issue: staying in $\Dom$ forever forces every
successive symbol read by the map to be consistent with one fixed tape.

\begin{lemma}[Itineraries are computations]\label{lem:itinerary}
If $F_\Dom$ has an infinite itinerary in $\Dom$, then $\Tm$ has an infinite
run.
\end{lemma}

\begin{proof}
Let $x^{(0)},x^{(1)},\dots$ be the itinerary. We follow the right stack;
the left stack is treated in the same way. Define a sequence
$\rho_0,\rho_1,\dots$, finite or infinite, by $\rho_0=x^{(0)}_3$ and, as
long as $\rho_k\in\mathcal V$: if $\rho_k\in J_i$ with $i\ge1$, let
$\iota_k=i$ and $\rho_{k+1}=B\rho_k-4i$; if $\rho_k\in J_0$, let
$\iota_k=\sqcup$ and $\rho_{k+1}=\rho_k$. These are the symbols of the
initial right stack, as far as they can be read. We claim that for every
$n$ there are a word $w_n$ (the symbols pushed during the first $n$ steps
and not yet popped) and an index $k_n$ such that
$x_3^{(n)}=P_{w_n}(\rho_{k_n})$, where $P_w$ denotes the composition of the
push maps along~$w$. For $n=0$ take $w_0$ empty and $k_0=0$. A push
replaces $w_n$ by $iw_n$. Consider a pop. If $w_n=iw'$ is nonempty, then
$x_3^{(n)}=P_i(P_{w'}(\rho_{k_n}))\in J_i$, because $P_{w'}$ maps $[0,1]$
into itself and every $\rho_k$ lies in $[0,1]$; so the symbol read is $i$,
and the pop returns $P_{w'}(\rho_{k_n})$. If $w_n$ is empty, then
$x_3^{(n)}=\rho_{k_n}$, which lies in $\mathcal V$ because
$x^{(n)}\in\Dom$; the symbol read is $\iota_{k_n}$, and the pop returns
$\rho_{k_n+1}$. This proves the claim, and shows that the symbols read
from the right stack during the itinerary are $\iota_0,\iota_1,\dots$ in
the order in which positions of the initial stack are first exposed. If
some $\rho_k$ lies in $J_0$ then all later $\rho$'s equal it, and all
further exposed positions are blank.

Now define a configuration of $\Tm$: its state and scanned symbol are given
by the label $j$ with $x_1^{(0)}\in I_j$; the cells to the right of the
head carry $\iota_0,\iota_1,\dots$ as far as these are defined, and
arbitrary symbols beyond; the cells to the left are defined in the same
way from the left stack. By the claim and the definition of $F_\Dom$, the
run of $\Tm$ from this configuration reads, at every step, the same symbols
as the itinerary, so it performs the same transitions. Since every $x^{(n)}$
has a label in $\mathcal J$, none of these transitions is a halt, and the
run is infinite.
\end{proof}

Note that the lemma does not claim that every point of $\Dom$ encodes a
configuration, nor that $F_\Dom$ maps $\Dom$ into $\Dom$: a point of $\Dom$
may pop into a gap between bands, and then its image is not in $\Dom$.

\paragraph{The inner region $\Core$} We choose the encodings of genuine
configurations in a smaller region, at positive distance from the
boundary of $\Dom$. Put
\[
 J_0^\circ=\Bigl[\frac{5}{16B},\frac{7}{16B}\Bigr],\qquad
 J_i^\circ=P_i\Bigl(\Bigl[\frac1{8B},\frac34\Bigr]\Bigr),\qquad
 \mathcal V^\circ=\bigcup_{i=0}^mJ_i^\circ,
\]
and
\[
 \Core=\Bigl(\bigcup_{j\in\mathcal J}\bigl[j-\tfrac1{32},j+\tfrac1{32}\bigr]\Bigr)
 \times\mathcal V^\circ\times\mathcal V^\circ\times\Bigl[\frac1{2B},\frac34\Bigr].
\]
Each band of $\Core$ lies in the interior of the corresponding band of
$\Dom$, at distance at least $1/(8B^2)$ from its boundary.

\begin{lemma}[Encodings of runs]\label{lem:encode-run}
Let $\mathfrak c_0,\mathfrak c_1,\dots$ be an infinite run of $\Tm$. Then
there is $x^{(0)}\in\Core$ such that $x^{(n)}=F_\Dom^n(x^{(0)})$ lies in
$\Core$ and encodes $\mathfrak c_n$ for every $n$. If $\mathfrak c_0$ is
finite, $x^{(0)}$ can be chosen with finite stack words above empty
bottoms. Its free \emph{encoding parameters} $\theta=(\theta_1,\dots,
\theta_4)$ (the offset of $x_1$ within its label interval, the two bottom
values and the initial history value), can then be chosen in an open box
$\Theta\subset\R^4$ without affecting this conclusion.
\end{lemma}

\begin{proof}
Encode each stack of $\mathfrak c_0$ either by an infinite word (always
possible) or, if it contains finitely many nonblank symbols, by the finite
word up to its last nonblank symbol above an empty bottom with bottom
value in the interior of $J_0^\circ$. Take the offset of $x_1$ in
$(-\frac1{32},\frac1{32})$ and the history value in
$(\frac1{2B},\frac34)$. An infinite word has a value in
$[4/(B-1),4m/(B-1)]\subset[\frac1{8B},\frac34]$, and a finite word above
an empty bottom with bottom value in $J_0^\circ$ has a value in
$J_0^\circ$ (if empty) or in $[4/B,(4m+1)/B]\subset[\frac1{8B},\frac34]$;
the inclusions use $B\ge8m+16$. Hence every stack value of such an
encoding lies in a band $J_i^\circ$, and the stack below the top symbol is
encoded by a value in $[\frac1{8B},\frac34]$. Pushes and pops map such
encodings to encodings of the same kind and implement the stack operations
of $\Tm$ exactly. The history value after a step lies in
$[4k/B,(4k+1)/B]\subset[\frac1{2B},\frac34]$, because $4Q(m+1)^2+1\le
\frac34B$. So every $x^{(n)}$ lies in $\Core$ and encodes $\mathfrak c_n$.
Varying the bottom values, the offset or the initial history in the
indicated open intervals keeps every coordinate of every $x^{(n)}$ in the
same band of $\Core$, so the conclusion persists.
\end{proof}

These free parameters explain the finite-configuration requirement in
\cref{prop:machines}(b). An infinite stack fixes an infinite digit
sequence. A finite stack leaves its bottom value free in an interval,
and the four encoding parameters together range over an open box.
There is no restoring force that returns the machine register to one
particular encoding. Instead, \cref{sec:unstable} interprets small register
perturbations as changes in the encoding parameters of the same run.
The error estimates keep those parameters inside~$\Theta$.

\paragraph{ReLU circuits} A \emph{ReLU circuit} with input $x\in\R^n$
is a straight-line program $\zeta_1=\sigma(\ell_1(x)),\
\zeta_2=\sigma(\ell_2(x,\zeta_1)),\ \dots,\
\zeta_N=\sigma(\ell_N(x,\zeta_1,\dots,\zeta_{N-1}))$, followed by an affine
output $\ell_{\mathrm{out}}(x,\zeta)$, where all $\ell$'s are affine with
rational coefficients. It computes a continuous piecewise-affine function.
Maxima and minima are available, since $\max\{a,b\}=b+\sigma(a-b)$ and
$\min\{a,b\}=a-\sigma(a-b)$.

\begin{lemma}[Circuits for the step map]\label{lem:circuits}
From $\Tm$ one can compute ReLU circuits for continuous piecewise-affine
maps $f,\check f\colon\R^4\to\R^4$ such that $f=F_\Dom$ on $\Dom$ and
$\check f(f(x))=x$ for every $x\in\Dom$.
\end{lemma}

\begin{proof}
Let the boxes be $\mathcal B_k=\prod_{i=1}^4[a_{ki},b_{ki}]$. For a box $\mathcal B_k$ let
\[
 \mathrm{dist}_k(x)=\max\bigl\{0,\ a_{ki}-x_i,\ x_i-b_{ki}:i=1,\dots,4\bigr\},
 \qquad \mathrm{ind}_k(x)=\sigma\bigl(1-B\,\mathrm{dist}_k(x)\bigr).
\]
Then $\mathrm{ind}_k=1$ on $\mathcal B_k$ and $\mathrm{ind}_k=0$ on every other box, since distinct
boxes are at distance at least $1/B$ in some coordinate. For a coordinate
$F_{k,i}(x)=\gamma_0+\sum_l\gamma_lx_l$ of $F_k$, the number
$M_{ki}=|\gamma_0|+\sum_l|\gamma_l|\max\{|a_{kl}|,|b_{kl}|\}$ bounds
$|F_{k,i}|$ on $\mathcal B_k$. The clamped function
\[
 L_{ki}(x)=\min\bigl\{M_{ki}\mathrm{ind}_k(x),\ \max\{-M_{ki}\mathrm{ind}_k(x),F_{k,i}(x)\}\bigr\}
\]
equals $F_{k,i}$ on $\mathcal B_k$ and vanishes on every other box. Hence
$f_i=\sum_kL_{ki}$ is a ReLU circuit with $f=F_\Dom$ on $\Dom$. The image
boxes $F_k(\mathcal B_k)$ are again boxes, separated by at least $1/B$ in the
history coordinate, and the same formula applied to the affine maps
$F_k^{-1}$ on the image boxes gives a circuit $\check f$ with
$\check f=F_k^{-1}$ on $F_k(\mathcal B_k)$. Hence $\check f(f(x))=x$ on $\Dom$. All
bounds and coefficients are obtained by finite rational arithmetic.
\end{proof}

\Cref{lem:itinerary,lem:encode-run} give the two properties of the encoding
that we use: if $\Tm$ is mortal, $f$ has no infinite itinerary in $\Dom$;
if $\Tm$ has an infinite run, $f$ has an infinite itinerary in $\Core$.

\subsection{Building blocks in continuous time}
\label{sec:gadgets}

We now describe how a differential equation built from ReLU functions
evaluates a circuit. Pulses implement one arithmetic operation; local
clocks schedule these operations without external timing. In this
subsection time is \emph{computational time}: later we multiply these
rates by $\varepsilon$ and put the computation on a common scale that,
along the intended simulation, grows at rate $1/4$. The normalized
computation follows the trajectories described here, with time rescaled.

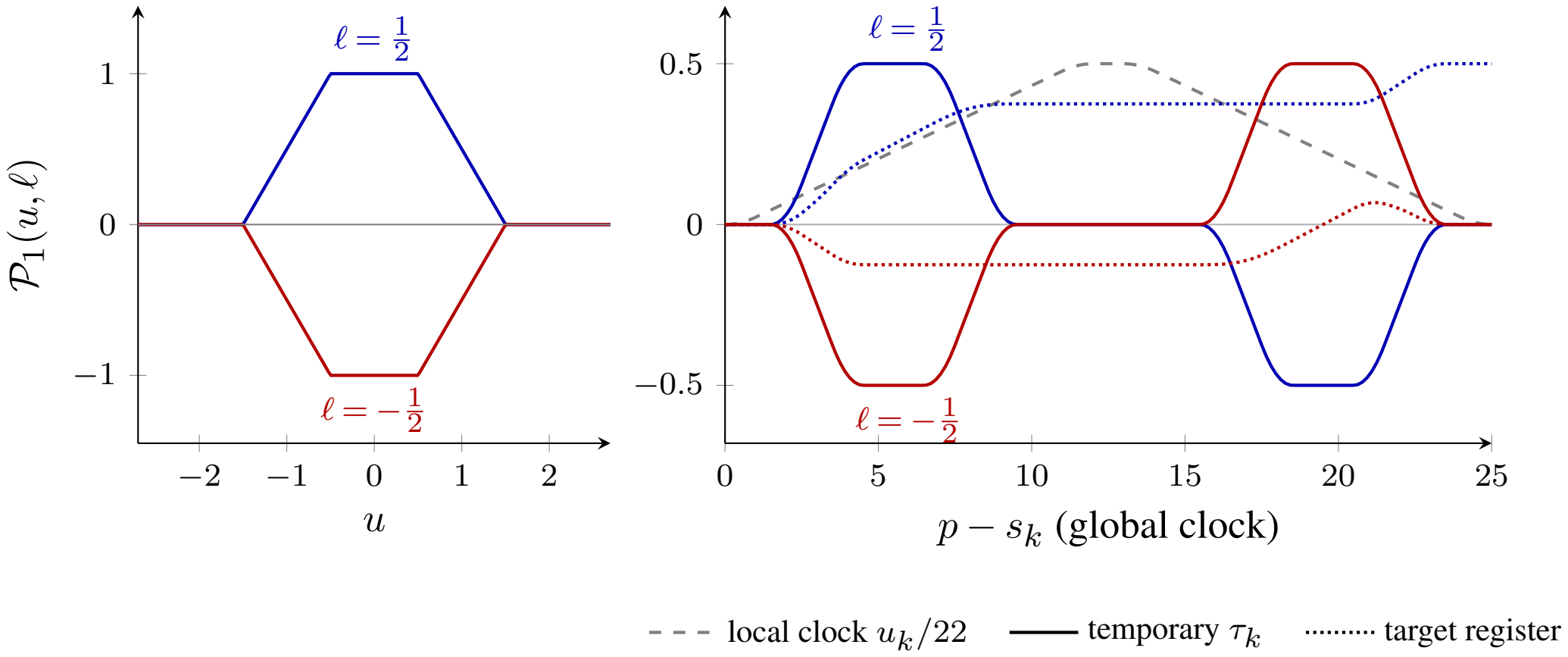
\begin{figure}[t]
\centering
\begin{tikzpicture}
\begin{axis}[name=left, width=0.40\textwidth, height=5.4cm,
  xmin=-2.7, xmax=2.7, ymin=-1.45, ymax=1.45,
  axis lines=left, xlabel={$u$}, ylabel={$\pulse_1(u,\ell)$},
  xtick={-2,-1,0,1,2}, ytick={-1,0,1},
  tick label style={font=\scriptsize}, label style={font=\small},
  samples=241, domain=-2.7:2.7, clip=false]
\addplot[blue!70!black, thick] {max(x+1.5,0)-max(x+0.5,0)-max(x-0.5,0)+max(x-1.5,0)};
\addplot[red!70!black, thick] {-(max(x+1.5,0)-max(x+0.5,0)-max(x-0.5,0)+max(x-1.5,0))};
\addplot[gray, thin] coordinates {(-2.7,0) (2.7,0)};
\node[blue!70!black, font=\scriptsize, above] at (axis cs:0,1) {$\ell=\tfrac12$};
\node[red!70!black, font=\scriptsize, below] at (axis cs:0,-1) {$\ell=-\tfrac12$};
\end{axis}
\begin{axis}[at={(left.east)}, anchor=west, xshift=1.0cm,
  width=0.58\textwidth, height=5.4cm,
  xmin=0, xmax=25, ymin=-0.68, ymax=0.68,
  axis lines=left, xlabel={$p-s_k$ (global clock)},
  xtick={0,5,10,15,20,25}, ytick={-0.5,0,0.5},
  tick label style={font=\scriptsize}, label style={font=\small},
  legend style={font=\scriptsize, at={(0.5,-0.36)}, anchor=north,
    legend columns=3, draw=none, /tikz/every even column/.append style={column sep=8pt}},
  legend cell align=left, clip=false]
\addlegendimage{gray, thick, dashed}\addlegendentry{local clock $u_k/22$}
\addlegendimage{black, thick}\addlegendentry{temporary $\tau_k$}
\addlegendimage{black, thick, densely dotted}\addlegendentry{target register}
\addplot[forget plot, gray!60, thin] coordinates {(0,0) (25,0)};
\addplot[forget plot,gray,thick,dashed] coordinates {(0.000,0.0000) (0.156,0.0006) (0.312,0.0022) (0.469,0.0050) (0.625,0.0089) (0.781,0.0138) (0.938,0.0200) (1.094,0.0270) (1.250,0.0341) (1.406,0.0412) (1.562,0.0483) (1.719,0.0554) (1.875,0.0625) (2.031,0.0696) (2.188,0.0767) (2.344,0.0838) (2.500,0.0909) (2.656,0.0980) (2.812,0.1051) (2.969,0.1122) (3.125,0.1193) (3.281,0.1264) (3.438,0.1335) (3.594,0.1406) (3.750,0.1477) (3.906,0.1548) (4.062,0.1620) (4.219,0.1691) (4.375,0.1762) (4.531,0.1832) (4.688,0.1903) (4.844,0.1974) (5.000,0.2046) (5.156,0.2117) (5.312,0.2188) (5.469,0.2258) (5.625,0.2329) (5.781,0.2401) (5.938,0.2472) (6.094,0.2542) (6.250,0.2614) (6.406,0.2685) (6.562,0.2756) (6.719,0.2827) (6.875,0.2898) (7.031,0.2969) (7.188,0.3040) (7.344,0.3111) (7.500,0.3182) (7.656,0.3253) (7.812,0.3324) (7.969,0.3395) (8.125,0.3466) (8.281,0.3537) (8.438,0.3608) (8.594,0.3679) (8.750,0.3750) (8.906,0.3821) (9.062,0.3892) (9.219,0.3963) (9.375,0.4034) (9.531,0.4105) (9.688,0.4176) (9.844,0.4247) (10.000,0.4318) (10.156,0.4389) (10.312,0.4460) (10.469,0.4531) (10.625,0.4602) (10.781,0.4673) (10.938,0.4744) (11.094,0.4814) (11.250,0.4872) (11.406,0.4920) (11.562,0.4956) (11.719,0.4982) (11.875,0.4996) (12.031,0.5000) (12.188,0.5000) (12.344,0.5000) (12.500,0.5000) (12.656,0.5000) (12.812,0.5000) (12.969,0.5000) (13.125,0.4996) (13.281,0.4982) (13.438,0.4956) (13.594,0.4920) (13.750,0.4872) (13.906,0.4814) (14.062,0.4744) (14.219,0.4673) (14.375,0.4602) (14.531,0.4531) (14.688,0.4460) (14.844,0.4389) (15.000,0.4318) (15.156,0.4247) (15.312,0.4176) (15.469,0.4105) (15.625,0.4034) (15.781,0.3963) (15.938,0.3892) (16.094,0.3821) (16.250,0.3750) (16.406,0.3679) (16.562,0.3608) (16.719,0.3537) (16.875,0.3466) (17.031,0.3395) (17.188,0.3324) (17.344,0.3253) (17.500,0.3182) (17.656,0.3111) (17.812,0.3040) (17.969,0.2969) (18.125,0.2898) (18.281,0.2827) (18.438,0.2756) (18.594,0.2685) (18.750,0.2614) (18.906,0.2542) (19.062,0.2472) (19.219,0.2401) (19.375,0.2329) (19.531,0.2258) (19.688,0.2188) (19.844,0.2117) (20.000,0.2046) (20.156,0.1974) (20.312,0.1903) (20.469,0.1832) (20.625,0.1762) (20.781,0.1691) (20.938,0.1620) (21.094,0.1548) (21.250,0.1477) (21.406,0.1406) (21.562,0.1335) (21.719,0.1264) (21.875,0.1193) (22.031,0.1122) (22.188,0.1051) (22.344,0.0980) (22.500,0.0909) (22.656,0.0838) (22.812,0.0767) (22.969,0.0696) (23.125,0.0625) (23.281,0.0554) (23.438,0.0483) (23.594,0.0412) (23.750,0.0341) (23.906,0.0270) (24.062,0.0200) (24.219,0.0138) (24.375,0.0089) (24.531,0.0050) (24.688,0.0022) (24.844,0.0006) (25.000,0.0000)};
\addplot[forget plot,blue!70!black,thick] coordinates {(0.000,0.0000) (0.156,0.0000) (0.312,0.0000) (0.469,0.0000) (0.625,0.0000) (0.781,0.0000) (0.938,0.0000) (1.094,0.0000) (1.250,0.0000) (1.406,0.0000) (1.562,0.0005) (1.719,0.0060) (1.875,0.0176) (2.031,0.0353) (2.188,0.0591) (2.344,0.0890) (2.500,0.1250) (2.656,0.1641) (2.812,0.2031) (2.969,0.2422) (3.125,0.2812) (3.281,0.3203) (3.438,0.3594) (3.594,0.3973) (3.750,0.4297) (3.906,0.4559) (4.062,0.4761) (4.219,0.4901) (4.375,0.4980) (4.531,0.5000) (4.688,0.5000) (4.844,0.5000) (5.000,0.5000) (5.156,0.5000) (5.312,0.5000) (5.469,0.5000) (5.625,0.5000) (5.781,0.5000) (5.938,0.5000) (6.094,0.5000) (6.250,0.5000) (6.406,0.5000) (6.562,0.4995) (6.719,0.4940) (6.875,0.4824) (7.031,0.4647) (7.188,0.4409) (7.344,0.4110) (7.500,0.3750) (7.656,0.3359) (7.812,0.2969) (7.969,0.2578) (8.125,0.2188) (8.281,0.1797) (8.438,0.1406) (8.594,0.1027) (8.750,0.0703) (8.906,0.0441) (9.062,0.0239) (9.219,0.0099) (9.375,0.0020) (9.531,0.0000) (9.688,0.0000) (9.844,0.0000) (10.000,0.0000) (10.156,0.0000) (10.312,0.0000) (10.469,0.0000) (10.625,0.0000) (10.781,0.0000) (10.938,0.0000) (11.094,0.0000) (11.250,0.0000) (11.406,0.0000) (11.562,0.0000) (11.719,0.0000) (11.875,0.0000) (12.031,0.0000) (12.188,0.0000) (12.344,0.0000) (12.500,0.0000) (12.656,0.0000) (12.812,0.0000) (12.969,0.0000) (13.125,0.0000) (13.281,0.0000) (13.438,0.0000) (13.594,0.0000) (13.750,0.0000) (13.906,0.0000) (14.062,0.0000) (14.219,0.0000) (14.375,0.0000) (14.531,0.0000) (14.688,0.0000) (14.844,0.0000) (15.000,0.0000) (15.156,0.0000) (15.312,0.0000) (15.469,0.0000) (15.625,-0.0020) (15.781,-0.0099) (15.938,-0.0239) (16.094,-0.0441) (16.250,-0.0703) (16.406,-0.1027) (16.562,-0.1406) (16.719,-0.1797) (16.875,-0.2187) (17.031,-0.2578) (17.188,-0.2969) (17.344,-0.3359) (17.500,-0.3750) (17.656,-0.4110) (17.812,-0.4409) (17.969,-0.4647) (18.125,-0.4824) (18.281,-0.4940) (18.438,-0.4995) (18.594,-0.5000) (18.750,-0.5000) (18.906,-0.5000) (19.062,-0.5000) (19.219,-0.5000) (19.375,-0.5000) (19.531,-0.5000) (19.688,-0.5000) (19.844,-0.5000) (20.000,-0.5000) (20.156,-0.5000) (20.312,-0.5000) (20.469,-0.5000) (20.625,-0.4980) (20.781,-0.4901) (20.938,-0.4761) (21.094,-0.4559) (21.250,-0.4297) (21.406,-0.3973) (21.562,-0.3594) (21.719,-0.3203) (21.875,-0.2812) (22.031,-0.2422) (22.188,-0.2031) (22.344,-0.1641) (22.500,-0.1250) (22.656,-0.0890) (22.812,-0.0591) (22.969,-0.0353) (23.125,-0.0176) (23.281,-0.0060) (23.438,-0.0005) (23.594,0.0000) (23.750,0.0000) (23.906,0.0000) (24.062,0.0000) (24.219,0.0000) (24.375,0.0000) (24.531,0.0000) (24.688,0.0000) (24.844,0.0000) (25.000,0.0000)};
\addplot[forget plot,blue!70!black,thick,densely dotted] coordinates {(0.000,0.0000) (0.156,0.0000) (0.312,0.0000) (0.469,0.0000) (0.625,0.0000) (0.781,0.0000) (0.938,0.0000) (1.094,0.0000) (1.250,0.0000) (1.406,0.0000) (1.562,0.0001) (1.719,0.0015) (1.875,0.0046) (2.031,0.0094) (2.188,0.0161) (2.344,0.0248) (2.500,0.0354) (2.656,0.0474) (2.812,0.0601) (2.969,0.0733) (3.125,0.0872) (3.281,0.1016) (3.438,0.1167) (3.594,0.1321) (3.750,0.1467) (3.906,0.1602) (4.062,0.1725) (4.219,0.1836) (4.375,0.1933) (4.531,0.2016) (4.688,0.2094) (4.844,0.2172) (5.000,0.2250) (5.156,0.2328) (5.312,0.2406) (5.469,0.2484) (5.625,0.2563) (5.781,0.2641) (5.938,0.2719) (6.094,0.2797) (6.250,0.2875) (6.406,0.2953) (6.562,0.3031) (6.719,0.3109) (6.875,0.3185) (7.031,0.3259) (7.188,0.3330) (7.344,0.3397) (7.500,0.3458) (7.656,0.3514) (7.812,0.3563) (7.969,0.3607) (8.125,0.3644) (8.281,0.3675) (8.438,0.3700) (8.594,0.3719) (8.750,0.3732) (8.906,0.3741) (9.062,0.3747) (9.219,0.3749) (9.375,0.3750) (9.531,0.3750) (9.688,0.3750) (9.844,0.3750) (10.000,0.3750) (10.156,0.3750) (10.312,0.3750) (10.469,0.3750) (10.625,0.3750) (10.781,0.3750) (10.938,0.3750) (11.094,0.3750) (11.250,0.3750) (11.406,0.3750) (11.562,0.3750) (11.719,0.3750) (11.875,0.3750) (12.031,0.3750) (12.188,0.3750) (12.344,0.3750) (12.500,0.3750) (12.656,0.3750) (12.812,0.3750) (12.969,0.3750) (13.125,0.3750) (13.281,0.3750) (13.438,0.3750) (13.594,0.3750) (13.750,0.3750) (13.906,0.3750) (14.062,0.3750) (14.219,0.3750) (14.375,0.3750) (14.531,0.3750) (14.688,0.3750) (14.844,0.3750) (15.000,0.3750) (15.156,0.3750) (15.312,0.3750) (15.469,0.3750) (15.625,0.3750) (15.781,0.3750) (15.938,0.3750) (16.094,0.3750) (16.250,0.3750) (16.406,0.3750) (16.562,0.3750) (16.719,0.3750) (16.875,0.3750) (17.031,0.3750) (17.188,0.3750) (17.344,0.3750) (17.500,0.3750) (17.656,0.3750) (17.812,0.3750) (17.969,0.3750) (18.125,0.3750) (18.281,0.3750) (18.438,0.3750) (18.594,0.3750) (18.750,0.3750) (18.906,0.3750) (19.062,0.3750) (19.219,0.3750) (19.375,0.3750) (19.531,0.3750) (19.688,0.3750) (19.844,0.3750) (20.000,0.3750) (20.156,0.3750) (20.312,0.3750) (20.469,0.3750) (20.625,0.3755) (20.781,0.3775) (20.938,0.3810) (21.094,0.3860) (21.250,0.3926) (21.406,0.4007) (21.562,0.4102) (21.719,0.4199) (21.875,0.4297) (22.031,0.4395) (22.188,0.4492) (22.344,0.4590) (22.500,0.4688) (22.656,0.4778) (22.812,0.4852) (22.969,0.4912) (23.125,0.4956) (23.281,0.4985) (23.438,0.4999) (23.594,0.5000) (23.750,0.5000) (23.906,0.5000) (24.062,0.5000) (24.219,0.5000) (24.375,0.5000) (24.531,0.5000) (24.688,0.5000) (24.844,0.5000) (25.000,0.5000)};
\addplot[forget plot,red!70!black,thick] coordinates {(0.000,0.0000) (0.156,0.0000) (0.312,0.0000) (0.469,0.0000) (0.625,0.0000) (0.781,0.0000) (0.938,0.0000) (1.094,0.0000) (1.250,0.0000) (1.406,0.0000) (1.562,-0.0005) (1.719,-0.0060) (1.875,-0.0176) (2.031,-0.0353) (2.188,-0.0591) (2.344,-0.0890) (2.500,-0.1250) (2.656,-0.1641) (2.812,-0.2031) (2.969,-0.2422) (3.125,-0.2812) (3.281,-0.3203) (3.438,-0.3594) (3.594,-0.3973) (3.750,-0.4297) (3.906,-0.4559) (4.062,-0.4761) (4.219,-0.4901) (4.375,-0.4980) (4.531,-0.5000) (4.688,-0.5000) (4.844,-0.5000) (5.000,-0.5000) (5.156,-0.5000) (5.312,-0.5000) (5.469,-0.5000) (5.625,-0.5000) (5.781,-0.5000) (5.938,-0.5000) (6.094,-0.5000) (6.250,-0.5000) (6.406,-0.5000) (6.562,-0.4995) (6.719,-0.4940) (6.875,-0.4824) (7.031,-0.4647) (7.188,-0.4409) (7.344,-0.4110) (7.500,-0.3750) (7.656,-0.3359) (7.812,-0.2969) (7.969,-0.2578) (8.125,-0.2187) (8.281,-0.1797) (8.438,-0.1406) (8.594,-0.1027) (8.750,-0.0703) (8.906,-0.0441) (9.062,-0.0239) (9.219,-0.0099) (9.375,-0.0020) (9.531,0.0000) (9.688,0.0000) (9.844,0.0000) (10.000,0.0000) (10.156,0.0000) (10.312,0.0000) (10.469,0.0000) (10.625,0.0000) (10.781,0.0000) (10.938,0.0000) (11.094,0.0000) (11.250,0.0000) (11.406,0.0000) (11.562,0.0000) (11.719,0.0000) (11.875,0.0000) (12.031,0.0000) (12.188,0.0000) (12.344,0.0000) (12.500,0.0000) (12.656,0.0000) (12.812,0.0000) (12.969,0.0000) (13.125,0.0000) (13.281,0.0000) (13.438,0.0000) (13.594,0.0000) (13.750,0.0000) (13.906,0.0000) (14.062,0.0000) (14.219,0.0000) (14.375,0.0000) (14.531,0.0000) (14.688,0.0000) (14.844,0.0000) (15.000,0.0000) (15.156,0.0000) (15.312,0.0000) (15.469,0.0000) (15.625,0.0020) (15.781,0.0099) (15.938,0.0239) (16.094,0.0441) (16.250,0.0703) (16.406,0.1027) (16.562,0.1406) (16.719,0.1797) (16.875,0.2187) (17.031,0.2578) (17.188,0.2969) (17.344,0.3359) (17.500,0.3750) (17.656,0.4110) (17.812,0.4409) (17.969,0.4647) (18.125,0.4824) (18.281,0.4940) (18.438,0.4995) (18.594,0.5000) (18.750,0.5000) (18.906,0.5000) (19.062,0.5000) (19.219,0.5000) (19.375,0.5000) (19.531,0.5000) (19.688,0.5000) (19.844,0.5000) (20.000,0.5000) (20.156,0.5000) (20.312,0.5000) (20.469,0.5000) (20.625,0.4980) (20.781,0.4901) (20.938,0.4761) (21.094,0.4559) (21.250,0.4297) (21.406,0.3973) (21.562,0.3594) (21.719,0.3203) (21.875,0.2813) (22.031,0.2422) (22.188,0.2031) (22.344,0.1641) (22.500,0.1250) (22.656,0.0890) (22.812,0.0591) (22.969,0.0353) (23.125,0.0176) (23.281,0.0060) (23.438,0.0005) (23.594,0.0000) (23.750,0.0000) (23.906,0.0000) (24.062,0.0000) (24.219,0.0000) (24.375,0.0000) (24.531,0.0000) (24.688,0.0000) (24.844,0.0000) (25.000,0.0000)};
\addplot[forget plot,red!70!black,thick,densely dotted] coordinates {(0.000,0.0000) (0.156,0.0000) (0.312,0.0000) (0.469,0.0000) (0.625,0.0000) (0.781,0.0000) (0.938,0.0000) (1.094,0.0000) (1.250,0.0000) (1.406,0.0000) (1.562,-0.0001) (1.719,-0.0015) (1.875,-0.0044) (2.031,-0.0088) (2.188,-0.0148) (2.344,-0.0222) (2.500,-0.0312) (2.656,-0.0410) (2.812,-0.0508) (2.969,-0.0605) (3.125,-0.0703) (3.281,-0.0801) (3.438,-0.0898) (3.594,-0.0993) (3.750,-0.1074) (3.906,-0.1140) (4.062,-0.1190) (4.219,-0.1225) (4.375,-0.1245) (4.531,-0.1250) (4.688,-0.1250) (4.844,-0.1250) (5.000,-0.1250) (5.156,-0.1250) (5.312,-0.1250) (5.469,-0.1250) (5.625,-0.1250) (5.781,-0.1250) (5.938,-0.1250) (6.094,-0.1250) (6.250,-0.1250) (6.406,-0.1250) (6.562,-0.1250) (6.719,-0.1250) (6.875,-0.1250) (7.031,-0.1250) (7.188,-0.1250) (7.344,-0.1250) (7.500,-0.1250) (7.656,-0.1250) (7.812,-0.1250) (7.969,-0.1250) (8.125,-0.1250) (8.281,-0.1250) (8.438,-0.1250) (8.594,-0.1250) (8.750,-0.1250) (8.906,-0.1250) (9.062,-0.1250) (9.219,-0.1250) (9.375,-0.1250) (9.531,-0.1250) (9.688,-0.1250) (9.844,-0.1250) (10.000,-0.1250) (10.156,-0.1250) (10.312,-0.1250) (10.469,-0.1250) (10.625,-0.1250) (10.781,-0.1250) (10.938,-0.1250) (11.094,-0.1250) (11.250,-0.1250) (11.406,-0.1250) (11.562,-0.1250) (11.719,-0.1250) (11.875,-0.1250) (12.031,-0.1250) (12.188,-0.1250) (12.344,-0.1250) (12.500,-0.1250) (12.656,-0.1250) (12.812,-0.1250) (12.969,-0.1250) (13.125,-0.1250) (13.281,-0.1250) (13.438,-0.1250) (13.594,-0.1250) (13.750,-0.1250) (13.906,-0.1250) (14.062,-0.1250) (14.219,-0.1250) (14.375,-0.1250) (14.531,-0.1250) (14.688,-0.1250) (14.844,-0.1250) (15.000,-0.1250) (15.156,-0.1250) (15.312,-0.1250) (15.469,-0.1250) (15.625,-0.1250) (15.781,-0.1249) (15.938,-0.1247) (16.094,-0.1241) (16.250,-0.1232) (16.406,-0.1219) (16.562,-0.1200) (16.719,-0.1175) (16.875,-0.1144) (17.031,-0.1107) (17.188,-0.1063) (17.344,-0.1014) (17.500,-0.0958) (17.656,-0.0897) (17.812,-0.0830) (17.969,-0.0759) (18.125,-0.0685) (18.281,-0.0609) (18.438,-0.0531) (18.594,-0.0453) (18.750,-0.0375) (18.906,-0.0297) (19.062,-0.0219) (19.219,-0.0141) (19.375,-0.0062) (19.531,0.0016) (19.688,0.0094) (19.844,0.0172) (20.000,0.0250) (20.156,0.0328) (20.312,0.0406) (20.469,0.0484) (20.625,0.0558) (20.781,0.0615) (20.938,0.0655) (21.094,0.0678) (21.250,0.0682) (21.406,0.0665) (21.562,0.0630) (21.719,0.0585) (21.875,0.0535) (22.031,0.0478) (22.188,0.0415) (22.344,0.0346) (22.500,0.0271) (22.656,0.0197) (22.812,0.0134) (22.969,0.0082) (23.125,0.0042) (23.281,0.0015) (23.438,0.0001) (23.594,0.0000) (23.750,0.0000) (23.906,0.0000) (24.062,0.0000) (24.219,0.0000) (24.375,0.0000) (24.531,0.0000) (24.688,0.0000) (24.844,0.0000) (25.000,0.0000)};
\node[blue!70!black, font=\scriptsize, above] at (axis cs:6,0.5) {$\ell=\tfrac12$};
\node[red!70!black, font=\scriptsize, below] at (axis cs:6,-0.5) {$\ell=-\tfrac12$};
\end{axis}
\end{tikzpicture}
\caption{The implementation of a shear in \cref{lem:shear}, for $\ell=\frac12$ (blue) and
$\ell=-\frac12$ (red). Left: the pulse $\pulse_1(u,\ell)$ is a trapezoid of
area $4\ell$ supported in $|u|<1+|\ell|$. Right: one excursion of a local
clock (dashed, scaled) driven by the global clock, with the placement of
\cref{sec:parameters} for $D_k=\frac12$ ($\mu_1=2.5$, $\mu_2=7.5$,
$\beta_k=11$). The temporary register $\tau_k$ (solid) returns to zero, and the
target register (dotted, started at zero) ends at $\sigma(\ell)$, which is
$\frac12$ for $\ell=\frac12$ and $0$ for $\ell=-\frac12$.
The sampled numerical curves illustrate the identity proved in the lemma.}
\label{fig:shear}
\end{figure}

\paragraph{Pulses} For rational $K>0$ let
\[
 \pulse_K(u,\ell)=\sigma(u+K+\ell)-\sigma(u+K-\ell)-\sigma(u-K+\ell)+\sigma(u-K-\ell).
\]
For $\ell\ge0$, $\pulse_K(u,\ell)$ is the length of
$[u-\ell,u+\ell]\cap[-K,K]$; it is a trapezoid in $u$, supported in
$|u|<K+\ell$, and $\pulse_K(u,-\ell)=-\pulse_K(u,\ell)$. Hence
$|\pulse_K(u,\ell)|\le 2K$, $\pulse_K(u,\ell)$ has the sign of $\ell$, and
$\int_\R\pulse_K(u,\ell)\,\dd u=4K\ell$ (\cref{fig:shear}, left). The pulse
is useful because of this area identity: while the input $\ell$ is held
fixed, a unit-speed clock crossing the full support adds exactly
$4K\ell$ to a register that integrates the pulse. Its height and duration
may depend on $\ell$; only the area is prescribed by the identity.

\paragraph{Shears} A \emph{nonlinear shear} is a map $\vartheta\mapsto
\vartheta+c\,\sigma(\ell(\vartheta))$ on a vector of registers, where $c$
is a rational vector and $\ell$ is a rational affine form that does not
depend on the registers changed by $c$ (those with $c_i\neq0$). Such a map
is invertible. A \emph{linear shear} $\vartheta\mapsto\vartheta+c\,
\ell(\vartheta)$, with the same condition, is the composition of the two
nonlinear shears $\vartheta\mapsto\vartheta+c\,\sigma(\ell(\vartheta))$ and
$\vartheta\mapsto\vartheta-c\,\sigma(-\ell(\vartheta))$, because
$t=\sigma(t)-\sigma(-t)$; we always implement linear shears in this way.
Nonlinear shears are implemented by the following equations, in which $\ell$
is held fixed while a clock variable $u$ sweeps forward and back
(\cref{fig:shear}, right). The idea is this. A temporary $\tau$ is driven
by two pulses of opposite signs, so that it rises to $\ell$ as $u$ crosses
the first pulse, stays there, and falls back to $0$ as $u$ crosses the
second; on the way back the same happens with $-\ell$. Over the two
passes, the area under the positive part $\sigma(\tau)$ is
$|\ell|\Delta$. A register that integrates
$\sigma(\tau)/(2\Delta)$, plus a small multiple of the first pulse that
contributes $\ell/2$ over the two passes, gains
$\frac12|\ell|+\frac12\ell=\sigma(\ell)$.

\begin{lemma}[Implementing a shear]\label{lem:shear}
Let $D\ge0$ and $0<\mu_1<\mu_2$ with $\Delta=\mu_2-\mu_1\ge2(1+D)$, and let
$|\ell|\le D$ be constant. Let $u(t)$, $t_0\le t\le t_1$, stay outside
the interval $I=[\mu_1-1-D,\mu_2+1+D]$ except during two crossings: $u$
lies below $I$ at time $t_0$, crosses $I$ upwards with $u'=1$, stays above
$I$, crosses $I$ downwards with $u'=-1$, and then stays below $I$. Let
\[
 \tau'=\tfrac14\bigl(\pulse_1(u-\mu_1,\ell)-\pulse_1(u-\mu_2,\ell)\bigr),
 \qquad \tau(t_0)=0,
\]
and let a register $\vartheta$ satisfy $\vartheta'=\sigma(\tau)/(2\Delta)+\pulse_1(u-\mu_1,\ell)/16$.
Then $\tau(t_1)=0$ and $\vartheta(t_1)-\vartheta(t_0)=\sigma(\ell)$. Moreover
$|\tau(t)|\le|\ell|$ and $|\vartheta(t)-\vartheta(t_0)|\le|\ell|$ for all $t$.
\end{lemma}

\begin{proof}
The supports of $\pulse_1(\cdot-\mu_1,\ell)$ and $\pulse_1(\cdot-\mu_2,\ell)$
lie in $I$ and are disjoint, because $\Delta\ge2(1+|\ell|)$; so $\tau$ and
$\vartheta$ can change only during the two crossings. Let
$\Omega(v)=\frac14\int_{-\infty}^v\pulse_1(w,\ell)\,\dd w$, which moves
monotonically from $0$ to $\ell$. During the upward crossing,
$\tau=\Omega(u-\mu_1)-\Omega(u-\mu_2)$; so $\tau$ moves from $0$ to $\ell$
across the first support, stays equal to $\ell$, and returns to $0$ across
the second. During the downward crossing the second support is crossed
first and $\tau=-(\Omega(u-\mu_1)-\Omega(u-\mu_2))$. Hence $|\tau|\le|\ell|$
and $\tau(t_1)=0$. If $\ell>0$, then $\tau\ge0$ on the way up and $\tau\le0$
on the way down, so $\int\sigma(\tau)\,\dd t=\int_\R(\Omega(v-\mu_1)-
\Omega(v-\mu_2))\,\dd v=\ell\Delta$; if $\ell<0$ the roles of the two
passes are exchanged and the integral is $|\ell|\Delta$. The pulse term
contributes $\frac1{16}\cdot4\ell$ on each pass. In total
$\vartheta(t_1)-\vartheta(t_0)=\frac{|\ell|}2+\frac\ell2=\sigma(\ell)$. Both
contributions are monotone in $t$ up to sign and are bounded by $|\ell|/2$,
which gives $|\vartheta(t)-\vartheta(t_0)|\le|\ell|$.
\end{proof}

\paragraph{A numerical example} Take $D=1$, $\mu_1=3$ and $\mu_2=7$, so
that $\Delta=4$ and $I=[1,9]$, and let $\ell=\frac12$. On the upward pass
$\tau$ rises from $0$ to $\frac12$ while $u$ crosses $(\frac32,\frac92)$,
stays at $\frac12$, and returns to $0$ while $u$ crosses
$(\frac{11}2,\frac{17}2)$; the area under $\tau$ is $\ell\Delta=2$, which
adds $2/(2\Delta)=\frac14$ to $\vartheta$. On the downward pass
$\tau\le0$ and $\sigma(\tau)$ contributes nothing. The pulse term adds
$\frac1{16}\cdot4\ell=\frac18$ on each pass. The total is
$\frac14+\frac18+\frac18=\frac12=\sigma(\ell)$. For $\ell=-\frac12$ the
two passes exchange roles: $\sigma(\tau)$ contributes $\frac14$ on the
downward pass only, the pulse term contributes $-\frac18$ on each pass,
and the total is $0=\sigma(\ell)$.

\paragraph{The global clock} Let $\sat(t)=\sigma(t+1)-\sigma(t-1)-1$, the
truncation of $t$ to $[-1,1]$. The \emph{clock} is the planar system
\begin{equation}
 p'=\sat(q),\qquad q'=-\sat(p).
 \label{eq:clock}
\end{equation}
With $\Psi(t)=t^2/2$ for $|t|\le1$ and $\Psi(t)=|t|-\frac12$ for $|t|\ge1$
(so that $\Psi'=\sat$), the \emph{energy} $E=\Psi(p)+\Psi(q)$ is conserved.
We call the maximum of $p$ along an orbit its \emph{amplitude}; if
$E\ge\frac12$ the amplitude is $E+\frac12$. If $E\ge1$, the period is
$4E+4$: the orbit crosses each of the strips $\{|p|<1\}$ and $\{|q|<1\}$
twice, each crossing taking time $2$, and it spends time $E-1$ on each of
the four arcs where $|p|,|q|\ge1$. If $E>L\ge1$ then every time $|p|\le L$
we have $|q|>1$, so $p'=\pm1$: the clock crosses the strip $|p|\le L$ at
unit speed, upwards when $q>0$ (the \emph{increasing passage}) and
downwards when $q<0$ (the \emph{decreasing passage}).

\paragraph{Local clocks} For a rational $\beta\ge2$ let
$V_\beta(t)=\sigma(t)-\sigma(t-1)-\sigma(t-\beta)+\sigma(t-\beta-1)$, a
trapezoid of height $1$ and area $\beta$ supported in $[0,\beta+1]$. A
\emph{local clock} with window starting at $s$ is a register $u$ with
\begin{equation}
 u'=V_\beta(p-s)-V_\beta(p-s-\beta-2).
 \label{eq:local-clock}
\end{equation}
Its right-hand side vanishes unless $p$ is in the \emph{window}
$[s,s+2\beta+3]$. Suppose $u=0$ when the window is entered and that the
window is crossed at unit speed. On the increasing passage, $u$ rises from
$0$ to $\beta$ and returns to $0$; it moves with speed exactly one while
$u\in[\frac12,\beta-\frac12]$. On the decreasing passage the same happens
with the opposite sign, $0\to-\beta\to0$. We call these the \emph{canonical
profiles}. A shear whose pulses are placed in
$(\frac12,\beta-\frac12)$ therefore performs exactly one shear per period of
the global clock, on the increasing passage; on the decreasing passage
$u\le0$ and the pulses vanish.

\begin{example}\label{ex:circuit}
Let $f(x)=\frac x4+\frac14+\frac14\sigma(x-\frac12)$ and
$\check f(y)=4y-1-2\sigma(y-\frac38)$. One checks that $\check f(f(x))=x$
for $x\in[0,1]$. On a pair of registers $(x,z)$ with $z=0$, the seven shears
\begin{align*}
 &z\leftarrow z+\tfrac x4+\tfrac14,\quad z\leftarrow z+\tfrac14\sigma(x-\tfrac12),
 \quad x\leftarrow x-(4z-1),\quad x\leftarrow x+2\sigma(z-\tfrac38),\\
 &x\leftarrow x+z,\quad z\leftarrow z-x,\quad x\leftarrow x+z
\end{align*}
first compute $z=f(x)$, then replace $x$ by $x-\check f(z)=0$, and finally
map $(x,z)$ to $(z,-x)$: the result is $(x,z)=(f(x),0)$. Each nonlinear
shear uses the equations of \cref{lem:shear}, driven by its own local
clock, and each linear shear uses two such operations; the local-clock windows
are placed one after another along the increasing passage of the global
clock. The same pattern, with more registers, evaluates the circuits of
\cref{lem:circuits}.
\end{example}

\subsection{The signed system}
\label{sec:system}

We now combine the operations into an autonomous system. The
\emph{core} $y$ stores the configuration, performs each step and checks its
validity. The \emph{controller} $(r,h,g)$ supplies the common scale and
forces convergence to zero when the accumulated error is too large. We
first describe the core at unit scale, then give the full homogeneous
equations.

\paragraph{The computation sequence} Let $f$ and $\check f$ be the circuits of
\cref{lem:circuits}. The core contains a \emph{machine register}
$x\in\R^4$, a \emph{buffer} $z\in\R^4$ and \emph{hidden registers}
$\zeta$, one for each ReLU unit of $f$ and of $\check f$. Following
\cref{ex:circuit}, we form the following fixed sequence of shears, the
\emph{computation sequence}: compute the hidden units of $f$ into $\zeta$ one
at a time, add the output of $f$ to $z$, and subtract the hidden-unit values in
reverse order, returning those registers to zero; do the same with $\check f$ and the input $z$, subtracting
the output from $x$; finally map $(x,z)$ to $(z,-x)$ by the three linear
shears $x\leftarrow x+z$, $z\leftarrow z-x$, $x\leftarrow x+z$. In each shear the
input form does not depend on the registers being changed, as required. The
composite maps
\[
 (x,z,0)\longmapsto\bigl(z+f(x),\ \check f(z+f(x))-x,\ 0\bigr),
\]
and in particular $(x,0,0)\mapsto(f(x),0,0)$ for $x\in\Dom$. Writing every
linear shear as two nonlinear ones, the computation sequence is a sequence of
nonlinear shears, numbered $k=1,\dots,n_s$; shear $k$ has input form
$\ell_k$ and output vector $c_k$. (From now on the index $k$ refers to
shears, not to the boxes of \cref{sec:encoding}.)

\paragraph{The computational field} The core is the vector
\[
 y=\bigl(p,q,\ u_0,u_1,\dots,u_{n_s},\ x,z,\zeta,\ \tau_1,\dots,\tau_{n_s},\ v,\ w\bigr),
\]
where $(p,q)$ is the global clock, $u_0$ is the \emph{validation clock},
$u_k$ is the local clock and $\tau_k$ the \emph{temporary} of shear $k$, $v$
is the \emph{direction filter} and $w$ the \emph{stall detector}. The
\emph{workspace} consists of the buffer $z$, the hidden registers $\zeta$
and the temporaries. The \emph{computational field} $\Phi(y)$ has the
following components; the parameters ($s_k$, $\beta_k$, $\mu_{1k}$,
$\mu_{2k}$, $p_{\rm rst}$, the saturation levels $K_i$, $\kappa$, $k_f$,
$p_w$, $k_w$) are chosen in \cref{sec:parameters}.
\begin{enumerate}[(i)]
\item Clock: $\Phi_p=\sat(q)$, $\Phi_q=-\sat(p)$.
\item Local clocks: $\Phi_{u_k}=V_{\beta_k}(p-s_k)-V_{\beta_k}(p-s_k-\beta_k-2)
 -\kappa R_{K_{u_k}}(u_k,p-p_{\rm rst})$ for $k=0,\dots,n_s$, where
 \[
  R_K(a,t)=\sigma(a+Kt)-\sigma(-a+Kt)
 \]
 is the \emph{cleanup function} described below and $K_{u_k}$ is the
 saturation level of $u_k$.
\item Shears: shear $k$ contributes
 \[
  \Phi_{\tau_k}=\tfrac14\bigl(\pulse_1(u_k-\mu_{1k},\ell_k)-\pulse_1(u_k-\mu_{2k},\ell_k)\bigr)
  -\kappa R_{K_{\tau_k}+1}(\tau_k,p-p_{\rm rst})
 \]
 to its temporary, and
 $c_k\bigl(\sigma(\tau_k)/(2\Delta_k)+\pulse_1(u_k-\mu_{1k},\ell_k)/16\bigr)$,
 with $\Delta_k=\mu_{2k}-\mu_{1k}$, to the registers.
\item Workspace cleanup: in addition, each coordinate $\vartheta$ of
 $z$ and $\zeta$ receives the cleanup term
 $-\kappa R_{K_\vartheta+1}(\vartheta,p-p_{\rm rst})$. The machine register
 $x$ is not subject to this cleanup.
\item Direction filter: $\Phi_v=k_f(\sat(q)-v)$.
\item Stall detector: $\Phi_w=1-\sigma\bigl(w+k_w(p-p_w)\bigr)$.
\end{enumerate}
The cleanup function $R_K(a,t)$ is nondecreasing in $a$, satisfies
$a\,R_K(a,t)\ge0$, vanishes when $|a|\le-Kt$, and has slope at least one in
$a$ when $t>0$. Hence the cleanup term $-\kappa R_K(a,p-p_{\rm rst})$ is
inactive while $|a|\le K(p_{\rm rst}-p)$, in particular along canonical
computations (item~6 of \cref{sec:parameters}), and it pulls $a$ towards
zero at rate at least $\kappa$ whenever $p>p_{\rm rst}$, on either passage
of the clock. \Cref{tab:components} summarizes what each component does
during a correct computation and what it is there for; the parameters are
chosen in \cref{sec:parameters}, and \cref{fig:cycle} there shows where
along the clock cycle each component acts.

\begin{table}[t]
\caption{The components of the signed system~\eqref{eq:signed-system}. The
second column describes a correct computation (a canonical cycle); the
third says what the component is for.}
\label{tab:components}
\centering
\footnotesize
\renewcommand{\arraystretch}{1.15}
\begin{tabularx}{\textwidth}{@{}>{\raggedright\arraybackslash}p{0.2\textwidth}
 >{\raggedright\arraybackslash}X>{\raggedright\arraybackslash}X
 >{\raggedright\arraybackslash}p{0.155\textwidth}@{}}
\toprule
Component & On a canonical cycle & Purpose & Analysed in\\
\midrule
Global clock $(p,q)$ & rotates once per simulated step & schedules the arithmetic operations & \cref{lem:clock}\\
Shear clocks $u_k$, $k\ge1$ & sweep $0\to\beta_k\to0$ in window $k$ of the increasing passage; $\le0$ otherwise & drive shear $k$ exactly once per period & \cref{lem:filter}\\
Validation clock $u_0$ & equals $2$ near the section $p=p_*$ & switches the validation detectors on & \cref{lem:filter}\\
Machine register $x$ & encodes the configuration; replaced by $f(x)$ once per period & carries the computation & \cref{prop:entire}\\
Workspace: buffer $z$, hidden registers $\zeta$, temporaries $\tau_k$ & zero at the section; used by the computation sequence & intermediate values (constraint~(i)) & \cref{prop:entire}\\
Cleanup terms & vanish & contract workspace errors once per period & \cref{prop:entire}\\
Direction filter $v$ & close to $\sgn q$ on the windows & lets linear detector inputs tell the two passages apart & \cref{lem:filter}\\
Stall detector $w$ & periodic and negative on the chosen cycles & ensures that a zero-error entire solution crosses all windows & \cref{lem:stall}\\
Validation detectors (in $\delta$) & zero & are positive if the register lies in a gap at the validation section & \cref{prop:entire}\\
Controller $r,h,g$ & $r$ grows at rate $\frac14$; $h=g=0$ & $r$ supplies the common scale; $h$ accumulates error; $g$ reduces growth and can force shutdown & \cref{lem:shutdown,lem:controller}\\
\bottomrule
\end{tabularx}
\end{table}

\paragraph{Holding terms and common scale} In the Hawkes fluid equation
every coordinate decays at rate one. The computation needs an additional
term that cancels this decay and follows the common scale. Each core
coordinate $y_i$ therefore receives the \emph{holding term}
$\frac54\clip(y_i,[-K_ir,K_ir])$, where
$\clip(y,[-a,a])=\sigma(y+a)-\sigma(y-a)-a$ for $a\ge0$, $r\ge0$ is the
scale coordinate of the controller, and $K_i$ is a rational
\emph{saturation level}. Within $[-K_ir,K_ir]$ the holding term cancels the
decay and adds growth at rate $\frac14$; outside, it saturates, so that
very large values decay. Every constant in $\Phi$ is multiplied by $r$: we
write $\Phi(y,r)=r\,\Phi(y/r)$ for $r>0$. For example $\sat(q)$ becomes
$\sat_r(q)=\sigma(q+r)-\sigma(q-r)-r$, the $1$ in the stall detector
becomes $r$, and the shifts $s_k,\mu_{1k},\dots$ become $s_kr,\mu_{1k}r,
\dots$. The result is a rational combination of ReLUs of linear forms in
$(y,r)$, positively homogeneous of degree one.

\paragraph{The error signal} The detectors of \cref{sec:parameters}
combine into a nonnegative function
\begin{equation}
 \begin{gathered}
 \delta(y,r)=\sigma(w-W_{\rm st}r)+\sum_{\iota}T\bigl(Z_\iota(y,r),u_0\bigr),\\
 T(z,s)=\sigma(z)-2\sigma(z-s)+\sigma(z-2s),
 \end{gathered}
 \label{eq:error-signal}
\end{equation}
where $W_{\rm st}$ is a rational threshold and the $Z_\iota$ are linear
forms, defined in item~8 of \cref{sec:parameters}. For $s\ge0$,
$T(\cdot,s)$ is a tent supported in $[0,2s]$ with peak $s$; for $s\le0$ it
is a tent supported in $[2s,0]$; for $s=0$ it vanishes. In particular
$\delta\ge0$, and $\delta$ is positively homogeneous of degree one and
globally Lipschitz. The first term monitors whether the clock has enough
amplitude to carry out the computation: \cref{lem:stall} proves that a
bounded entire solution with zero error must cross every required
window. The tents are the \emph{validation detectors}. They are switched
on by the validation clock $u_0$ near the section $p=p_*$ of the
increasing passage, and there they detect a machine register that does not
lie in $\Dom$; this includes a machine that has reached a label at which it
halts, because such labels are not in $\Dom$.

\paragraph{The system} For a rational slowdown factor $0<\varepsilon\le1$,
the \emph{signed system} is
\begin{equation}
\begin{aligned}
 y'&=-y+\tfrac54\clip\bigl(y,[-Kr,Kr]\bigr)+\varepsilon\,\Phi(y,r),\\
 r'&=-r+\sigma\bigl(\tfrac54r-g\bigr),\\
 h'&=-h+\tfrac54\sigma(h)+\delta(y,r)-2\sigma\bigl(g-\tfrac54r\bigr),\\
 g'&=-g+\sigma(2h-4r),
\end{aligned}
\label{eq:signed-system}
\end{equation}
where the clip is taken coordinatewise with the levels $K_i$. Its state
space is $\{(y,r,h,g):r\ge0,\ g\ge0\}$, which is invariant. The first
equation is the \emph{core}, the others the \emph{controller}: $r$ is the
\emph{scale} coordinate, $h$ the \emph{accumulator} of the error signal,
and $g$ the \emph{inhibitor}. We call $\{g<\frac54r\}$ the \emph{active
region}, because the ReLU input in the $r$ equation is positive there,
and $\{g\ge\frac54r\}$ the \emph{shutdown region}. In the active region
the scale coordinate has logarithmic derivative $\frac14-g/r$. The error
signal increases the accumulator and can thereby drive the inhibitor.
In the shutdown region the ReLU term in the scale equation is zero, so
$r'=-r$.

\begin{figure}[t]
\centering
\begin{tikzpicture}[>=Stealth, node distance=1.25cm and 1.75cm,
 box/.style={draw, rounded corners=2pt, minimum height=8mm, align=center,
  font=\small, inner sep=4pt}]
\node[box] (core) {core $y$\\[-1pt]\footnotesize computation};
\node[box, right=of core] (acc) {accumulator $h$\\[-1pt]\footnotesize driven by $\delta$};
\node[box, right=of acc] (inh) {inhibitor $g$};
\node[box, below=1.45cm of acc] (rad) {scale coordinate $r$\\[-1pt]\footnotesize $r'=r/4$ when $g=0$};
\draw[->] (core) -- node[above, font=\footnotesize] {error $\delta\ge0$} (acc);
\draw[->] (acc) -- node[above, font=\footnotesize] {if $h>2r$} (inh);
\draw[-{Bar[width=6pt]}, thick] (inh) |- node[pos=0.23, right, font=\footnotesize,align=left] {reduces\\growth} (rad);
\draw[->] (rad.west) -| node[pos=0.72, left, font=\footnotesize,align=right] {common\\scale} (core.south);
\end{tikzpicture}
\caption{The control loop of the signed system~\eqref{eq:signed-system}.
The scale coordinate $r$ supplies every constant of the core. It satisfies
$r'=r/4$ when $g=0$; the inhibitor reduces its growth rate and can force
the system into the shutdown region.}
\label{fig:controller}
\end{figure}
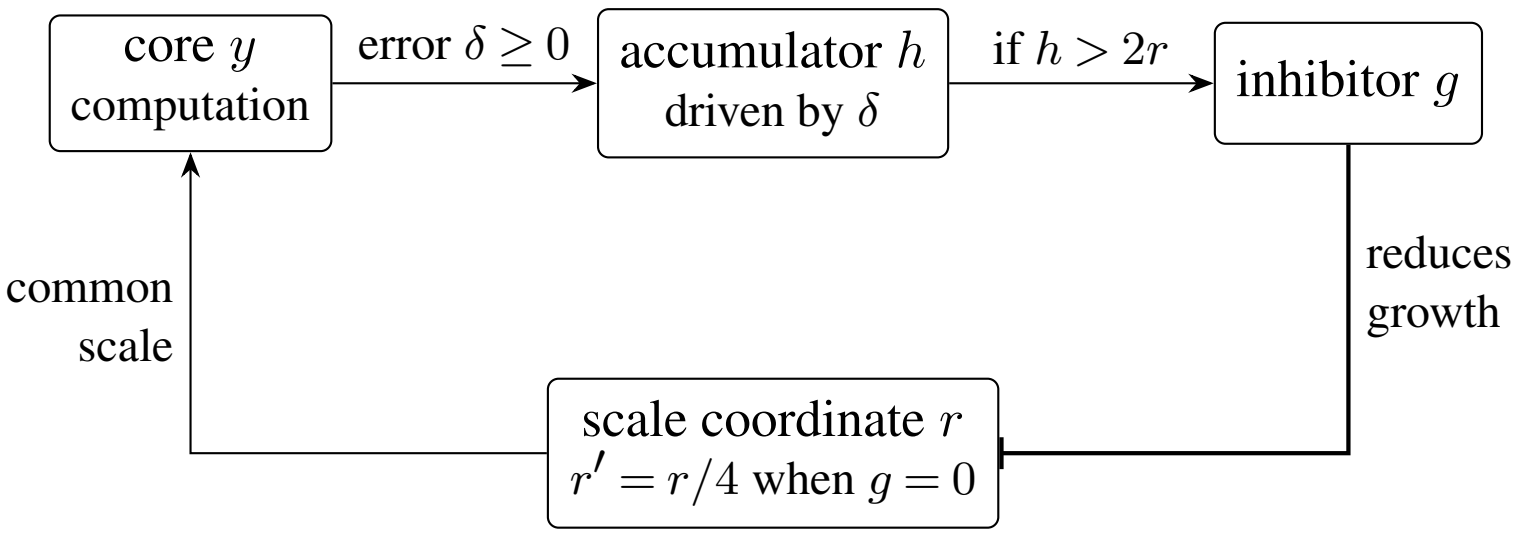

The controller allows the same matrix to produce the two behaviors in
\cref{thm:flows} (\cref{fig:controller}). On the intended infinite
simulation, $h$ and $g$ start at zero and the error signal remains zero.
Thus $h=g=0$ and $r(t)=r(0)e^{t/4}$, while the normalized core performs
the computation.
For general initial states, the inhibitor reduces the rate of growth
continuously: before shutdown, $r'/r=\frac14-g/r$. A trajectory that
reaches the shutdown region tends to zero by \cref{lem:shutdown}.
Otherwise, \cref{lem:controller} proves that the normalized error
$\delta(y/r,1)$ is integrable and tends to zero. Its normalized limit set
then contains a bounded trajectory defined for every real time that
performs an exact infinite computation. The original forward trajectory
need not become exact at a finite time. Mortality excludes that limiting
computation and therefore forces every trajectory to shut down.

When $r>0$ we use the \emph{normalized} coordinates $\bar y=y/r$, $H=h/r$
and $b=g/r$. In the active region ($b<\frac54$) a direct computation gives
\begin{equation}
\begin{aligned}
 (\log r)'&=\tfrac14-b,\\
 \bar y'&=\varepsilon\,\Phi(\bar y)-\tfrac54\bigl(\bar y-\clip(\bar y,[-K,K])\bigr)+b\,\bar y,\\
 H'&=\begin{cases}bH+\delta(\bar y,1),&H\ge0,\\
 -(\tfrac54-b)H+\delta(\bar y,1),&H<0,\end{cases}\\
 b'&=\sigma(2H-4)-(\tfrac54-b)\,b.
\end{aligned}
\label{eq:normalized}
\end{equation}
In particular, when $b=0$ the normalized core follows the computational
field $\varepsilon\Phi$ exactly, as long as each coordinate stays within its
saturation level. Computational time is $\varepsilon$ times physical time.
We call $-\frac54(\bar y-\clip(\bar y,[-K,K]))$ the \emph{saturation
term}. It vanishes as long as each coordinate stays within its saturation
level; the holding term $\frac54\clip(y,[-Kr,Kr])$ itself does not.

\begin{remark}[Two time scales]\label{rem:slowdown}
The slowdown factor $\varepsilon$ multiplies all of $\Phi$, including the
clocks, the cleanup terms, the filter and the stall detector, but not the
holding terms, the error signal or the controller. Along a canonical cycle
the normalized core follows $\varepsilon\Phi$, so a clock period of
computational length $4E+4$ (\cref{sec:gadgets}) takes physical time
$(4E+4)/\varepsilon$, during which $r$ grows by the factor
$e^{(E+1)/\varepsilon}$. We state durations of clock cycles in
computational time and growth in physical time. The deterministic
arguments of this section work for every $\varepsilon\in(0,1]$; the value
chosen in~\eqref{eq:kappa-eps} makes the growth per cycle exceed $B^2+2$,
which is what \cref{sec:unstable} needs.
\end{remark}

\subsection{Parameters}
\label{sec:parameters}

We now choose the parameters, in an order that avoids circularity. Every
quantity below is obtained from the earlier ones by finite rational
arithmetic, absolute values, sums and integer ceilings; no unbounded
search is involved. This makes the map
$\Tm\mapsto A_\Tm$ primitive recursive. The choices below are those of the
formalized construction, which in addition fixes an ordering of the
circuit units and a coding of the matrix that we do not spell out.

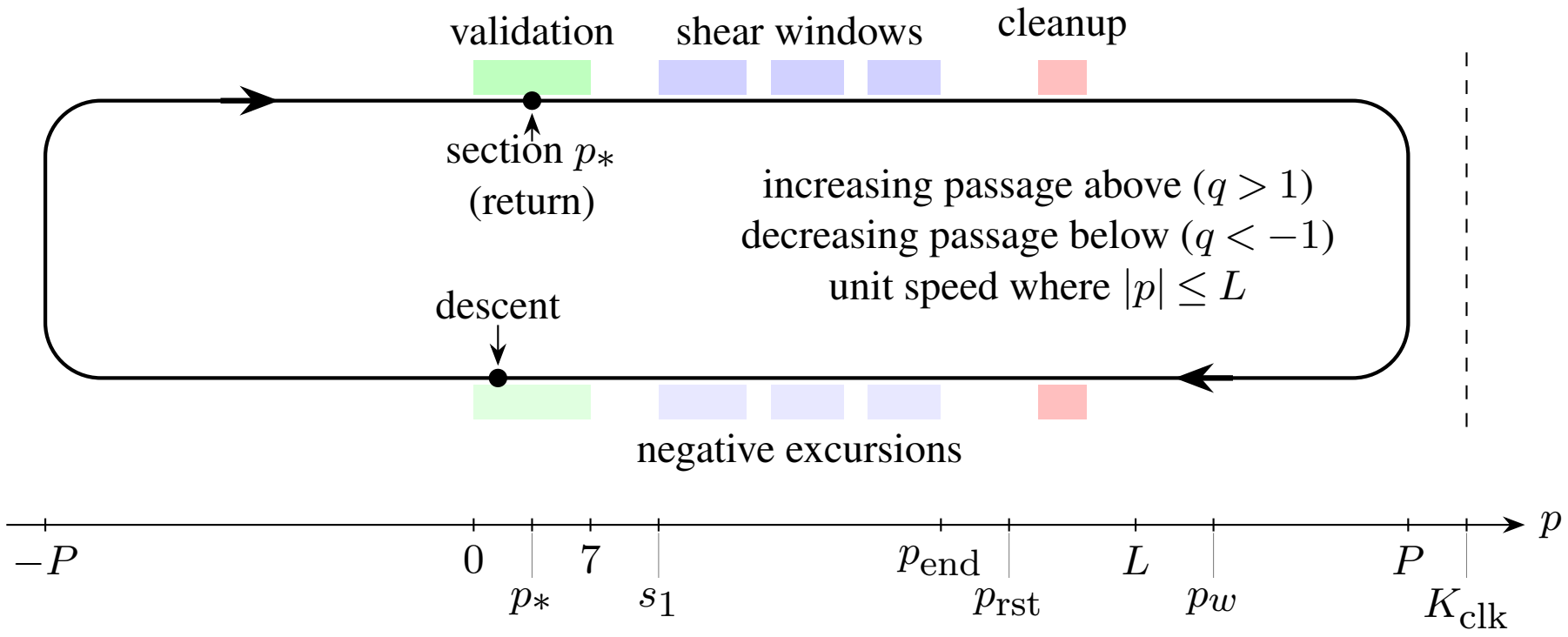
\begin{figure}[t]
\centering
\begin{tikzpicture}[x=0.74cm,y=0.62cm,>=Stealth,font=\footnotesize]
\draw[thick,rounded corners=12pt] (-7,-1.7) rectangle (7,1.7);
\draw[->,very thick] (-5.2,1.7) -- (-4.6,1.7);
\draw[->,very thick] (5.2,-1.7) -- (4.6,-1.7);
\node[align=center] at (3.2,0) {increasing passage above ($q>1$)\\
 decreasing passage below ($q<-1$)\\ unit speed where $|p|\le L$};
\fill[green!25] (-2.6,1.78) rectangle (-1.4,2.2);
\fill[blue!18] (-0.7,1.78) rectangle (0.2,2.2);
\fill[blue!18] (0.45,1.78) rectangle (1.2,2.2);
\fill[blue!18] (1.45,1.78) rectangle (2.2,2.2);
\fill[red!25] (3.2,1.78) rectangle (3.7,2.2);
\node[above] at (-2.0,2.2) {validation};
\node[above] at (0.75,2.2) {shear windows};
\node[above] at (3.45,2.2) {cleanup};
\fill[green!12] (-2.6,-1.78) rectangle (-1.4,-2.2);
\fill[blue!9] (-0.7,-1.78) rectangle (0.2,-2.2);
\fill[blue!9] (0.45,-1.78) rectangle (1.2,-2.2);
\fill[blue!9] (1.45,-1.78) rectangle (2.2,-2.2);
\fill[red!25] (3.2,-1.78) rectangle (3.7,-2.2);
\node[below] at (0.75,-2.2) {negative excursions};
\fill (-2.0,1.7) circle (2pt);
\node[align=center] at (-2.0,0.75) {section $p_*$\\(return)};
\draw[->,thin] (-2.0,1.2) -- (-2.0,1.55);
\fill (-2.35,-1.7) circle (2pt);
\node at (-2.35,-0.8) {descent};
\draw[->,thin] (-2.35,-1.05) -- (-2.35,-1.55);
\draw[dashed] (7.6,-2.3) -- (7.6,2.3);
\draw[->] (-7.4,-3.5) -- (8.2,-3.5) node[right] {$p$};
\foreach \x/\l in {-7/-P,-2.6/0,-1.4/7,2.2/p_{\rm end},4.2/L,7/P}
 {\draw (\x,-3.42) -- (\x,-3.58); \node[below] at (\x,-3.58) {$\l$};}
\foreach \x/\l in {-2.0/p_*,-0.7/s_1,2.9/p_{\rm rst},5.0/p_w,7.6/K_{\rm clk}}
 {\draw (\x,-3.42) -- (\x,-3.58); \draw[very thin,gray] (\x,-3.6) -- (\x,-4.15);
  \node[below] at (\x,-4.1) {$\l$};}
\end{tikzpicture}
\caption{One period of the global clock (schematic, not to scale). The
upper edge is the increasing passage and the lower edge the decreasing
passage. The validation window $[0,7]$ contains the section $p=p_*=\frac72$;
the shear windows $[s_k,s_k+2\beta_k+3]$ follow in the order of the
computation sequence, and the cleanup interval $[p_{\rm rst}+1,p_{\rm rst}+2]$
comes after the last window. On the decreasing passage the local clocks
make negative excursions, which leave the registers unchanged. The
amplitude $P=E+\frac12$ lies in $(p_w+\frac52,p_w+3)$ on the cycles we use,
below the saturation level $K_{\rm clk}$ (dashed). The marked descent and
return points define successive cycles in \cref{sec:unstable}.}
\label{fig:cycle}
\end{figure}

\begin{enumerate}[1.]
\item \emph{Encoding and circuits:} $B$, $\Dom$, $\Core$, $f$, $\check f$ and
 the computation sequence, as above.
\item \emph{Canonical computations, bounds and saturation levels.} A
 \emph{canonical computation} is the evaluation of the computation sequence by
 the equations of \cref{lem:shear}, each shear being carried out exactly,
 starting from $x\in\Dom$ and zero workspace. Write
 $[b_{ji}^-,b_{ji}^+]$ for the $i$th side of the $j$th box of
 \cref{sec:encoding}, including the boxes at labels where $\Tm$ halts.
 Start with the symmetric bounds
 \[
  \mathfrak b^{(0)}_{x_i}=1+\sum_{j=1}^{Q(m+1)^2}
       (|b_{ji}^-|+|b_{ji}^+|),\qquad
  \mathfrak b^{(0)}_\vartheta=0\quad(\vartheta\text{ in }z,\zeta).
 \]
 They contain $\Dom$ with zero workspace. Write
 $\ell_k(\vartheta)=a_{k0}+\sum_\vartheta a_{k\vartheta}\vartheta$ and
 propagate absolute bounds through the sequence by
 \[
  \mathfrak b^{(k)}_\vartheta=\mathfrak b^{(k-1)}_\vartheta+
  |c_{k,\vartheta}|\Bigl(|a_{k0}|+
                \sum_\xi|a_{k\xi}|\mathfrak b^{(k-1)}_\xi\Bigr).
 \]
 By \cref{lem:shear} these bounds are nondecreasing and cover every
 intermediate register value. Put $\mathfrak b^*=\mathfrak b^{(n_s)}$ and use the rational
 \emph{canonical bounds}
 \[
  K^0_\vartheta=\mathfrak b^*_\vartheta\quad(\vartheta\text{ a register}),\qquad
  K^0_{\tau_k}=|a_{k0}|+\sum_\vartheta|a_{k\vartheta}|\mathfrak b^*_\vartheta.
 \]
 Thus every temporary is bounded using the final register envelope.
 Put $K_\vartheta=K^0_\vartheta+1$ for registers and temporaries, so that
 no saturation term is active during a canonical computation
 (\cref{lem:canonical}).
\item \emph{A priori box.} For each temporary put $U_{\tau_k}=K_{\tau_k}+\frac45$,
 and for each register $\vartheta$ (a coordinate of $x$, $z$ or $\zeta$) put
 \[
  U_\vartheta=K_\vartheta+\tfrac45\sum_{k=1}^{n_s}|c_{k,\vartheta}|
  \bigl(\tfrac12U_{\tau_k}+\tfrac14\bigr).
 \]
 The \emph{data box} is the set of states whose registers and temporaries
 satisfy $|\vartheta|\le U_\vartheta$. Put
 $D_k=|a_{k0}|+\sum_\vartheta|a_{k\vartheta}|U_\vartheta$,
 an upper bound for $|\ell_k|$ on the data box. By \cref{lem:apriori}
 below, every bounded entire solution ($t\in\R$) of the normalized core
 with $b\equiv0$ stays in the data box. These bounds do not depend on any
 of the later choices.
\item \emph{Pulse placement.} For each shear put $\mu_{1k}=D_k+2$,
 $\mu_{2k}=3D_k+6$ (so $\Delta_k=2D_k+4$) and give its local clock the height
 $\beta_k=4D_k+9$. For every input with $|\ell_k|\le D_k$ the pulse supports
 lie in $(1,4D_k+7)\subset(\frac12,\beta_k-\frac12)$, and when $u_k\le0$
 every ReLU argument in the two pulses is at most $-1$. Thus, \emph{for
 every state in the data box}, all pulse terms of shear $k$ vanish whenever
 $u_k\le0$; in particular the workspace field vanishes at zero workspace
 (where all $\tau_k=0$) whenever all $u_k\le0$, for every machine register
 in the data box. This property makes the cleanup contraction effective
 (\cref{prop:entire}, \cref{lem:det-cycle}).
\item \emph{Clock schedule.} The validation clock $u_0$ has height $\beta_0=2$
 and window starting at $s_0=0$, that is, $[0,7]$; it equals $2$ for
 $p\in[3,4]$ on the increasing passage. The \emph{validation section} is
 $p=p_*=\frac72$ on the increasing passage. The windows
 $[s_k,s_k+2\beta_k+3]$ of the shears follow in the order of the
 computation sequence; we take $s_1=9$ and gaps of length two,
 $s_{k+1}=s_k+2\beta_k+5$ (any $s_1\ge9$ and gaps of length at least two
 would do). Let $p_{\rm end}=s_{n_s}+2\beta_{n_s}+3$ be the end of the last
 window, and put
 \[
  p_{\rm rst}=p_{\rm end}+2,\quad L=p_{\rm end}+5,\quad p_w=L+2,\quad
  K_{\rm clk}=L+6,\quad T_*=4K_{\rm clk}+2.
 \]
 Note that $L\ge35$, since $\beta_k\ge9$. The \emph{cleanup interval} is
 $p\in[p_{\rm rst}+1,p_{\rm rst}+2]$; it lies after all windows and inside
 $[-L,L]$. Every clock with energy $E\in(L,K_{\rm clk}-\frac12]$ crosses
 all windows and the cleanup interval at unit speed, and has period
 $4E+4\le T_*$. \Cref{fig:cycle} shows the layout.
\item \emph{Saturation levels of the clocks.} The global clock coordinates
 get level $K_{\rm clk}$, the local clock $u_k$ level $K_{u_k}=\beta_k+1$,
 the filter level $2$, and the stall detector level $K_w$ given
 in item~7. The cleanup functions use the constant $K_{u_k}$ for the local
 clock $u_k$ and $K_\vartheta+1$ for the workspace registers and the
 temporaries. Since
 $|u_k|\le\beta_k$ and $|\vartheta|\le K^0_\vartheta$ along canonical
 computations, and all windows end at least two units before
 $p_{\rm rst}$, the cleanup terms vanish along canonical computations.
\item \emph{Stall detector.} Its threshold $W_{\rm st}$, gain $k_w$ and
 saturation level $K_w$ are
 \[
  W_{\rm st}=4T_*+4,\qquad k_w=4W_{\rm st}+4T_*+4,\qquad
  K_w=k_w(K_{\rm clk}+p_w)+W_{\rm st}+10.
 \]
\item \emph{Validation detectors.} Put $m_0=1/(32B^2)$; it is less than half
 the distance between each band of $\Core$ and the boundary of the
 corresponding band of $\Dom$. For each coordinate $i\in\{1,2,3,4\}$ of
 $x$, the complement of the $i$th factor $\Dom_i$ of $\Dom$ within
 $[-U_{x_i},U_{x_i}]$ consists of finitely many gaps, including the two end
 pieces. For each gap $(a,a')$ between two components of $\Dom_i$ take the
 \emph{forbidden interval} $(l_\iota,l_\iota')=(a-m_0,a'+m_0)$; for the two
 end pieces take $(-U_{x_i}-1,\ \min\Dom_i+m_0)$ and $(\max\Dom_i-m_0,\
 U_{x_i}+1)$. Then every point of $[-U_{x_i},U_{x_i}]$ outside $\Dom_i$ lies
 in $(l_\iota+m_0,l_\iota'-m_0)$ for some $\iota$, and every point of the
 $i$th factor of $\Core$ is at distance at least $m_0$ from every forbidden
 interval. Put
 \[
  Z_\iota(y,r)=A_\iota(x_i-l_\iota r)+M_\iota(r-v),\qquad
  A_\iota=\frac{4}{l_\iota'-l_\iota},\qquad
  M_\iota=2A_\iota\bigl(U_{x_i}+|l_\iota|\bigr)+1,
 \]
 so that $Z_\iota>0$ on the data box whenever $v\le-\frac12$ (with $r=1$).
 Finally choose the integer gain
 \[
  k_f=4+\sum_\iota\left\lceil\frac{4M_\iota}{A_\iota m_0}\right\rceil.
 \]
 Then $k_f\ge4$ and $k_f>4M_\iota/(A_\iota m_0)$ for every detector.
 Since $e^{-k_f}<1/k_f$, this gives
 $2e^{-k_f}<\min\{\frac12,\min_\iota A_\iota m_0/(2M_\iota)\}$.
\item \emph{Cleanup strength and slowdown.} Put
 $\alpha_k=\sum_\vartheta|a_{k\vartheta}|$ and use the fixed rational sums
 \begin{align*}
 L_{\rm ar}
   &=\sum_\vartheta\sum_{k=1}^{n_s}|c_{k,\vartheta}|
       \left(\frac1{2\Delta_k}+\frac{\alpha_k}{4}\right)
       +2\sum_{k=1}^{n_s}\alpha_k,\\
 L_{\rm fast}
   &=L_{\rm ar}+\frac14\sum_\vartheta\sum_{k=1}^{n_s}
                    |c_{k,\vartheta}|+2n_s.
 \end{align*}
 Here $\vartheta$ ranges over the registers. $L_{\rm ar}$ bounds the
 Lipschitz constant, for the Euclidean norm, of the shear and pulse terms
 of $\Phi$ as functions of the registers and temporaries, uniformly in the
 clocks. The extra terms in $L_{\rm fast}$ account for the local clocks:
 each pulse is $4$-Lipschitz in its clock argument, each temporary's
 forcing is $2$-Lipschitz in it, and the forcing of the local clocks
 depends only on the global clock. Neither bound involves the cleanup or
 saturation terms, so neither depends on $\kappa$. Put
 \begin{equation}
 \begin{gathered}
 \kappa_{\rm det}=L_{\rm ar}T_*+1,\qquad
 \kappa=L_{\rm fast}(T_*+1)+\kappa_{\rm det}+4B+1,\\
 \varepsilon=\frac1{128(B^2+2)B}.
 \end{gathered}
 \label{eq:kappa-eps}
 \end{equation}
 The deterministic arguments below use only $\kappa\ge\kappa_{\rm det}$ and
 $0<\varepsilon\le1$. The specific values serve the stochastic argument of
 \cref{sec:unstable}: $\kappa$ makes the deviations controlled by cleanup
 contract by a factor less than $1/(4B)$ per clock period, faster
 than the encoding loses precision, and $\varepsilon$ makes $r$ grow by a
 factor greater than $B^2+2$ per period (\cref{rem:slowdown}); see
 \cref{sec:mechanism} for why these two properties are needed.
\end{enumerate}

The next bound ensures that bounded trajectories defined for all real
times stay in the box used to choose the arithmetic parameters. The
absolute values of coordinates need not be differentiable at zero, so we
use the upper right Dini derivative
\[
 D^+f(t)=\limsup_{h\downarrow0}\frac{f(t+h)-f(t)}h.
\]
For vector-valued functions, $D^+|y|$ is taken coordinatewise.

\begin{lemma}[A priori bounds]\label{lem:apriori}
Let $\bar y(t)$, $t\in\R$, be a bounded solution of the normalized core
equation with $b\equiv0$, that is, $\bar y'=\varepsilon\Phi(\bar y)
-\frac54(\bar y-\clip(\bar y,[-K,K]))$. Then $\bar y(t)$ lies in the data
box for all $t$.
\end{lemma}

\begin{proof}
For a temporary, the pulse terms are bounded by $1$ (because
$|\pulse_1|\le2$), the cleanup term has the sign opposite to $\tau_k$, and
$\varepsilon\le1$, so $D^+|\tau_k|\le1-\frac54(|\tau_k|-K_{\tau_k})_+$. If
$|\tau_k(t_0)|>U_{\tau_k}=K_{\tau_k}+\frac45$, then $D^+|\tau_k|\le-\frac54
(|\tau_k|-U_{\tau_k})$ whenever $|\tau_k|>U_{\tau_k}$, and following the
solution backwards in time, $|\tau_k(t)|-U_{\tau_k}\ge
e^{5(t_0-t)/4}(|\tau_k(t_0)|-U_{\tau_k})$ for $t<t_0$, contradicting
boundedness. For a register $\vartheta$ the contributions of the shears are
bounded by $\sum_k|c_{k,\vartheta}|(\frac12|\tau_k|+\frac14)$ (using
$\Delta_k\ge1$ and $|\pulse_1|\le2$), the cleanup term, if any, has the sign
opposite to $\vartheta$, and the same argument with the bound just proved
for the temporaries gives $|\vartheta|\le U_\vartheta$.
\end{proof}

The parameters can now be checked against an exact machine step. The next
lemma verifies that the arithmetic performs the intended update, leaves
the workspace at zero and avoids the validation error on the chosen
inner region.

\begin{lemma}[Canonical cycles are exact]\label{lem:canonical}
Consider the normalized core with $b\equiv0$. Suppose that at the
validation section the clock has energy $E\in(L,K_{\rm clk}-\frac12]$, the
local clocks are at their canonical values ($u_0=2$, $u_k=0$ for $k\ge1$),
the workspace is zero and $x\in\Dom$. Then, one clock period later, the
clock and the local clocks are back at the same values, the workspace is
zero, and the machine register equals $f(x)$. Along the way the saturation
terms of the clock, the local clocks, the registers and
the temporaries vanish, and so do all cleanup terms. If moreover $x\in\Core$,
$f(x)\in\Core$, and the filter satisfies $|v|\le1$ and
$|v-\sgn(q)|\le2e^{-k_f}$ whenever $u_0\neq0$, then the validation part of
the error signal vanishes along the way.
\end{lemma}

\begin{proof}
The clock crosses the windows at unit speed, so each local clock follows
its canonical profile and each shear is performed by \cref{lem:shear},
with its input held fixed (only one window is active at a time, and the
input of a shear does not depend on its own outputs). By item~2 of
\cref{sec:parameters} all registers and temporaries stay within their
canonical bounds, hence below their saturation levels, and the inputs
satisfy $|\ell_k|\le D_k$, so the pulses lie where the local clocks move at
unit speed. The sequence maps $(x,0,0)$ to $(f(x),0,0)$. By item~6 the cleanup
terms vanish.

For the validation detectors, note first that $T(Z_\iota,u_0)=0$ whenever
$u_0=0$, that is, outside the validation window $p\in(0,7)$. The cycle meets
this window three times: at its beginning, for $p\in[p_*,7)$ on the
increasing passage, where the machine register is $x$; on the decreasing
passage; and at its end, for $p\in(0,p_*)$ on the next increasing
passage, where the machine register is $f(x)$. On the increasing passages
the register lies in $\Core$ and $0\le1-v\le2e^{-k_f}$. If its coordinate
$x_i$ satisfies $x_i\le l_\iota-m_0$, then $Z_\iota\le-A_\iota m_0+2M_\iota
e^{-k_f}<0$; if $x_i\ge l_\iota'+m_0$, then $Z_\iota\ge4+A_\iota m_0>2u_0$. In
both cases $T(Z_\iota,u_0)=0$, because $0\le u_0\le2$. On the decreasing
passage $u_0\le0$ and $v\le-\frac12$, so $Z_\iota>0$ and again $T=0$.
\end{proof}

The filter hypothesis in \cref{lem:canonical} holds for the canonical
filter $v_*$ of \cref{lem:filter}(b) below. The canonical cycles for clock energies
in the band
\begin{equation}
 \mathcal E_{\rm can}=\bigl(p_w+2,\ p_w+\tfrac52\bigr)
 \label{eq:energy-band}
\end{equation}
(amplitudes in $(p_w+\frac52,p_w+3)$) will also keep the stall-error signal zero
(\cref{lem:stall}). Note that $\mathcal E_{\rm can}\subset(L,K_{\rm clk}-\frac12)$.

\subsection{The auxiliary components}
\label{sec:robust}

We now prove what the auxiliary components do along \emph{bounded entire
solutions} of the normalized core with $b\equiv0$, that is, solutions
defined and bounded for all $t\in\R$. The controller lemma will produce
such a trajectory in a normalized limit set whenever the signed system
avoids shutdown (\cref{lem:controller}). In this subsection and the next we omit the bars
from the normalized coordinates, and we write the equations in physical
time, so that the computational field appears as $\varepsilon\Phi$; when a
proof works in computational time, it says so, and then the saturation
terms appear divided by $\varepsilon$ (\cref{rem:slowdown}). The clock
equations include their saturation terms:
\begin{align*}
 p'&=\varepsilon\sat(q)-\tfrac54\bigl(p-\clip(p,[-K_{\rm clk},K_{\rm clk}])\bigr),\\
 q'&=-\varepsilon\sat(p)-\tfrac54\bigl(q-\clip(q,[-K_{\rm clk},K_{\rm clk}])\bigr).
\end{align*}

\begin{lemma}[Clock]\label{lem:clock}
On every bounded entire solution of the clock equations, the saturation
corrections vanish identically, so the clock is a periodic orbit of~\eqref{eq:clock}
(slowed down by $\varepsilon$) with energy at most $K_{\rm clk}-\frac12$.
\end{lemma}

\begin{proof}
Using $\Psi'=\sat$ and $\sat(p)(p-\clip(p,[-K,K]))=(|p|-K)_+$ for $K\ge1$,
\[
 E'=-\tfrac54\bigl((|p|-K_{\rm clk})_++(|q|-K_{\rm clk})_+\bigr)\le0.
\]
Along a bounded entire solution $E$ is nonincreasing and bounded, so it
has a limit $E_{-\infty}$ as $t\to-\infty$. The $\alpha$-limit set of the
solution is nonempty, compact and invariant, and $E\equiv E_{-\infty}$ on it.
Hence $E'=0$ along every solution in the $\alpha$-limit set, so these
solutions stay in the square $|p|,|q|\le K_{\rm clk}$, where the saturation
corrections vanish. A conservative orbit with energy $E\ge\frac12$ reaches
$|p|=E+\frac12$, so $E_{-\infty}\le K_{\rm clk}-\frac12$. Since $E$ is
nonincreasing, $E(t)\le K_{\rm clk}-\frac12$ for all $t$, and then
$|p|,|q|\le E+\frac12\le K_{\rm clk}$ (if $E<\frac12$, then
$|p|,|q|<1$). So the saturation terms vanish along the solution.
\end{proof}

The preceding lemma still permits a clock whose amplitude is too small to
reach the arithmetic windows. The stall detector excludes that case from
bounded entire solutions with zero error. Its second property
provides the reference trajectory used for an infinite computation.

\begin{lemma}[Stall detector]\label{lem:stall}
Let the clock be a periodic orbit with amplitude $P$, and consider the
stall detector $w'=\varepsilon(1-\sigma(w+k_w(p-p_w)))-\frac54(w-\clip(w,[-K_w,K_w]))$.
\begin{enumerate}[(a)]
\item If $w$ is a bounded entire solution with $\sigma(w-W_{\rm st})\equiv0$,
 then $P>p_w-W_{\rm st}/k_w>L+\frac32$, so the clock energy exceeds $L$.
\item If $P\in(p_w+\frac52,p_w+3)$, the equation has a unique periodic
 solution $w_P$. It satisfies $1-k_w(K_{\rm clk}+p_w)\le w_P\le
 1-k_w+3T_*<0$; in particular $\sigma(w_P-W_{\rm st})=0$ and the saturation
 correction vanishes along $w_P$.
\end{enumerate}
\end{lemma}

\begin{proof}
(a) Along the solution $w\le W_{\rm st}<K_w$, so the saturation
correction is nonnegative. If $P\le p_w-W_{\rm st}/k_w$, then $w+k_w(p-p_w)\le
w-W_{\rm st}\le0$, so $w'\ge\varepsilon$ for all $t$, which contradicts
boundedness. Since $W_{\rm st}/k_w<\frac14$ and $p_w=L+2$, we get
$P>L+\frac74$, and the energy $E=P-\frac12$ exceeds $L$.

(b) We work in computational time, in which the equation reads
$w'=1-\sigma(w+\ell_w(t))-\frac5{4\varepsilon}(w-\clip(w,\cdot))$ with
$\ell_w(t)=k_w(p(t)-p_w)$ and the period is $T_E=4E+4\le T_*$. Let
$\ell_\pm$ be the maximum and minimum of $\ell_w$; then
$|\ell_\pm|\le k_w(K_{\rm clk}+p_w)$, so the interval $[1-\ell_+,1-\ell_-]$
lies within the saturation level, where the saturation term vanishes. At
$w=1-\ell_+$ the right-hand side is nonnegative, and at $w=1-\ell_-$ it is
nonpositive, so this interval is forward invariant and the period map has
a fixed point there; this gives a periodic solution $w_P$ with the stated
lower bound. Suppose $w_1<w_2$ are two periodic solutions. Their difference
$d=w_2-w_1$ satisfies $d'=-(\theta_w(t)+\theta_h(t))d$ with
$\theta_w,\theta_h\ge0$, coming from the nondecreasing functions
$\sigma(w+\ell_w)$ and $\frac5{4\varepsilon}(w-\clip(w,[-K_w,K_w]))$.
Periodicity of $d$ forces $\theta_w=\theta_h=0$ almost
everywhere. Then $w_2+\ell_w\le0$ almost everywhere, since otherwise
$\theta_w>0$ on a set of positive measure; and $|w_2|$ does not exceed the
saturation level, since $w-\clip(w,[-K_w,K_w])$ is strictly increasing outside it. So
$w_2'=1$ almost everywhere, which is impossible for a periodic function.
This proves uniqueness. For the upper bound let $\xi=\sigma(w_P-(1-k_w))$.
On the set where $p\ge p_w+1$ the hinge is active whenever $\xi>0$, and
$w_P'\le-\xi$ there; elsewhere $w_P'\le1$. The clock spends time at least two
per period in $p\ge p_w+1$ (near its maximum, where $p\ge P-\frac12$), so
$\xi(t+T_E)\le e^{-2}\xi(t)+T_*$ and hence $\xi\le T_*/(1-e^{-2})<3T_*$.
Finally $1-k_w+3T_*<0<W_{\rm st}$ by the choice of $k_w$.
\end{proof}

Once the clock crosses every window, contraction removes the freedom in
the initial values of the local clocks and the direction filter on a
bounded entire solution. The following estimates make this precise.

\begin{lemma}[Local clocks and filter]\label{lem:filter}
Let the clock be a periodic orbit with energy $E\in(L,K_{\rm clk}-\frac12]$.
\begin{enumerate}[(a)]
\item Each local clock $u_k$ has a unique bounded entire solution, its
 canonical profile; the difference between two solutions is nonincreasing
 in absolute value and decreases by a factor at least $e^{-\kappa}$ during
 each passage through the cleanup interval.
\item The filter $v$ has a unique bounded entire solution $v_*$, the
 \emph{canonical filter}; it is periodic, $|v_*|\le1$, and $|v_*-\sgn(q)|\le2e^{-k_f}$ whenever
 $p\in[0,7]$, that is, throughout the validation window on both passages.
 The difference between two solutions decreases by the factor $e^{-k_f}$
 per unit of computational time.
\end{enumerate}
\end{lemma}

\begin{proof}
(a) The canonical profile is a periodic solution, along which the saturation
correction and cleanup term vanish (items 5 and 6 of \cref{sec:parameters}). For two
solutions, the forcing $V_{\beta_k}(\cdot)$ is the same. The functions
$u_k-\clip(u_k,[-K_{u_k},K_{u_k}])$ and
$R_{K_{u_k}}(u_k,p-p_{\rm rst})$ are nondecreasing and enter with negative
signs, so the difference $d$ satisfies
$D^+|d|\le0$, and $D^+|d|\le-\varepsilon\kappa|d|$ while $p$ is in the
cleanup interval, which lasts $1/\varepsilon$ units of time on each passage. A
bounded entire solution therefore differs from the canonical profile by at
most $e^{-n\kappa}$ times a bounded quantity, for every $n$, so it equals
it.
(b) In computational time, $v'=k_f(\sat(q)-v)$ while $|v|\le2$, so two
solutions approach each other at rate $k_f$, and the saturation term only
helps. Since $[-1,1]$ is forward invariant, the unique bounded entire
solution is periodic with $|v_*|\le1$. While $|p|\le L$ we have $|q|>1$,
so $\sat(q)=\sgn(q)$. On the increasing passage the clock reaches $p=0$
after crossing $[-L,0]$, and on the decreasing passage it reaches $p=7$
after crossing $[7,L]$; both take time at least one, because $L\ge35$.
During that time $|v_*-\sgn(q)|$ decreases by the factor $e^{-k_f}$ from
a value at most $2$, which gives the bound on the validation window.
\end{proof}

We can now recover an exact machine computation. Validation puts the
register in $\Dom$ at each section, and contraction over all past cycles
forces the workspace to be zero there. These are distinct steps: neither
is an assumption on the original physical initial state.

\begin{proposition}[Bounded entire solutions compute]\label{prop:entire}
Let $\bar y(t)$, $t\in\R$, be a bounded entire solution of the normalized
core with $b\equiv0$ along which $\delta(\bar y(t),1)=0$ for all $t$. Then
the clock is periodic with energy in $(L,K_{\rm clk}-\frac12]$, the
machine register takes values $x^{(n)}$, $n\in\Z$, at the successive
increasing passages through the validation section, and
\[
 x^{(n)}\in\Dom\quad\text{and}\quad x^{(n+1)}=f\bigl(x^{(n)}\bigr)\qquad\text{for all }n\in\Z.
\]
\end{proposition}

\begin{proof}
By \cref{lem:clock,lem:stall}(a) the clock is periodic with energy in
$(L,K_{\rm clk}-\frac12]$, and by \cref{lem:filter} the local clocks and the
filter are canonical. By \cref{lem:apriori} the solution lies in the data
box.

\emph{Validation.} At an increasing passage through $p_*=\frac72$ we have
$u_0=2$ and $|v-1|\le2e^{-k_f}$. Suppose some coordinate $x_i$ is not in
$\Dom_i$. Then $x_i\in(l_\iota+m_0,l_\iota'-m_0)$ for a forbidden interval
$(l_\iota,l_\iota')$, and $Z_\iota=A_\iota(x_i-l_\iota)+M_\iota(1-v)$ lies in
$(A_\iota m_0,\,4-A_\iota m_0+2M_\iota e^{-k_f})\subset(0,4)$ by the choice
of $k_f$. Then $T(Z_\iota,2)>0$, contradicting $\delta=0$. Hence
$x^{(n)}\in\Dom$.

\emph{Workspace.} We measure time in computational units, in which the
field is $\Phi$ and the cycle of the clock lasts $4E+4\le T_*$. Let $a_n$
be the workspace (buffer, hidden registers and temporaries) at the $n$th
section. Compare the solution over one period with the canonical
computation of \cref{lem:canonical} that starts from the same clock and
local clocks, the same $x^{(n)}$ and zero workspace. Let $d$ be the
difference of the registers and temporaries. The saturation and cleanup
terms are dissipative in each coordinate, so they do not increase the
Euclidean norm $\|d\|$; the remaining field is Lipschitz with constant
$L_{\rm ar}$. The cleanup interval is crossed on both passages; we use only
its crossing on the increasing passage. Let the period consist of $t_1$
units before that crossing, one unit in it, and $t_2$ units after it.
\begin{itemize}
\item Before the cleanup interval, $\|d\|\le e^{L_{\rm ar}t_1}\|a_n\|$.
\item During the cleanup interval all local clocks vanish, so by item~4 of
 \cref{sec:parameters} the workspace field vanishes at zero workspace, for
 every machine register in the data box. The canonical workspace is zero
 there. Since the cleanup function has slope at least one, the workspace $a$
 satisfies $D^+\|a\|\le(L_{\rm ar}-\kappa)\|a\|$, and it shrinks by the
 factor $e^{L_{\rm ar}-\kappa}$.
\item After the cleanup interval the shear clocks $u_1,\dots,u_{n_s}$ are
 nonpositive, so again the workspace field vanishes at zero workspace, and
 the discrepancy of the machine register does not feed back into the
 workspace; $\|a\|$ grows at most by the factor $e^{L_{\rm ar}t_2}$.
\end{itemize}
Altogether
\[
 \|a_{n+1}\|\le e^{L_{\rm ar}(t_1+1+t_2)-\kappa}\|a_n\|
 \le e^{L_{\rm ar}T_*-\kappa}\|a_n\|\le e^{-1}\|a_n\|,
\]
because $\kappa\ge\kappa_{\rm det}$. Since $a_n$ is bounded for $n\in\Z$,
$\|a_n\|\le e^{-j}\sup_k\|a_k\|$ for every $j$, so $a_n=0$. Then each period
is exactly the canonical computation, and $x^{(n+1)}=f(x^{(n)})$ by
\cref{lem:canonical}.
\end{proof}

\subsection{The controller}
\label{sec:controller}

We now justify the alternative used in the all-state argument. A
trajectory either reaches the shutdown region, or its normalized limit
set contains a bounded entire solution with zero error signal.
The first step is a comparison bound controlling the size of the core.
We use two standard matrix properties here. A matrix is \emph{Metzler}
if its off-diagonal entries are nonnegative, and \emph{Hurwitz} if all
its eigenvalues have negative real part. For a Metzler matrix $M$,
$e^{tM}$ is entrywise nonnegative for $t\ge0$. Thus, if
$D^+|y|\le M|y|+b(t)$ with $b(t)\ge0$, the comparison principle gives
\[
 |y(t)|\le e^{(t-t_0)M}|y(t_0)|+
       \int_{t_0}^t e^{(t-s)M}b(s)\,\dd s
\]
\citep[Chapter~3]{Smith1995}. The bound below has a Hurwitz matrix,
which will make the core decay once the scale coordinate decays.

\begin{lemma}[Comparison bound]\label{lem:comparison}
There are a rational Metzler Hurwitz matrix $M$ and a rational vector
$\omega_M\ge0$ such that every solution of~\eqref{eq:signed-system}
satisfies
\[
 D^+|y|\le M|y|+r\,\omega_M .
\]
\end{lemma}

\begin{proof}
Order the core coordinates in two groups. The first group consists of the
global clock, the local clocks, the temporaries and the filter. Each has
an equation $y_i'=-y_i+\frac54\clip(y_i,\cdot)+\varepsilon\Phi_i$ in which
$\Phi_i$ is the sum of a term bounded by a constant multiple of $r$ (by
$|\sat_r|\le r$, $|V_\beta|\le r$ and $|\pulse_1|\le2r$ after
homogenization) and a cleanup or filter term whose product with $y_i$ is
nonpositive. Hence $D^+|y_i|\le-|y_i|+\omega_{M,i}r$. The second group
consists of the registers $x,z,\zeta$ and the stall detector. For a
register, the shears contribute at most $\sum_k|c_{k,i}|(\frac12|\tau_k|+
\frac14r)$, so $D^+|y_i|\le-|y_i|+\sum_k\frac12|c_{k,i}||\tau_k|+
\omega_{M,i}r$. For the stall detector, $-\sgn(w)\,\sigma(w+k_w(p-p_wr))\le
k_w|p|+k_wp_wr$, so $D^+|w|\le-|w|+k_w|p|+\omega_{M,w}r$. Thus
$M=\left(\begin{smallmatrix}-I&0\\\Lambda&-I\end{smallmatrix}\right)$ with
$\Lambda\ge0$, which is Metzler and Hurwitz. The error signal does not
enter the core.
\end{proof}

Say that a solution of~\eqref{eq:signed-system} \emph{shuts down} if
$r(t_0)=0$, or $r(t_0)>0$ and $g(t_0)\ge\frac54r(t_0)$, for some $t_0\ge0$.

\begin{lemma}[Shutdown]\label{lem:shutdown}
The face $\{r=0\}$ and the shutdown region are forward invariant, and every
solution that shuts down converges to $0$ exponentially fast.
\end{lemma}

\begin{proof}
If $r=0$ then $r'=\sigma(-g)=0$. If $r>0$ and $g\ge\frac54r$, then
$r'=-r$, and $b=g/r$ satisfies $b'=\sigma(2H-4)\ge0$, so the region is
invariant. In both cases $r$ decays exponentially, and by
\cref{lem:comparison}, since $M$ is Hurwitz and $e^{tM}\ge0$, so does $y$;
then $\delta(y,r)$ decays exponentially, being Lipschitz and vanishing at
$0$. In the shutdown region $\sigma(g-\frac54r)=g-\frac54r$ and
$\sigma(2h-4r)=2\sigma(h)+O(r)$, so $(h,g)$ satisfies
\[
 h'=-h+\tfrac54\sigma(h)-2g+\eta_1(t),\qquad g'=-g+2\sigma(h)+\eta_2(t),
\]
with exponentially decaying $\eta_1,\eta_2$; the same holds on the face
$r=0$. In the coordinates $\xi=\sqrt2h$, $\chi=\sqrt2g$ the unperturbed
system is $(\xi',\chi')=(\frac14\xi-2\chi,\,2\xi-\chi)$ for $\xi\ge0$ and
$(-\xi-2\chi,\,-\chi)$ for $\xi\le0$. The function
\[
 \mathcal L(\xi,\chi)=\begin{cases}\xi^2-\frac25\xi\chi+\chi^2,&\xi\ge0,\\
 \frac15\xi^2-\frac25\xi\chi+\chi^2,&\xi\le0,\end{cases}
\]
is continuously differentiable and positive definite, and along the
unperturbed system
\[
 \mathcal L'=-\tfrac3{10}\xi^2+\tfrac3{10}\xi\chi-\tfrac65\chi^2\quad(\xi\ge0),\qquad
 \mathcal L'=-\tfrac25\xi^2-\tfrac65\chi^2\quad(\xi\le0),
\]
both negative definite. So $\mathcal L'\le-c\mathcal L+C|\eta(t)|^2$ along
the perturbed system, and $(h,g)\to0$ exponentially.
\end{proof}

\begin{lemma}[Controller]\label{lem:controller}
Let a solution of~\eqref{eq:signed-system} have $r(0)>0$ and never shut
down. Then, in normalized coordinates, $H$ is nondecreasing and bounded,
$\int_0^\infty\delta(\bar y(t),1)\,\dd t<\infty$, $b(t)\to0$,
$(\log r)'\to\frac14$, $\bar y$ is bounded and $\delta(\bar y(t),1)\to0$.
The $\omega$-limit set of $(\bar y,H,b)$ is nonempty and compact, and every
point of it lies on a bounded entire solution of the normalized core with
$b\equiv0$ along which $\delta=0$.
\end{lemma}

\begin{proof}
Since the solution never shuts down, it stays in the active region and the
equations~\eqref{eq:normalized} hold. They give $H'\ge\delta\ge0$, so $H$
is nondecreasing. If $H$ reached $\frac{105}{32}$, then $\sigma(2H-4)\ge
\frac{41}{16}$ and $(\frac54-b)b\le\frac{25}{16}$, so $b'\ge1$ from then on,
and $b$ would reach $\frac54$; so $H<\frac{105}{32}$ and
$\int_0^\infty\delta\le\frac{105}{32}-H(0)$.

If $H(t_1)>0$ for some $t_1$, then $H'\ge H(t_1)b$ for $t\ge t_1$, so
$\int b<\infty$; since $b'$ is bounded, $b$ is uniformly continuous, and
hence $b\to0$. If $H\le0$ throughout, then $b'=-(\frac54-b)b$ and $b$
decreases to $0$ exponentially. Either way $b\to0$ and
$(\log r)'=\frac14-b\to\frac14$.

Dividing \cref{lem:comparison} by $r$ gives $D^+|\bar y|\le(M-(\log r)'I)
|\bar y|+\omega_M$. Once $(\log r)'\ge\frac18$, the matrix $M-\frac18I$ is
Metzler and Hurwitz, so $\bar y$ is bounded. Then $\bar y'$ is bounded, so
$t\mapsto\delta(\bar y(t),1)$ is uniformly continuous; being integrable and
nonnegative, it tends to zero. Also $H$ converges, to a limit at most $2$,
because otherwise $b'$ would eventually be bounded below by a positive
constant.

The normalized system~\eqref{eq:normalized} is autonomous and its
solution is bounded, so its $\omega$-limit set is nonempty, compact and
invariant, and through each of its points passes a solution defined for
all $t\in\R$ and contained in the $\omega$-limit set. On this set $b=0$ and
$\delta=0$, and with $b\equiv0$ the core equation in~\eqref{eq:normalized}
does not involve $H$.
\end{proof}

\subsection{Realization on the nonnegative orthant}
\label{sec:realization}

The signed system is not yet of the form $\dot X=-X+\sigma(AX)$ on an
orthant: the core and the accumulator take both signs. In every equation
of~\eqref{eq:signed-system}, the derivative of a coordinate is minus that
coordinate plus a rational combination of ReLUs of linear forms, because $\clip(y,[-a,a])=\sigma(y+a)-\sigma(y-a)-\sigma(a)$ for
$a\ge0$, every constant has been replaced by a multiple of $r=\sigma(r)$, and
linear terms can be written as $t=\sigma(t)-\sigma(-t)$. Collect the signed
coordinates as $\hat y=(y,h)$. Then there are rational matrices $\mathsf G$
and $\mathsf L$ with
\begin{equation}
 \hat y'=-\hat y+\mathsf G\,\sigma\bigl(\mathsf L(\hat y,r,g)\bigr),
 \label{eq:shallow}
\end{equation}
together with the equations for $r$ and $g$, in which $h$ enters linearly.

Introduce nonnegative coordinates $\nu$ (one for each row of $\mathsf L$,
that is, one for each ReLU unit) and two nonnegative \emph{offset} vectors
$o^+,o^-$ of the dimension of $\hat y$, and consider
\begin{equation}
\begin{aligned}
 \nu'&=-\nu+\sigma\bigl(\mathsf L(\mathsf G\nu+o^+-o^-,\,r,\,g)\bigr),\qquad
 (o^\pm)'=-o^\pm,\\
 r'&=-r+\sigma\bigl(\tfrac54r-g\bigr),\qquad
 g'=-g+\sigma\bigl(2(\mathsf G\nu+o^+-o^-)_h-4r\bigr).
\end{aligned}
\label{eq:realization}
\end{equation}
With $X=(r,g,\nu,o^+,o^-)$, this is exactly $X'=-X+\sigma(A_\Tm X)$ for a
rational matrix $A_\Tm$, obtained by collecting coefficients; the rows of
$o^\pm$ are zero.

\begin{lemma}[Realization]\label{lem:realization}
Let $X(t)$ solve~\eqref{eq:realization} with $X(0)\ge0$. Then
$\hat y=\mathsf G\nu+o^+-o^-$, together with $r$ and $g$, solves the signed
system. Every state $(\hat y,r,g)$ of the signed system, with $r,g\ge0$,
is of this form, with $\nu=0$, $o^+=\sigma(\hat y)$ and $o^-=\sigma(-\hat y)$.
If every solution of the signed system converges to zero, then every
solution of~\eqref{eq:realization} with $X(0)\ge0$ converges to zero.
\end{lemma}

\begin{proof}
Differentiating, $\hat y'=\mathsf G\nu'+(o^+)'-(o^-)'=-\hat y+\mathsf G
\sigma(\mathsf L(\hat y,r,g))$, which is~\eqref{eq:shallow}. The second
statement is clear. For the third, $(\hat y,r,g)\to0$ by assumption and
$o^\pm\to0$; then the forcing term in the $\nu$ equation tends to zero, and
variation of constants gives $\nu\to0$.
\end{proof}

We call $\mathsf S X=(\mathsf G\nu+o^+-o^-,r,g)$ the \emph{projection} of
$X$. The rates of~\eqref{eq:realization} depend on $X$ only through its
projection: there is a rational matrix $\mathsf H$ with $A_\Tm=\mathsf H
\mathsf S$. This structure is used in \cref{sec:unstable}.

\paragraph{What an event does} It helps to translate the Hawkes process
with matrix $A_\Tm$ back into the language of the signed system. The
dimension is $d_\Tm=2+n_\nu+2\dim\hat y$, where $n_\nu$ is the number of
ReLU units in~\eqref{eq:shallow}. There is one type of event for each
coordinate of $X$. An event of type $r$ or $g$ increases $r$ or $g$ by one.
An event of the type of the $j$th coordinate of $\nu$ moves $\hat y$ by the
$j$th column of $\mathsf G$; such events occur at a rate close to the $j$th
ReLU unit of~\eqref{eq:shallow} when the state is large. An event of type
$o^\pm_i$ moves the $i$th coordinate of $\hat y$ by $\pm1$; since the rows
of $A_\Tm$ for the offsets vanish, these events occur at rate exactly one,
whatever the state. They play no role in the fluid limit, but in
\cref{sec:unstable} they allow the process to enter, with positive
probability, the open neighborhood used to start the escape argument.

\subsection{Proof of \texorpdfstring{\cref{thm:flows}}{the deterministic simulation theorem}}
\label{sec:proof-flows}

The matrix $A_\Tm$ of \cref{sec:realization}, built with the parameters of
\cref{sec:parameters} (or $A_\Tm=(0)$ if $\mathcal J=\emptyset$), is
computed from $\Tm$ by finitely many explicit rational operations, whose
number is bounded in advance in terms of the size of $\Tm$, so the map
$\Tm\mapsto A_\Tm$ is primitive recursive.
The formal counterpart fixes one implementation of this map;
\cref{app:formal} identifies it and distinguishes the optional zero-matrix
shortcut above from the literal output of the formal construction.

(a) Suppose $\Tm$ is mortal, and consider a solution of the signed system.
If it shuts down, it converges to zero by \cref{lem:shutdown}. Otherwise,
by \cref{lem:controller}, there is a bounded entire solution of the
normalized core with $b\equiv0$ and $\delta\equiv0$. By
\cref{prop:entire} its values at the validation sections form an infinite
itinerary of $f$ in $\Dom$, and by \cref{lem:itinerary} $\Tm$ has an
infinite run, a contradiction. So every solution of the signed system
converges to zero, and by \cref{lem:realization} every solution of the
fluid equation for $A_\Tm$ does too.

(b) Suppose $\Tm$ has an infinite run. By \cref{lem:encode-run} there is an
itinerary $x^{(0)},x^{(1)},\dots$ of $f$ in $\Core$. Start the signed system
with $r=1$, $h=g=0$, the clock at the validation section with amplitude in
$(p_w+\frac52,p_w+3)$, canonical local clocks, the canonical filter $v_*$ and
the periodic stall detector of \cref{lem:stall}(b) at the corresponding phase,
zero workspace and $x=x^{(0)}$. By \cref{lem:canonical,lem:filter,lem:stall}
and induction over the clock periods, the core performs the canonical
computation forever, all saturation terms and cleanup terms
vanish, $\delta\equiv0$,
and $h=g=0$ for all time (indeed $h=g=0$ is consistent with the controller
equations when $\delta=0$). Then $r(t)=e^{t/4}$. Realizing the initial
state by $\nu=0$ and $o^\pm=\sigma(\pm\hat y)$, \cref{lem:realization}
turns this solution into a solution $X(t)$ of the fluid equation for
$A_\Tm$, one of whose coordinates is $r(t)=e^{t/4}$. Hence
$\|X(t)\|\ge e^{t/4}$. The initial state of this solution need not be
rational; only the matrix $A_\Tm$ is an input to the decision problem.
\qed

\section{Halting gives an invariant probability}
\label{sec:stable}

In this section $A\in\Q^{d\times d}$ is arbitrary, and we write $P_t$,
$\varphi_t$ and $F$ for $P^A_t$, $\varphi^A_t$ and $F_A$.

\begin{proposition}\label{prop:stable}
If $A$ is globally attractive, then the Hawkes process~\eqref{eq:model}
has an invariant probability $\pi$ with $\int\|x\|^2\pi(\dd x)<\infty$.
\end{proposition}

The argument follows the fluid-limit approach to the stability of
stochastic networks \citep{RybkoStolyar1992,Dai1995,Stolyar1995}: the
fluid equation contracts at large scales, the process follows the fluid
equation at large scales, and the resulting quadratic drift bound gives
tight occupation measures. A weak limit of these measures is invariant.
The argument uses attraction from every point of the orthant: convergence
only from specially prepared simulation states would not provide the
uniform contraction needed here.

\subsection{Uniform exponential decay}

For positively homogeneous systems, global attractivity implies uniform
exponential stability; see Rosier~\cite{Rosier1992} for related statements. We
include the short proof.

\begin{lemma}\label{lem:exp-decay}
Let $\mathcal K\subseteq\R^n$ be a closed cone that is invariant under the
flow $\phi_t$ of a globally Lipschitz vector field $G$ with
$G(cx)=cG(x)$ for $c\ge0$. If $\phi_t(x)\to0$ for every $x\in\mathcal K$,
then there are $C_0,a>0$ with $\|\phi_t(x)\|\le C_0e^{-at}\|x\|$ for all
$x\in\mathcal K$ and $t\ge0$.
\end{lemma}

\begin{proof}
If $\mathcal K\subseteq\{0\}$, the conclusion is immediate. Otherwise,
let $L_G$ be a Lipschitz constant of $G$. Since $G(0)=0$, Gronwall's
inequality gives $\|\phi_s(x)\|\le e^{L_Gs}\|x\|$. For each unit vector
$e\in\mathcal K$ choose $t_e>0$ with $\|\phi_{t_e}(e)\|<\frac12$. By
continuity of $\phi_{t_e}$ this inequality holds on a neighbourhood of
$e$ in the compact set of unit vectors of $\mathcal K$. Choose a finite
subcover, with times $t_1,\dots,t_k$, and put $T=\max_it_i$ and
$t_{\min}=\min_it_i$. Given $x\ne0$, choose $i$ with $x/\|x\|$ in the
$i$th neighbourhood; by homogeneity $\|\phi_{t_i}(x)\|<\|x\|/2$. Repeating
from $\phi_{t_i}(x)$, we obtain times $0=\theta_0<\theta_1<\cdots$ with
$\theta_{j+1}-\theta_j\in[t_{\min},T]$ and
$\|\phi_{\theta_j}(x)\|\le2^{-j}\|x\|$ (if the trajectory reaches $0$ it
stays there). For $t\in[\theta_j,\theta_{j+1})$ we have
$\|\phi_t(x)\|\le e^{L_GT}2^{-j}\|x\|$ and $j>t/T-1$, so
$\|\phi_t(x)\|\le2e^{L_GT}\exp(-t\log2/T)\|x\|$.
\end{proof}

\subsection{Moments and fluid approximation}

\begin{lemma}\label{lem:fluid-approx}
For every $T<\infty$ there is $C_T<\infty$ such that, for every
$x\in\R_+^d$,
\begin{align}
 \sup_{t\le T}\E_x\|X(t)\|^2&\le C_T\bigl(1+\|x\|^2\bigr),\label{eq:second-moment}\\
 \E_x\sup_{t\le T}\bigl\|X(t)-\varphi_t(x)\bigr\|^2&\le C_T\bigl(1+\|x\|\bigr).
 \label{eq:fluid-approx}
\end{align}
Moreover the semigroup is Feller: for every bounded continuous $f$ and
$t\ge0$, the function $x\mapsto P_tf(x)=\E_xf(X(t))$ is continuous.
\end{lemma}

\begin{proof}
Write $\Sigma(y)=\|y\|_1$ for $y\ge0$, $\Lambda(y)=\sum_i\lambda_i(y)$ for
the total rate and $N(t)$ for the total number of events in $(0,t]$. Then
$\Lambda(y)\le d+\ell\Sigma(y)$ with $\ell=\max_j\sum_i|A_{ij}|$. Between
events $\Sigma$ decays at rate one, and each event increases it by one, so
$\Sigma(X(t))^2$ changes by $2\Sigma+1$ at an event and has derivative
$-2\Sigma^2$ between events. Stopping at the time $T_n$ of the $n$th event
and using the compensator of $N$,
\begin{align*}
 \E\,\Sigma\bigl(X(t\wedge T_n)\bigr)^2&\le\Sigma(x)^2
 +\E\int_0^{t\wedge T_n}\bigl(2\Sigma(X(s))+1\bigr)\Lambda(X(s))\,\dd s\\
 &\le\Sigma(x)^2+C\int_0^t\bigl(1+\E\,\Sigma(X(s\wedge T_n))^2\bigr)\dd s.
\end{align*}
Gronwall's inequality gives a bound uniform in $n$; letting $n\to\infty$
(there is no explosion by \cref{prop:wellposed}) and using Fatou's lemma
gives~\eqref{eq:second-moment}. The same argument for $\Sigma$ instead of
$\Sigma^2$ gives $\E_x\Sigma(X(t))\le C_T(1+\|x\|)$ for $t\le T$.

Let $M_i(t)=N_i(t)-\int_0^t\lambda_i(X(s))\,\dd s$. These are martingales
without common jumps, with $\E M_i(t)^2=\E\int_0^t\lambda_i(X(s))\,\dd s$
\citep[Chapter~II]{Bremaud1981}. By Doob's inequality and the first-moment
bound,
\[
 \E\sup_{t\le T}\|M(t)\|^2\le4\,\E\int_0^T\Lambda(X(s))\,\dd s\le C_T(1+\|x\|).
\]
Write $\lambda(y)=\sigma(\one+Ay)=\sigma(Ay)+\gamma(y)$, where
$\|\gamma(y)\|\le\sqrt d$. Since $X(t)=x-\int_0^tX(s)\,\dd s+N(t)$, the
difference $\Delta(t)=X(t)-\varphi_t(x)$ satisfies
\[
 \Delta(t)=\int_0^t\bigl(F(X(s))-F(\varphi_s(x))\bigr)\dd s
 +\int_0^t\gamma(X(s))\,\dd s+M(t).
\]
With $L_F$ the Lipschitz constant of $F$, Gronwall's inequality gives
$\sup_{t\le T}\|\Delta(t)\|\le e^{L_FT}(\sqrt dT+\sup_{t\le T}\|M(t)\|)$,
and~\eqref{eq:fluid-approx} follows.

For the Feller property, drive the solutions $X^x$ and $X^y$ from $x$ and
$y$ by the same Poisson random measures. Between events their difference
decays; an atom of $\Pi_i$ accepted by both does not change it; and an
atom accepted by only one of them changes $\|X^x-X^y\|_1$ by at most one.
The expected number of atoms of the latter kind in $(0,t]$ is
$\E\int_0^t\sum_i|\lambda_i(X^x(s))-\lambda_i(X^y(s))|\,\dd s\le
\ell\int_0^t\E\|X^x(s)-X^y(s)\|_1\,\dd s$. Hence $m(t)=\E\sup_{s\le
t}\|X^x(s)-X^y(s)\|_1$ satisfies $m(t)\le\|x-y\|_1+\ell\int_0^tm(s)\,\dd s$,
so $m(t)\le e^{\ell t}\|x-y\|_1$. Thus $X^y(t)\to X^x(t)$ in probability as
$y\to x$, and $\E f(X^y(t))\to\E f(X^x(t))$ for bounded continuous $f$.
\end{proof}

\subsection{Proof of \texorpdfstring{\cref{prop:stable}}{Invariant probability from fluid attraction}}

By \cref{lem:exp-decay} applied to $F$ on $\R_+^d$, there is $T>0$ with
$\|\varphi_T(x)\|\le\frac14\|x\|$ for all $x\ge0$. By~\eqref{eq:fluid-approx},
\[
 \E_x\|X(T)\|^2\le2\|\varphi_T(x)\|^2+2\E_x\|X(T)-\varphi_T(x)\|^2
 \le\tfrac18\|x\|^2+2C_T(1+\|x\|)\le\tfrac12\|x\|^2+C,
\]
with $C=2C_T+\frac83C_T^2$, using $2C_T\|x\|\le\frac38\|x\|^2+\frac83C_T^2$.
By the Markov property, $\E_x\|X((n+1)T)\|^2\le\frac12\E_x\|X(nT)\|^2+C$, so
$\E_x\|X(nT)\|^2\le\|x\|^2+2C$ for all $n$. Combined
with~\eqref{eq:second-moment} on the intervals $[nT,(n+1)T]$, this gives
\[
 m_2:=\sup_{t\ge0}\E_x\|X(t)\|^2<\infty
\]
for each fixed $x$.

Fix $x$ and consider the occupation measures
$\nu_t=t^{-1}\int_0^tP_s(x,\cdot)\,\dd s$. By Markov's inequality
$\nu_t(\{\|y\|>K\})\le m_2/K^2$, so the family $(\nu_t)$ is tight, and by
Prokhorov's theorem there are $t_n\to\infty$ and a probability measure
$\pi$ on $\R_+^d$ with $\nu_{t_n}\to\pi$ weakly. This is the argument of
Krylov and Bogoliubov~\cite{KrylovBogoliubov1937}; see Da Prato and Zabczyk~\cite[Section~3.1]{DaPratoZabczyk1996}
for the version for Feller semigroups used here.
For $u>0$ and bounded continuous $f$, the semigroup property gives
\[
 \bigl|\nu_t(P_uf)-\nu_t(f)\bigr|
 =\frac1t\Bigl|\int_t^{t+u}P_sf(x)\,\dd s-\int_0^uP_sf(x)\,\dd s\Bigr|
 \le\frac{2u\|f\|_\infty}t.
\]
Since $P_uf$ is bounded and continuous (\cref{lem:fluid-approx}), letting
$t=t_n\to\infty$ gives $\pi(P_uf)=\pi(f)$. Hence $\pi P_u=\pi$ for every
$u>0$, so $\pi$ is invariant. Finally, for every $K$,
$\int(\|y\|^2\wedge K)\,\pi(\dd y)=\lim_n\int(\|y\|^2\wedge K)\,
\nu_{t_n}(\dd y)\le m_2$, and letting $K\to\infty$ shows that $\pi$ has a
finite second moment. \qed

\medskip
No irreducibility is used. The argument gives existence only, not
uniqueness of the invariant probability or convergence to it.

\section{Non-halting excludes invariant probabilities}
\label{sec:unstable}

\begin{theorem}\label{thm:unstable}
Let $\Tm$ be a Turing machine with a designated blank that has an infinite
run from a finite configuration, and let $A=A_\Tm$ be the matrix of
\cref{thm:flows}. Then for every $X_0\in\R_+^d$ the Hawkes process with
matrix $A$ started from $X_0$ satisfies $\P_{X_0}(\|X(t)\|\to\infty)>0$. In
particular it has no invariant probability.
\end{theorem}

An escaping trajectory from one exceptional initial state would not
exclude an invariant probability supported elsewhere. We prove positive escape
probability from every physical state, then integrate that probability
against any putative invariant probability. This is why the negative conclusion
covers invariant probabilities without moment assumptions.

The proof has three steps.
\begin{enumerate}[1.]
\item \emph{Escape from a target set} (\cref{prop:local-escape}). There
 are a set $\mathcal O$ of normalized states and a scale $R_*$ such that,
 from every state whose scale coordinate exceeds $R_*$ and whose
 normalized projection lies in $\mathcal O$, the process escapes to
 infinity with probability at least $\frac12$. The states of this
 \emph{target set} encode the infinite run of $\Tm$ at a large scale. This
 is where the computation has to survive the noise forever, and the
 argument is an application of \cref{prop:survival}.
\item \emph{Accessibility} (\cref{lem:accessibility}). From every state
 the process reaches the target set with positive probability.
\item \emph{No invariant probability} (\cref{lem:tail}). If the escape
 probability is positive from every state, no invariant probability
 exists.
\end{enumerate}

Most of the section prepares the first step by verifying the hypotheses
of \cref{prop:survival}. \Cref{sec:projected} reduces the process to a
\emph{projected process}, whose law depends only on its initial value, and
shows that it follows the fluid equation with relative fluctuations of
order $R^{-1/2}$; this gives hypothesis~(ii). \Cref{sec:cycle-coordinates,sec:returns,sec:det-cycle}
study one cycle of the fluid equation started
near a canonical cycle, in coordinates that separate the fast, slow and
neutral directions of \cref{tab:cascade}, and \cref{sec:cycle-process}
transfers the result to the process; this gives hypothesis~(i).
\Cref{sec:escape} chooses the target set and applies the proposition.

Throughout this section $\Tm$ and its infinite run from a finite
configuration are fixed. All constants may depend on $\Tm$, on the run and
on the choices made below, but never on the index $n$ of a cycle or on the
scale $R$ of the process. Recall that the matrix $A$ was fixed in
\cref{sec:flows} from $\Tm$ alone; the run is used only in the proofs.
\Cref{tab:constants} at the end of \cref{sec:escape} lists the order in
which the constants are chosen.

\subsection{The projected process}
\label{sec:projected}

The nonnegative realization has more coordinates than the signed system
it represents. Some of these coordinates can be large while cancelling in
the projection. We first show that this redundancy does not affect the
probabilistic estimate: all firing rates depend only on the projected
state. We use the following three representations.
\begin{center}\small
\begin{tabularx}{\textwidth}{@{}lX@{}}
\toprule
Representation & Purpose\\
\midrule
$X\in\R_+^d$ & The physical Hawkes memory state; invariant probabilities are measures on this space.\\
$W=\mathsf SX$ & The signed state represented by $X$; its value determines every firing rate.\\
$W/r$, when $r>0$ & The normalized state; it records the computation separately from its scale $r$.\\
\bottomrule
\end{tabularx}
\end{center}
The local escape proof uses $r>0$. The accessibility argument in
\cref{sec:reaching} will cover every physical initial state, including
those with $r=0$.

Recall from \cref{sec:realization} that the state of the Hawkes process is
$X=(r,g,\nu,o^+,o^-)$ and that its projection is $W=\mathsf SX=(\hat y,r,g)$
with $\hat y=(y,h)=\mathsf G\nu+o^+-o^-$. Since $A=\mathsf H\mathsf S$, the
rate of events of type $i$ is $\sigma(1+(\mathsf HW)_i)$, a function of the
projection. Between events $X$, and hence $W$, decays at rate one; an event
of type~$i$ changes $X$ by $e_i$ and $W$ by $\mathsf Se_i$. Therefore $W$
solves the thinning equation
\[
 W(t)=e^{-t}W(0)+\sum_i\int_{(0,t]\times[0,\infty)}e^{-(t-s)}\,\mathsf Se_i\,
 \one\bigl\{z<\sigma(1+(\mathsf HW(s-))_i)\bigr\}\,\Pi_i(\dd s,\dd z).
\]
The argument of \cref{prop:wellposed}(b) applies to this equation: among
paths with finitely many accepted atoms on bounded time intervals, which
includes $\mathsf SX$, it determines $W$ pathwise from $W(0)$ and the
noise. If two initial states have the same projection, realize both
processes with the same noise on the reference space of
\cref{app:poisson}; by this pathwise argument their projected paths agree
at all times, almost surely. Hence the law of the \emph{projected process}
$(W(t))_{t\ge0}$ depends on $X(0)$ only
through $W(0)$: states with the same projection have the same projected
dynamics, however large the coordinates that cancel in the projection. The
fluid equation of the projected process is $W'=-W+\mathsf S\sigma(\mathsf
HW)$, which is the signed system~\eqref{eq:signed-system}; we write
$\psi_t$ for its flow. If $\varphi_t$ is the flow of the fluid equation for
$A$, then $\mathsf S\varphi_t=\psi_t\mathsf S$, and
$\psi_t(Rw)=R\,\psi_t(w)$ for $R>0$ by homogeneity.

Two simple facts about the projected process will be used repeatedly. First,
between events all coordinates of $W$ decay at the same rate, so, when
$r>0$, the \emph{normalized projected state} $W/r$ is constant between events. At an
event of type $i$ it jumps by
\[
 \frac{W+\mathsf Se_i}{r+(\mathsf Se_i)_r}-\frac Wr
 =\frac{\mathsf Se_i-(\mathsf Se_i)_r\,W/r}{r+(\mathsf Se_i)_r},
\]
where $(\mathsf Se_i)_r\in\{0,1\}$ is the scale component of $\mathsf Se_i$;
this jump is of order $1/r$ when $W/r$ is bounded. Second, since events
never decrease $r$, we have $r(t)\ge e^{-(t-s)}r(s)$ for $s\le t$.

\begin{lemma}[Fluid approximation]\label{lem:proj-fluid}
For every compact set $\mathcal K$ of normalized projected states and every
$T<\infty$ there is $C<\infty$ with the following property. Let $\tau$ be
a stopping time, and put $R=r(\tau)$ on $\{\tau<\infty\}$. On the event
that $\tau<\infty$, $R\ge1$ and $W(\tau)/R\in\mathcal K$, let
\[
 e=\sup_{0\le t\le T}\Bigl\|\frac{W(\tau+t)}R-\psi_t\Bigl(\frac{W(\tau)}R\Bigr)\Bigr\|.
\]
Then $\E[e^2\mid\mathcal F_\tau]\le C/R$ almost surely on this event.
\end{lemma}

\begin{proof}
By the strong Markov property (\cref{prop:wellposed}(d)), on
$\{\tau<\infty\}$ and conditionally on $\mathcal F_\tau$, the process
$X(\tau+\cdot)$ is a solution from $X(\tau)$, so its projection is the
projected process from $W(\tau)$. Since the law of the projected process
depends only on its initial value, it suffices to prove the following: if
$w=(\hat y,r,g)$ with $r=R\ge1$ and $w/R\in\mathcal K$, then the projected
process from $w$ satisfies $\E\sup_{t\le T}\|W(t)-\psi_t(w)\|^2\le CR$. We
may realize it by the Hawkes process from
$X_0=(r,g,0,\sigma(\hat y),\sigma(-\hat y))$, for which $\mathsf SX_0=w$ and
$\|X_0\|_1=\|w\|_1\le C_{\mathcal K}R$. By \cref{lem:fluid-approx},
$\E\sup_{t\le T}\|X(t)-\varphi_t(X_0)\|^2\le C_T(1+\|X_0\|)$, and applying
$\mathsf S$ gives $\E\sup_{t\le T}\|W(t)-\psi_t(w)\|^2\le\|\mathsf S\|^2C_T
(1+C_{\mathcal K}R)$. Dividing by $R^2$ and using $\psi_t(w)=R\,\psi_t(w/R)$
gives the claim.
\end{proof}

\subsection{Reference cycles and error coordinates}
\label{sec:cycle-coordinates}

\paragraph{The encoded run and its precision} By \cref{lem:encode-run}
there are an open box $\Theta\subset\R^4$ of \emph{encoding parameters} $\theta=
(\theta_1,\dots,\theta_4)$, namely the offset of the label, the two bottom
values and the initial history value, and encodings
$x^{(n)}(\theta)\in\Core$ of the $n$th configuration of the run, for
$\theta\in\Theta$ and $n\ge0$, with $f(x^{(n)}(\theta))=x^{(n+1)}(\theta)$.
Let $\ell_0$ be the larger length of the two initial stack words.

\begin{lemma}[Precision]\label{lem:precision}
For each $n$, the map $\theta\mapsto x^{(n)}(\theta)$ extends to an
invertible affine map of $\R^4$. Its inverse $\chi_n\colon\R^4\to\R^4$ is
affine with Lipschitz constant at most $B^{\ell_0+n}$.
\end{lemma}

\begin{proof}
The map is diagonal. The label coordinate is $j_n+\theta_1$, where $j_n$ is
the label of the $n$th configuration. A stack coordinate is
$P_w(\theta_i)$ ($i=2,3$), where $w$ is the current stack word, of length at
most $\ell_0+n$ because each step pushes at most one symbol; its derivative
in $\theta_i$ is $B^{-|w|}$. The history coordinate is the composition of
$n$ maps $u\mapsto(u+4k)/B$ applied to $\theta_4$, with derivative $B^{-n}$.
\end{proof}

This lemma quantifies the loss of precision described in
\cref{sec:mechanism}: an error in the encoded state after $n$ steps
corresponds to an error in the encoding parameters up to $B^{\ell_0+n}$ times as large,
and the encoding parameters must stay in $\Theta$ forever. Fix compact boxes $\Theta_{\rm in}\subset{\rm int}\,
\Theta_{\rm out}$ and $\Theta_{\rm out}\subset\Theta$, and put
$\Core_f=\{x\in\Core:f(x)\in\Core\}$, a compact set containing every
$x^{(n)}(\theta)$ with $\theta\in\Theta_{\rm out}$.

\paragraph{Sections and their coordinates} We write the normalized
projected state as $\varpi=W/r=(\bar y,H,1,b)$, with $\bar y=y/r$, $H=h/r$
and $b=g/r$, and denote the normalized clock by $(\bar p,\bar q)$. Fix
compact intervals of clock energies and accumulator values
\[
 \mathcal E_0\subset{\rm int}\,\mathcal E_{\rm in},\quad
 \mathcal E_{\rm in}\subset{\rm int}\,\mathcal E,\quad
 \mathcal E\subset\mathcal E_{\rm can},\qquad
 \mathcal H=[\tfrac14,\tfrac34],\quad \mathcal H_{\rm in}=[\tfrac38,\tfrac58],
\]
where $\mathcal E_{\rm can}$ is the band~\eqref{eq:energy-band} and
$\mathcal E_0$ has nonempty interior. (Any compact subinterval of $(0,2)$
would do for $\mathcal H$.) Put $\eta_{\max}=\frac1{16}$. The \emph{section
strip} consists of the normalized states with $|\bar p-p_*|\le\eta_{\max}$
and $\bar q>1$; there $E=\Psi(\bar p)+\Psi(\bar q)=\bar p+\bar q-1$. A
normalized state in the strip has the following \emph{section coordinates}:
\begin{itemize}
\item the \emph{neutral} coordinates: the machine register $x$, the clock
 energy $E$, the offset $\eta=\bar p-p_*$ and the accumulator $H$;
\item the \emph{fast} coordinates $a$: the local clocks $u_0,\dots,u_{n_s}$
 and the workspace (buffer, hidden registers and temporaries), with
 canonical value $a_*$ ($u_0=2$, everything else zero), which is the same
 at every point of the strip;
\item the \emph{slow} coordinates $m=(\bar v,\bar w)$: the filter and the
 stall detector;
\item the controller ratio $b$.
\end{itemize}
These are an affine coordinate system on the strip: every coordinate of
$\varpi$ is accounted for, and $(\bar p,\bar q)$ is an affine function of
$(E,\eta)$. For $E\in\mathcal E_{\rm can}$ the canonical filter and the
periodic stall detector (\cref{lem:filter,lem:stall}) are periodic
functions along the clock orbit of energy $E$; let $M_*(E,\eta)$ be their
value at the point of the strip with offset $\eta$. We measure the
deviation from a canonical cycle by
\[
 e_f=\|a-a_*\|,\qquad e_s=\|m-M_*(E,\eta)\|,\qquad b,
\]
using the Euclidean norm.
The \emph{fast field} is the part of $\Phi$ governing the fast
coordinates, without the cleanup terms.

\paragraph{Why these groups} A canonical cycle is the exact reference
evolution with zero workspace error and periodic filter and stall-detector
values. Fast and slow refer to how deviations contract over a
whole cycle, rather than to event rates. This is the distinction used in
\cref{prop:survival} (\cref{tab:cascade}). The fast coordinates are driven
to their canonical values by the cleanup in every cycle, so their deviation
shrinks by a large factor (\cref{lem:det-cycle}). The filter and the stall
detector approach their periodic solutions only by a fixed factor per
cycle (\cref{lem:slow}), which need not be small; this is harmless,
because they influence the accumulator but not the machine register. The
neutral coordinates are not restored: a canonical cycle maps the register
$x$ to $f(x)$ and leaves $E$ and $H$ unchanged, and nothing pulls a
perturbed value back. In \cref{prop:survival} the register enters through
its encoding parameters, and $E$ and $H$ form the neutral coordinates $V_n$. (The offset $\eta$, listed above with the neutral
coordinates, behaves differently: it is set to zero, up to $O(1/r)$, at
every return to the section.) The controller ratio $b$
decays during every cycle and will be combined with the fast deviation.

\paragraph{Three levels of sets} Each quantity that a cycle does not
restore, namely the encoding parameters, the clock energy and the accumulator, comes
with three nested sets (\cref{tab:levels}). The innermost sets describe
the initial states of the escape argument, the target set of
\cref{sec:escape}. The middle sets describe the states at the start of
the cycles whose entrance states satisfy the required bounds;
\cref{prop:survival} keeps every entrance state in them. The outer sets
give the room needed within one cycle:
a cycle that starts in the middle sets for $E$ and $H$ ends in the outer
ones (\cref{lem:det-cycle,lem:sto-cycle}), and $\Theta$ is the box of
valid encoding parameters. The gaps between the inner and middle sets absorb the
errors accumulated over all cycles; for $E$ and $H$, those between the
middle and outer sets absorb the error of a single cycle.

\begin{table}[t]
\caption{Nested sets for the quantities that a cycle does not restore.}
\label{tab:levels}
\centering\small
\begin{tabularx}{\textwidth}{@{}lXXX@{}}
\toprule
 & Initial states & Start of every cycle & Outer set\\
\midrule
parameters $\theta$ & $\Theta_{\rm in}$ & $\Theta_{\rm out}$ & $\Theta$\\
clock energy $E$ & $\mathcal E_0$ & $\mathcal E_{\rm in}$ & $\mathcal E\subset\mathcal E_{\rm can}$\\
accumulator $H$ & $(\frac7{16},\frac9{16})$ & $\mathcal H_{\rm in}=[\frac38,\frac58]$ & $\mathcal H=[\frac14,\frac34]$\\
\bottomrule
\end{tabularx}
\end{table}

A \emph{canonical section state} is a state in the strip with $x\in\Core_f$,
$E\in\mathcal E_{\rm in}$, $H\in\mathcal H_{\rm in}$ and $e_f=e_s=b=0$.
The \emph{canonical cycle} from it is the solution of the normalized
system~\eqref{eq:normalized} with $b\equiv0$ described in
\cref{lem:canonical}, with the canonical filter and stall detector. By
\cref{lem:canonical,lem:filter,lem:stall}, it returns to the section after
time $(4E+4-\eta)/\varepsilon$ with $x$ replaced by $f(x)\in\Core$, the same
$E$ and $H$, offset $0$ and no deviation; along it the error signal and all
normalized saturation corrections and cleanup terms vanish, and $r$ grows
at rate $\frac14$.

\begin{lemma}[Filter and stall detector near their periodic orbits]\label{lem:slow}
For $E\in\mathcal E_{\rm can}$ let $T_E=4E+4$ be the period, in
computational time, of the clock orbit of energy $E$.
\begin{enumerate}[(a)]
\item There is $q_m<1$ such that the following
 holds for every $E\in\mathcal E$ and $|\eta|\le\eta_{\max}$. Run the
 filter and the stall detector along the canonical clock orbit of energy
 $E$, from the strip point with offset $\eta$ until the return to the
 section, that is, until the increasing passage through $p_*$ that follows
 the next decreasing passage, which takes computational time $T_E-\eta$.
 Start from a value $m$ with $\|m-M_*(E,\eta)\|\le\frac14$. Then the
 deviation from the periodic solution never increases, and at the end it is
 at most $q_m\|m-M_*(E,\eta)\|$.
\item $M_*$ is Lipschitz on $\mathcal E\times[-\eta_{\max},\eta_{\max}]$.
\end{enumerate}
\end{lemma}

\begin{proof}
We work in computational time. Within distance $\frac14$ of the periodic
solutions, the normalized saturation corrections of the filter and the stall detector vanish,
by \cref{lem:filter}(b) and the bounds of \cref{lem:stall}(b).

(a) The difference of two filter solutions decays at rate $k_f$, so over
the time $T_E-\eta\ge1$ it shrinks by at least the factor $e^{-k_f}$. For
the stall detector, write $\ell_w(t)=k_w(p(t)-p_w)$, so that
$w'=1-\sigma(w+\ell_w)$, and let $w_P$ be the periodic solution. The
difference $d=w-w_P$ satisfies $d'=-\alpha_w(t)d$ with
$\alpha_w\in[0,1]$, so $|d|$ never increases. Integrating $w_P'$ over a
period gives $\int_0^{T_E}\sigma(w_P+\ell_w)\,\dd t=T_E$, and by the
invariant interval in the proof of \cref{lem:stall},
$w_P+\ell_w\le1+\ell_+-\ell_-\le A_*:=1+2k_wK_{\rm clk}$. Hence the set
$\mathcal Z$ of times in a period at which $w_P+\ell_w\ge\frac12$ has
measure at least $T_E/(2A_*)\ge1/(2A_*)$. On $\mathcal Z$, if $|d|\le\frac14$, both hinges are
active and $\alpha_w=1$. Where $p\le p_w-1$ we have $\ell_w\le-k_w$ and,
by \cref{lem:stall}(b), $w_P+\ell_w\le1-2k_w+3T_*<0$; so $\mathcal Z$ lies in the
part of the orbit with $p>p_w-1$, which the run covers entirely, because it
starts at $p\approx p_*<p_w-1$ and ends there one period later. So $|d|$
shrinks by at least the factor $e^{-1/(2A_*)}$. This proves (a) with
$q_m=\max\{e^{-k_f},e^{-1/(2A_*)}\}$.

(b) For $E\in\mathcal E$ let $\mathcal R_E$ be the map that takes the value
of the filter and the stall detector at the section to their value one
period later. The clock orbit starts at $(p_*,E+1-p_*)$ and has period
$T_E$, so $\mathcal R_E(m)$ is jointly continuous in $(E,m)$ and Lipschitz
in $E$, with a constant $C_E$ that is uniform for $m$ in bounded sets. The
periodic value $M_*(E,0)$ is the unique fixed point of $\mathcal R_E$
(\cref{lem:filter}(b), \cref{lem:stall}(b)), and it lies in a bounded set
independent of $E$. First, $E\mapsto M_*(E,0)$ is continuous: if $E_k\to
E$, every limit point of $M_*(E_k,0)$ is a fixed point of $\mathcal R_E$,
hence equals $M_*(E,0)$. By uniform continuity on the compact set
$\mathcal E$, there is $\Delta_E>0$ such that
$\|M_*(E',0)-M_*(E,0)\|\le\frac14$ whenever $|E-E'|\le\Delta_E$. For such
$E,E'$, part~(a) with $\eta=0$ shows that $\mathcal R_E$ contracts by the
factor $q_m$ towards $M_*(E,0)$ on the $\frac14$-neighbourhood of
$M_*(E,0)$, so
\begin{align*}
 \|M_*(E,0)-M_*(E',0)\|&\le\|\mathcal R_E(M_*(E,0))-\mathcal R_E(M_*(E',0))\|\\
 &\qquad+\|\mathcal R_E(M_*(E',0))-\mathcal R_{E'}(M_*(E',0))\|\\
 &\le q_m\|M_*(E,0)-M_*(E',0)\|+C_E|E-E'|,
\end{align*}
and $\|M_*(E,0)-M_*(E',0)\|\le C_E|E-E'|/(1-q_m)$. Chaining steps of length
at most $\Delta_E$ extends this bound to all $E,E'\in\mathcal E$. Finally
$M_*(E,\eta)$ is the value at time $\eta$ (backwards in time if $\eta<0$)
of the solution through $M_*(E,0)$ at the section, which is Lipschitz in
$(E,\eta)$ because the equations have bounded right-hand sides and are
Lipschitz in the state.
\end{proof}

\subsection{Return times for jump paths}
\label{sec:returns}

A jump path may cross a section more than once during a clock turn,
and need not land on the section itself. To count complete turns, we
first require a visit to the descending part of the orbit, then count the
next upward crossing. Fix $c_{\rm down}=\frac14$ and
$c_{\rm ori}=\frac12$. For a path $W(t)$, $t\ge t_0$, its
\emph{descending passage time} is the first time $t\ge t_0$ with
$\bar p\le p_*-c_{\rm down}$ and $\bar q\le-c_{\rm ori}$. Its
\emph{return time} is the first later time with $\bar p\ge p_*$ and
$\bar q\ge c_{\rm ori}$; either is $+\infty$ if no such time exists.
For the projected Hawkes process the normalized state is constant between
events and right-continuous. These times are therefore event times, $t_0$
or $+\infty$, and are stopping times whenever $t_0$ is.

A path starting in the section strip has $\bar q>1$ and must first make
the required descending passage. For the canonical clock this passage is
the downward crossing of $p_*-c_{\rm down}$; the return is its next upward
crossing of $p_*$. At both crossings $|\bar q|>1$ and
$|\bar p'|=\varepsilon$.

We use \emph{admissible} for the entrance states on which the one-cycle
estimates will hold. A normalized state in the strip is admissible if $x\in\Core_f$,
$E\in\mathcal E_{\rm in}$, $H\in\mathcal H_{\rm in}$ and $e_f+e_s+b\le e_{\rm adm}$,
where $e_{\rm adm}\in(0,\frac14]$ is chosen in the next lemma and reduced in
\cref{lem:det-cycle}. Put $T_{\rm can}=(4\max\mathcal E+4+\eta_{\max})/
\varepsilon$, an upper bound for the return times $(4E+4-\eta)/\varepsilon$
of canonical cycles, and $T_{\rm hor}=T_{\rm can}+2$.

\begin{lemma}[Robust returns]\label{lem:returns}
There are $e_{\rm adm}\in(0,\frac14]$, $e_{\rm ret}>0$ and $C_*<\infty$ with
the following properties. Let $\varpi$ be an admissible state, let
$W^\circ(t)=\psi_t(\varpi)$, with scale coordinate $r^\circ(t)$, and let
$T^\circ$ be its return time.
\begin{enumerate}[(a)]
\item $T^\circ\in[1/\varepsilon,\,T_{\rm hor}-1]$, and $W^\circ$ stays in
 the active region with $b<\frac18$ and $0<H<2$ on $[0,T_{\rm hor}]$.
\item Let $W(t)$, $0\le t\le T_{\rm hor}$, be a right-continuous path with
 $W(0)=R\varpi$, $R\ge1$, with $r(t)\ge e^{-(t-s)}r(s)$ for $s\le t$, and
 with $e=\sup_{t\le T_{\rm hor}}\|W(t)/R-W^\circ(t)\|\le e_{\rm ret}$. Then
 its return time $\tau$ exists, $\tau\ge1/(2\varepsilon)$, and
 \[
  |\tau-T^\circ|\le C_*e,\qquad
  \Bigl\|\frac{W(\tau)}{r(\tau)}-\frac{W^\circ(T^\circ)}{r^\circ(T^\circ)}\Bigr\|\le C_*e,\qquad
  \Bigl|\log\frac{r(\tau)}R-\log r^\circ(T^\circ)\Bigr|\le C_*e.
 \]
\item If moreover $W$ is a path of the projected Hawkes process, then the
 offset at the return satisfies $0\le\bar p(\tau)-p_*\le C_*/R$.
\end{enumerate}
\end{lemma}

\begin{proof}
(a) The canonical section states form a compact set. For each of them the
canonical clock crosses both thresholds transversally as just described, with
return time $(4E+4-\eta)/\varepsilon\in[1/\varepsilon,T_{\rm can}]$. In the
normalized system the clock is affected by the rest of the state only
through the term $b\,\bar y$, and $b(t)\le b(0)\le e_{\rm adm}$ as long as the
state is in the active region and $H<2$, because then
$b'=-(\frac54-b)b\le0$. By continuous dependence on initial conditions over
the bounded interval $[0,T_{\rm hor}]$ and compactness, for $e_{\rm adm}$
small the trajectory $W^\circ$ stays uniformly close to the canonical cycle
from the same $(x,E,\eta,H)$, continued up to time $T_{\rm hor}$. In
particular $H$ stays in $(0,2)$, $b<\frac18$, the descending and return
crossings remain transversal with $|\bar p'|\ge\varepsilon/2$ and
$|\bar q|>1$, and the return time is within $1$ of the canonical one.

(b) Write $\varpi(t)=W(t)/r(t)$ and $\varpi^\circ(t)=W^\circ(t)/r^\circ(t)$.
On $[0,T_{\rm hor}]$ we have $r(t)/R\ge e^{-T_{\rm hor}}$ and $r^\circ(t)\ge
e^{-T_{\rm hor}}$, and $W^\circ$ is bounded, so
$\|\varpi(t)-\varpi^\circ(t)\|\le C_0e$ with $C_0$ independent of $R$. By
(a) and compactness there are $c\in(0,\frac18)$ and $\Delta_c\in(0,1]$ with the
following properties, where $t_a$ is the descending passage time of $W^\circ$:
$\bar p^\circ\ge p_*-c_{\rm down}+c$ on $[0,t_a-\Delta_c]$; at time $t_a+\Delta_c$,
$\bar p^\circ\le p_*-c_{\rm down}-c$ and $\bar q^\circ\le-1$; on
$[t_a-\Delta_c,T^\circ]$, $\bar p^\circ(t)\le p_*-\min\{c,\varepsilon(T^\circ-t)/2\}$;
on $[T^\circ,T^\circ+\Delta_c]$, $\bar p^\circ(t)\ge p_*+\varepsilon(t-T^\circ)/2$;
and $\bar q^\circ\ge1$ on $[T^\circ-\Delta_c,T^\circ+\Delta_c]$. Choose $e_{\rm ret}$ with $2C_0e_{\rm ret}<c$ and
$4C_0e_{\rm ret}<\min\{\varepsilon\Delta_c,\frac12\}$. Then the descending passage time of $W$ lies in
$[t_a-\Delta_c,t_a+\Delta_c]$. From its descending passage time until
$T^\circ-4C_0e/\varepsilon$ we have $\bar p^\circ\le p_*-2C_0e$, hence
$\bar p<p_*$, so it does not return. At time $T^\circ+4C_0e/\varepsilon$ we
have $\bar p\ge p_*+C_0e$ and $\bar q\ge1-C_0e\ge c_{\rm ori}$, so it has
returned. Hence $|\tau-T^\circ|\le4C_0e/\varepsilon$, and in particular
$\tau\ge1/\varepsilon-1/(2\varepsilon)$. The other two estimates follow
from the bound on the normalized paths, the bounded derivative of
$\varpi^\circ$ and of $\log r^\circ$, and the Lipschitz continuity of the
logarithm on $[e^{-T_{\rm hor}},\infty)$.

(c) For the projected Hawkes process the normalized state is constant
between events, so $\tau$ is an event time, and the descending passage time is an
earlier event time. For times $t<\tau$ close to $\tau$ we have $t\ge
T^\circ-\Delta_c$, because $\tau\ge T^\circ-4C_0e/\varepsilon>T^\circ-\Delta_c$,
so by (b) the normalized state just before $\tau$ has $\bar q\ge1-C_0e\ge
c_{\rm ori}$. This state is the one taken at the previous event, which
comes after the descending passage time (at the descending passage time $\bar q\le-c_{\rm ori}$).
Hence it has $\bar p<p_*$, since otherwise the return would have occurred
at that previous event. The jump of the normalized state at $\tau$ is at
most $C/r(\tau-)\le Ce^{T_{\rm hor}}/R$.
\end{proof}

\subsection{One cycle of the fluid equation}
\label{sec:det-cycle}

\begin{lemma}[Deterministic cycle]\label{lem:det-cycle}
After reducing $e_{\rm adm}$ if necessary, there are constants $C_1,\dots,C_5$
such that, for every admissible state $\varpi$, the return state
$W^\circ(T^\circ)/r^\circ(T^\circ)$ lies in the strip with $E^+\in\mathcal E$
and $H^+\in\mathcal H$, and its section coordinates, marked with a
superscript $+$, satisfy
\begin{gather}
 e_f^+\le q_ae_f+C_1b,\qquad b^+\le q_bb,\qquad e_s^+\le q_me_s+C_2b,
 \label{eq:det-cycle-1}\\
 \|x^+-f(x)\|+|E^+-E|\le C_3(e_f+b),\quad |H^+-H|\le C_4(e_f+e_s+b),\quad \eta^+=0,
 \label{eq:det-cycle-2}
\end{gather}
where $q_a=e^{L_{\rm fast}(T_*+1)-\kappa}$, $q_b=e^{-9/(8\varepsilon)}$ and
$q_m<1$ is the constant of \cref{lem:slow}. Moreover
$\log r^\circ(T^\circ)\ge1/(8\varepsilon)$, and for $0\le t\le T^\circ$ the
normalized state $W^\circ(t)/r^\circ(t)$ is within $C_5(e_f+e_s+b)$ of the
canonical cycle from the same $(x,E,\eta,H)$.
\end{lemma}

The constants $C_1,\dots,C_5$ may be very large; they may depend on
$\varepsilon$ and $\kappa$, because a cycle lasts a time of order
$1/\varepsilon$. Only the contraction factors $q_a$, $q_b$ and $q_m$ matter
below.

\begin{proof}
\emph{Closeness.} The canonical cycles from canonical section states, each
continued up to time $T_{\rm hor}$, form a compact family. Along this
family each core coordinate stays at distance at least $\frac12$ from its
saturation level, the registers and temporaries stay in the data box with
a positive margin, $H\in\mathcal H_{\rm in}$, and $b=0$. (After the return
the continuation lasts at most $4(\max\mathcal E-\min\mathcal E)+2\eta_{\max}
+2\varepsilon<5$ units of computational time, during which no shear window is entered and
the register is $f(x)\in\Core$.) The normalized vector field, including
the normalized saturation corrections and cleanup terms, is Lipschitz on a bounded neighbourhood of
this family, so by Gronwall's inequality a
trajectory that starts at deviation $e_f+e_s+b$ from a canonical section
state stays within $C_5(e_f+e_s+b)$ of its canonical cycle up to time
$T_{\rm hor}$. For $e_{\rm adm}$ small, all the margins just listed are
preserved, so the normalized saturation corrections remain zero, the registers stay in the
data box, $b<\frac18$ and $H<2$. The cleanup terms may be active along the
perturbed trajectory, but each has the form $-\kappa R(a,\cdot)$ with $R$
nondecreasing in the coordinate $a$ and zero at $a=0$. The error signal is
at most
$C(e_f+e_s+b)$, because it is Lipschitz and vanishes along canonical
cycles. Reducing $e_{\rm adm}$ further, the bounds below give $E^+\in\mathcal E$
and $H^+\in\mathcal H$ (we arrange $C_3e_{\rm adm}$ and $C_4e_{\rm adm}$ to be at
most half the distances from $\mathcal E_{\rm in}$ to the complement of
$\mathcal E$ and from $\mathcal H_{\rm in}$ to the complement of
$\mathcal H$).

\emph{The case $b=0$.} Then $b\equiv0$, the clock is exactly the canonical
clock, and the return time is $(4E+4-\eta)/\varepsilon$; hence $E^+=E$
and $\eta^+=0$. The machine register and the fast coordinates do not depend
on the slow coordinates or on $H$, and their equations are the same as in
the canonical cycle. We compare them with the canonical cycle from the same
$x$ by the argument in the proof of \cref{prop:entire}, now with the local
clocks also perturbed, which is why $L_{\rm fast}$ replaces $L_{\rm ar}$.
Measure time in computational units, and let the cycle consist of $t_1$
units before the crossing of the cleanup interval on the increasing passage,
one unit in it, and $t_2$ units after it; then $t_1+1+t_2=4E+4-\eta\le
T_*+1$.
\begin{itemize}
\item Before the cleanup interval, the Euclidean norm of the deviation of
 the registers, temporaries and local clocks grows at most by the factor
 $e^{L_{\rm fast}t_1}$, since each saturation correction or cleanup term is minus a
 nondecreasing function of the coordinate on which it acts.
\item During the cleanup interval the canonical fast coordinates are zero.
 All local-clock forcing has ended there, so by item~4 of
 \cref{sec:parameters} the fast field vanishes at $a=0$ for every machine
 register in the data box. Since the reset function has slope at least
 one, $D^+\|a\|\le(L_{\rm fast}-\kappa)\|a\|$, and the fast deviation
 shrinks by the factor $e^{L_{\rm fast}-\kappa}$.
\item After the cleanup interval, the canonical fast coordinates (zero
 workspace and nonpositive shear clocks, followed by the rise of $u_0$ to
 $2$) make the fast field independent of the machine register in the data
 box, again by item~4. So the deviation of the machine register does not
 feed the fast deviation, which grows at most by the factor
 $e^{L_{\rm fast}t_2}$.
\end{itemize}
This gives $e_f^+\le q_ae_f$, and Lipschitz dependence gives
$\|x^+-f(x)\|\le Ce_f$. The slow coordinates are driven by the clock alone,
and $e_s\le e_{\rm adm}\le\frac14$, so \cref{lem:slow}(a) gives $e_s^+\le
q_me_s$. Finally $H'=\delta(\bar y,1)$ with $\delta\le C(e_f+e_s)$ along the
trajectory, and the cycle has bounded duration, so $|H^+-H|\le C(e_f+e_s)$.

\emph{The effect of $b$.} In the active region and for $H<2$,
$b'=-(\frac54-b)b\le-\frac98b$, so $b(t)\le e^{-9t/8}b(0)$ and, since
$T^\circ\ge1/\varepsilon$, $b^+\le q_bb$. Compare the trajectory from
$\varpi$ with the \emph{reference trajectory} from the same state with $b$
set to zero. Their equations differ by terms bounded by $Cb(t)\le Cb$ (the
term $b\bar y$ in the core and $bH$ in the accumulator), so by Gronwall's
inequality they stay within $Cb$ of each other on $[0,T_{\rm hor}]$. The
crossing argument in the proof of \cref{lem:returns}(b) then shows that
their return times differ by at most $Cb$, and so do their normalized
return states. Since the section coordinates are affine and $M_*$ is
Lipschitz (\cref{lem:slow}(b)), this adds the terms $C_ib$
in~\eqref{eq:det-cycle-1} and~\eqref{eq:det-cycle-2}; and $\eta^+=0$
because the deterministic path returns exactly at $\bar p=p_*$.

\emph{Growth.} Since $b<\frac18$ throughout, $(\log r^\circ)'=\frac14-b\ge
\frac18$, and $T^\circ\ge1/\varepsilon$.
\end{proof}

With the coefficients~\eqref{eq:kappa-eps},
\[
 q_a=e^{-\kappa_{\rm det}-4B-1}<\frac1{4B},\quad
 q_b=e^{-9/(8\varepsilon)}<\varepsilon<\frac1{4B},\quad
 \frac1{8\varepsilon}=16(B^2+2)B>\log(B^2+2).
\]
Put
\[
 q_f=\frac1{2B},\qquad \gamma=B^2+1,\qquad \Gamma=B^2+2,
\]
so that $Bq_f=\frac12$, $\gamma>B^2$, and the growth factor
$e^{1/(8\varepsilon)}$ per cycle exceeds $\Gamma>\gamma$. Since $q_a<q_f$
and $q_b<q_f$, we may choose a weight $\omega_b\ge\max\{1,C_1/(q_f-q_b)\}$
and combine the fast deviation and the controller ratio into $e_{fb}=e_f+\omega_bb$.
Then \eqref{eq:det-cycle-1} gives
\[
 e_{fb}^+\le q_ae_f+(C_1+\omega_bq_b)\,b\le q_fe_f+q_f\omega_bb=q_fe_{fb}.
\]
The fast deviation thus contracts by more than the factor $B$ by which the
precision of the encoding deteriorates per step; this is what the choice
of $\kappa$ achieves, while the choice of $\varepsilon$ makes the growth
per cycle exceed $B^2$.

\subsection{One cycle of the process}
\label{sec:cycle-process}

Let the process start at a state whose normalized projection is admissible,
at scale $r(0)\ge1$. Put $\tau_0=0$, and let $\tau_{n+1}$ be the return
time of the path $W(t)$, $t\ge\tau_n$, that is, the return time defined
above with $t_0=\tau_n$ (and $\tau_{n+1}=\infty$ if $\tau_n=\infty$ or
there is no return). These are stopping times. On $\{\tau_n<\infty\}$ write
$R_n=r(\tau_n)$, and, when the normalized state at $\tau_n$ is in the
strip, write $x_n,E_n,\eta_n,H_n,e_{f,n},e_{s,n},b_n$ and $e_{fb,n}$ for
its section coordinates. The \emph{noise of cycle $n$} is
\[
 \xi_n=e_n+\frac1{R_n},\qquad
 e_n=\sup_{0\le t\le T_{\rm hor}}\Bigl\|\frac{W(\tau_n+t)}{R_n}
 -\psi_t\Bigl(\frac{W(\tau_n)}{R_n}\Bigr)\Bigr\|,
\]
on $\{\tau_n<\infty\}$, and $\xi_n=\infty$ otherwise. Note that $e_n$ is a
supremum over a fixed horizon, which may extend beyond the next return.
The term $1/R_n$ makes a small noise force a large scale; this controls
the jump of the normalized state at the return (\cref{lem:returns}(c)).

\begin{lemma}[Stochastic cycle]\label{lem:sto-cycle}
There are constants $C<\infty$ and $e_{\rm cyc}\in(0,\min\{e_{\rm ret},1\}]$
such that the following holds. Suppose that $\tau_n<\infty$, that the
normalized state at $\tau_n$ is admissible, and that $\xi_n\le e_{\rm cyc}$.
Then $R_n\ge1$, the return $\tau_{n+1}$ exists and satisfies
$\tau_n+1/(2\varepsilon)\le\tau_{n+1}\le\tau_n+T_{\rm hor}$, the
normalized state at $\tau_{n+1}$ lies in the strip with $E_{n+1}\in\mathcal E$
and $H_{n+1}\in\mathcal H$, and
\begin{gather*}
 e_{fb,n+1}\le q_fe_{fb,n}+C\xi_n,\qquad
 e_{s,n+1}\le q_me_{s,n}+C(e_{fb,n}+\xi_n),\\
 \|x_{n+1}-f(x_n)\|+|E_{n+1}-E_n|\le C(e_{fb,n}+\xi_n),\quad
 |H_{n+1}-H_n|\le C(e_{fb,n}+e_{s,n}+\xi_n),\\
 0\le\eta_{n+1}\le C_*/R_n,\qquad
 \log\frac{R_{n+1}}{R_n}\ge\log\Gamma-C\xi_n.
\end{gather*}
\end{lemma}

\begin{proof}
Since $1/R_n\le\xi_n\le1$, we have $R_n\ge1$. Choose $e_{\rm cyc}$ so
small that $C_*e_{\rm cyc}\le\eta_{\max}$ and that the deterministic
bounds $E^+\in\mathcal E$, $H^+\in\mathcal H$ of \cref{lem:det-cycle},
which hold with half the available margin, persist under perturbations of
size $Ce_{\rm cyc}$. Apply \cref{lem:returns} to the path
$W(\tau_n+\cdot)$, the scale $R_n$ and $\varpi=W(\tau_n)/R_n$; its
hypothesis $e\le e_{\rm ret}$ holds because $e_n\le\xi_n\le e_{\rm cyc}$.
So the return exists, with $1/(2\varepsilon)\le\tau_{n+1}-\tau_n\le
T^\circ+C_*e_n\le T_{\rm hor}$, since $T^\circ\le T_{\rm hor}-1$ and
$C_*e_{\rm cyc}\le\eta_{\max}<1$. The normalized return state of the
process is within $C_*e_n$ of the deterministic one, and its offset lies
in $[0,C_*/R_n]\subset[0,C_*e_{\rm cyc}]\subset[0,\eta_{\max}]$. Its
normalized clock coordinate $\bar q$ is within $\eta_{\max}$ of that of
the deterministic return, which equals $E^++1-p_*>L-\frac52\ge30$. Hence
the return state lies in the strip, with $E_{n+1}\in\mathcal E$ and
$H_{n+1}\in\mathcal H$. The section coordinates
are affine and $M_*$ is Lipschitz, so each section coordinate of the
process at $\tau_{n+1}$ differs from that of the deterministic return by
at most $C\xi_n$. Combining with \cref{lem:det-cycle}, the bound
$e_{fb}^+\le q_fe_{fb}$ and $b\le e_{fb}$ gives the recursions; the growth
estimate uses $\log r^\circ(T^\circ)\ge1/(8\varepsilon)>\log\Gamma$.
\end{proof}

\Cref{lem:sto-cycle} controls the machine register only up to the error
$\|x_{n+1}-f(x_n)\|$, and the effect of this error on the encoding parameters is
amplified. Write $\theta_n=\chi_n(x_n)$. If $\theta_n\in\Theta_{\rm out}$,
then $x_n=x^{(n)}(\theta_n)\in\Core_f$ and $f(x_n)=x^{(n+1)}(\theta_n)$,
so by \cref{lem:precision}
\begin{equation}
 \begin{split}
 \|\theta_{n+1}-\theta_n\|
 &=\bigl\|\chi_{n+1}(x_{n+1})-\chi_{n+1}(f(x_n))\bigr\|\\
 &\le B^{\ell_0+n+1}\|x_{n+1}-f(x_n)\|\le C\,B^n(e_{fb,n}+\xi_n).
 \end{split}
 \label{eq:phase-drift}
\end{equation}
This is the only estimate in which the index $n$ appears, through the
factor $B^n$. Together, \cref{lem:sto-cycle} and~\eqref{eq:phase-drift}
are the one-cycle estimates of \cref{prop:survival}(i).

\subsection{Escape from the target set}
\label{sec:escape}

\begin{proposition}[Local escape]\label{prop:local-escape}
There are a set $\mathcal O$ of normalized projected states, open relative
to $\{b\ge0\}$, and a number $R_*<\infty$ such that, for every state $X$ of
the Hawkes process with $r>R_*$ and $\mathsf SX/r\in\mathcal O$,
\[
 \P_X\bigl(\|X(t)\|\to\infty\bigr)\ge\tfrac12 .
\]
\end{proposition}

\begin{proof}
We first verify the hypotheses of \cref{prop:survival} for the cycles of
\cref{sec:cycle-process}, and then choose the target set.

\emph{The setting.} Let $X$ be a state with $r\ge1$ whose normalized
projection $\mathsf SX/r$ is admissible, and let $\tau_n$ be the return
times of \cref{sec:cycle-process}. Put $\mathcal G_n=\mathcal F_{\tau_n}$,
let $D_n$ be the event that $\tau_n<\infty$ and the normalized state at
$\tau_n$ lies in the strip with $E_n\in\mathcal E$ (so that all its section
coordinates are defined), and on $D_n$ put
\[
 F_n=e_{fb,n},\qquad S_n=e_{s,n},\qquad V_n=(E_n,H_n),\qquad
 \theta_n=\chi_n(x_n),
\]
with $R_n=r(\tau_n)$ and the noise $\xi_n$ of cycle $n$. Take $\mathcal
T=\Theta_{\rm out}$, $\mathcal N=\mathcal E_{\rm in}\times\mathcal
H_{\rm in}$, and the constants $q_f$, $q_m$, $\gamma$, $\Gamma$, $e_{\rm
adm}$ and $e_{\rm cyc}$ fixed above. If cycle $n$ starts in the admissible region of
\cref{prop:survival}, then the normalized state at $\tau_n$ is
admissible: $\theta_n\in\Theta_{\rm out}$ gives
$x_n=x^{(n)}(\theta_n)\in\Core_f$, and $e_{f,n}+e_{s,n}+b_n\le
F_n+S_n\le e_{\rm adm}$ because $\omega_b\ge1$.

\emph{Hypothesis~(i).} Let $C$ be the constant of \cref{lem:sto-cycle}. On
the event that cycle $n$ starts in the admissible region and $\xi_n\le e_{\rm cyc}$, that lemma
shows that $D_{n+1}$ occurs and gives the inequalities for $F$, $S$ and
$R$ with the constant $C$, and the one for $V$ with $2C$;
\eqref{eq:phase-drift} gives the one for $\theta$ with $B^{\ell_0+1}C$.

\emph{Hypothesis~(ii).} The admissible normalized states form a bounded
set; let $\mathcal K$ be its closure, and let $C_{\mathcal K}$ be the
constant of \cref{lem:proj-fluid} for $\mathcal K$ and $T=T_{\rm hor}$. On
the event that cycle $n$ starts in the admissible region we have $\tau_n<\infty$, $R_n\ge1$ and
$W(\tau_n)/R_n\in\mathcal K$, so that lemma, applied at the stopping time
$\tau_n$, gives $\E[e_n^2\mid\mathcal F_{\tau_n}]\le C_{\mathcal K}/R_n$.
Since $\xi_n^2\le2e_n^2+2R_n^{-2}\le2e_n^2+2R_n^{-1}$, hypothesis~(ii)
holds with the constant $2C_{\mathcal K}+2$. Hence \cref{prop:survival}
applies with
\[
 C_{\rm sv}=\max\bigl\{2C,\ B^{\ell_0+1}C,\ 2C_{\mathcal K}+2\bigr\}
\]
in place of $C$.

\emph{The target set.} Let $K$ be the constant of \cref{prop:survival} for
$B$, $q_f$, $q_m$ and $C_{\rm sv}$. Choose $s_*\in(0,e_{\rm cyc}]$ with
$2Ks_*\le e_{\rm adm}$ and $C_{\rm sv}s_*<\log(\Gamma/\gamma)$, and so
small that $2Ks_*$ is less than the distances from $\Theta_{\rm in}$ to
the complement of $\Theta_{\rm out}$, from $\mathcal E_0$ to the
complement of $\mathcal E_{\rm in}$, and from $[\frac7{16},\frac9{16}]$ to
the complement of $\mathcal H_{\rm in}$. Let $\mathcal O$ be the set of
normalized states in the strip with
\[
 \chi_0(x)\in{\rm int}\,\Theta_{\rm in},\quad E\in{\rm int}\,\mathcal E_0,\quad
 |\eta|<\tfrac12\eta_{\max},\quad H\in(\tfrac7{16},\tfrac9{16}),\quad
 e_{fb}+e_s<s_*,\quad b\ge0 .
\]
It is nonempty, and open relative to $\{b\ge0\}$ because all conditions
except the last are strict inequalities between continuous functions. Its
states are admissible. If $\mathsf SX/r\in\mathcal O$ and $r\ge1$, then
cycle $0$ starts in the admissible region, $F_0+S_0<s_*$, and $\mathcal N$ and $\mathcal T$
contain the closed balls of radius $2Ks_*$ about $V_0$ and $\theta_0$;
these are the assumptions of \cref{prop:survival} on cycle $0$, with
$s=s_*$ and $R_0=r$.

\emph{Conclusion.} Let $R_*=\max\{1,\,2C_{\rm sv}/(s_*^2(1-B/\sqrt\gamma)^2)\}$.
If $r>R_*$ and $\mathsf SX/r\in\mathcal O$, \cref{prop:survival} shows
that with probability at least $\frac12$ every cycle starts in the admissible region, $\xi_n\le
e_{\rm cyc}$ and $R_n\ge r\gamma^n$ for all $n$. On this event
\cref{lem:sto-cycle} applies to every cycle, so
$1/(2\varepsilon)\le\tau_{n+1}-\tau_n\le T_{\rm hor}$. Hence
$\tau_n\to\infty$, and $r(t)\ge e^{-T_{\rm hor}}R_n$ for $\tau_n\le
t\le\tau_{n+1}$, because $r$ decays at rate at most one. Since
$R_n\to\infty$, we get $\|X(t)\|\ge r(t)\to\infty$. All events used here
are defined through the projected process, whose law depends only on
$\mathsf SX$, so the bound holds for every $X$ with $r>R_*$ and $\mathsf
SX/r\in\mathcal O$, whatever its other coordinates.
\end{proof}

We call $\mathcal U=\{X\in\R_+^d:\ r>R_*,\ \mathsf SX/r\in\mathcal O\}$ the
\emph{target set}. \Cref{tab:constants} summarizes the order in which the
constants of this section were chosen.

\begin{table}[t]
\caption{Order in which the constants of \cref{sec:unstable} are chosen.
Each depends only on those in earlier rows. Reducing $e_{\rm adm}$ in
row~5 keeps the conclusions of \cref{lem:returns} valid.}
\label{tab:constants}
\centering\small
\begin{tabularx}{\textwidth}{@{}rXl@{}}
\toprule
 & Constants & Chosen in\\
\midrule
1 & the matrix $A=A_\Tm$, with $B$, $\kappa$ and $\varepsilon$; from $\Tm$ alone & \cref{sec:parameters}\\
2 & the run and $\ell_0$; the boxes $\Theta\supset\Theta_{\rm out}\supset\Theta_{\rm in}$ & \cref{sec:cycle-coordinates}\\
3 & $\mathcal E\supset\mathcal E_{\rm in}\supset\mathcal E_0$, $\mathcal H\supset\mathcal H_{\rm in}$ and $\eta_{\max}$; then $q_m$ & \cref{sec:cycle-coordinates}, \cref{lem:slow}\\
4 & $T_{\rm can}$ and $T_{\rm hor}$; then $e_{\rm adm}$, $e_{\rm ret}$ and $C_*$ & \cref{sec:returns}\\
5 & $C_1,\dots,C_5$ and the final value of $e_{\rm adm}$ & \cref{lem:det-cycle}\\
6 & $q_f$, $\gamma$, $\Gamma$ and the weight $\omega_b$ & \cref{sec:det-cycle}\\
7 & $C$ and $e_{\rm cyc}$ & \cref{lem:sto-cycle}\\
8 & $\mathcal K$, $C_{\mathcal K}$ and $C_{\rm sv}$; then $K$, $s_*$, $\mathcal O$ and $R_*$ & \cref{sec:escape}\\
\bottomrule
\end{tabularx}
\end{table}

\subsection{Reaching the target set}
\label{sec:reaching}

\begin{lemma}[Accessibility]\label{lem:accessibility}
For every $X_0\in\R_+^d$ there is $t_0>0$ with
$\P_{X_0}\bigl(X(t_0)\in\mathcal U\bigr)>0$.
\end{lemma}

\begin{proof}
Fix a point $\varpi_*=(\bar y_*,H_*,1,0)\in\mathcal O$ and $\rho_*>0$ such
that every normalized projected state within $\rho_*$ of $\varpi_*$ with
$b\ge0$ lies in $\mathcal O$, and write $\hat y_*=(\bar y_*,H_*)$. The
rates of the event types of $X=(r,g,\nu,o^+,o^-)$ are
$\lambda_r=\sigma(1+\frac54r-g)$, a rate for $g$, rates for the coordinates
of $\nu$, and $\lambda_{o^\pm_i}=1$, because the rows of $A$ for the offsets
vanish. We prescribe events in two stages.
\begin{enumerate}[1.]
\item No events during $(0,s]$. This has probability
 $\exp(-\int_0^s\Lambda(e^{-u}X_0)\,\dd u)>0$, where $\Lambda$ is the total
 rate, and at time $s$ the state is $e^{-s}X_0$. Choose $s$ so large that
 $\|e^{-s}X_0\|_1<\rho_1=\frac14$.
\item During $(s,s+\Delta t]$, exactly the following events occur: $n_r$
 events of type $r$, and, for each coordinate $i$ of $\hat y$, $n_i^+$
 events of type $o_i^+$ and $n_i^-$ events of type $o_i^-$, where
 $n_i^+-n_i^-$ is the integer nearest to $n_r\hat y_{*,i}$ and one of
 $n_i^\pm$ is zero. Each of these $M$ events is required to occur in its
 own prescribed subinterval $I_k$ of $(s,s+\Delta t]$, the subintervals
 being disjoint, and no other event occurs in $(s,s+\Delta t]$.
\end{enumerate}
Along this scenario the state stays in a bounded set (finitely many unit
jumps on a bounded time interval), so the total rate is bounded by some
$\Lambda_{\max}$; and the prescribed rates are bounded below: $\lambda_{o^\pm}=1$,
and $\lambda_r\ge1-g\ge\frac34$ because $g\le\rho_1$ decays and does not
jump. By the sequential construction of the process in \cref{app:poisson},
the event times and types after time $s$ have an explicit joint density,
and the probability of the scenario is at least
\[
 \exp\Bigl(-\int_0^s\Lambda(e^{-u}X_0)\,\dd u\Bigr)\,e^{-\Lambda_{\max}\Delta t}
 \prod_{k=1}^M\tfrac34|I_k|>0 .
\]
No event is required to occur at a prescribed instant, which would have
probability zero.

At time $t_0=s+\Delta t$, every event contributes between $e^{-\Delta t}$
and $1$ to its coordinate, so $|r-n_r|\le\rho_1+n_r\Delta t$,
$\|\hat y-n_r\hat y_*\|\le C(1+\rho_1+n_r\Delta t(1+\|\hat y_*\|))$ (the
coordinates $\nu$ and the initial offsets contribute at most $C\rho_1$
through $\mathsf G$), and $g\le\rho_1$. Choose first $\Delta t$ so small and
then $n_r$ so large that $r>R_*$ and the normalized state, which has
$b\ge0$, is within $\rho_*$ of $\varpi_*$.
\end{proof}

\subsection{Proof of \texorpdfstring{\cref{thm:unstable}}{Non-halting excludes invariant probabilities}}
\label{sec:proof-unstable}

\begin{lemma}[Escape excludes invariant probabilities]\label{lem:tail}
Let $A\in\Q^{d\times d}$, and suppose that
$\varrho(X_0)=\P_{X_0}(\|X(t)\|\to\infty)$ is positive for every
$X_0\in\R_+^d$. Then the Hawkes process with matrix $A$ has no invariant
probability.
\end{lemma}

\begin{proof}
On the event of probability one on which~\eqref{eq:mild} holds for all
$t$, we have $X(t)\ge e^{-(t-s)}X(s)$ coordinatewise for $s\le t$, so
$\|X(t)\|\ge e^{-1}\|X(n)\|$ for $n\le t\le n+1$. Hence the escape event
$\{\|X(t)\|\to\infty\}$ coincides, up to a null set, with the event that
$\|X(n)\|\to\infty$ along the integers. In particular it is measurable for
the completed $\sigma$-field and its probability is determined by the law
of the process; by \cref{app:poisson}, $\varrho$ is a measurable function of
$X_0$. Suppose that $\pi$ is invariant, and start the process from an
initial state with law $\pi$, independent of the noise
(\cref{app:poisson}). Its law at time $t$ is $\pi P_t^A=\pi$, and
$\P_\pi(\|X(t)\|\to\infty)=\int\varrho\,\dd\pi>0$. On the other hand, for every
$a>0$, Fatou's lemma and invariance give
\begin{align*}
 \P_\pi\bigl(\|X(n)\|\to\infty\bigr)&\le\P_\pi\Bigl(\liminf_{n\to\infty}
 \{\|X(n)\|>a\}\Bigr)\\
 &\le\liminf_{n\to\infty}\P_\pi\bigl(\|X(n)\|>a\bigr)
 =\pi\bigl(\{\|x\|>a\}\bigr),
\end{align*}
which tends to zero as $a\to\infty$. This is a contradiction.
\end{proof}

Only the facts that $\pi$ is a probability measure on the orthant and that
it is invariant at integer times are used: no moment condition, and no
uniform lower bound on $\varrho$.

\begin{proof}[Proof of \cref{thm:unstable}]
Let $X_0\in\R_+^d$, and let $t_0$ be as in \cref{lem:accessibility}. The
escape event is unchanged by a shift of time, so by the Markov property at
time $t_0$ and \cref{prop:local-escape},
\[
 \varrho(X_0)=\E_{X_0}\bigl[\varrho(X(t_0))\bigr]\ge\E_{X_0}\bigl[\one\{X(t_0)\in\mathcal U\}\,
 \varrho(X(t_0))\bigr]\ge\tfrac12\,\P_{X_0}\bigl(X(t_0)\in\mathcal U\bigr)>0.
\]
\Cref{lem:tail} completes the proof.
\end{proof}

\section{Global attractivity of the fluid equation is \texorpdfstring{$\Sigma^0_1$}{Sigma-0-1}-complete}
\label{sec:certificates}

In this section we prove \cref{thm:fluid}. Recall that a set of finite
objects is \emph{semidecidable} (recursively enumerable, or in
$\Sigma^0_1$) if some procedure halts exactly on its members, and that it
is \emph{$\Sigma^0_1$-complete} if moreover every semidecidable set
reduces to it by a computable many-one reduction \citep{Rogers1967}. The
superscript refers to the arithmetical hierarchy, not to running time.

The undecidability part already follows from the machine construction.
The remaining question is whether attractive matrices can nevertheless
be recognized by a procedure that is allowed to run forever on other
inputs. Positive homogeneity makes this possible: global attractivity
implies a uniform contraction on the unit simplex at some finite time.
We search for a certificate of that contraction using a finite rational
grid and Euler approximations with explicit error bounds. Each candidate
can be checked in finitely many steps, and every attractive matrix has
an accepted candidate.

\begin{proof}[Proof of \cref{thm:fluid}]
\emph{Hardness.} By \cref{prop:machines,thm:flows}, the primitive recursive
map $c\mapsto A_c=A_{\Tm_c}$ sends programs that halt on input $0$ to
globally attractive matrices, and programs that do not halt to matrices
whose fluid equation has a solution that grows exponentially. It is
therefore a many-one reduction of the halting set to the set of globally
attractive matrices. Since every semidecidable set reduces to the halting
set, the set of globally attractive matrices is $\Sigma^0_1$-hard.

\emph{Semidecidability.} We describe a procedure that halts exactly on the
globally attractive inputs. In this proof we use the norm
$\|\cdot\|_1$ and the induced matrix norm; this does not affect global
attractivity. Let $A\in\Q^{d\times d}$, $F(x)=-x+\sigma(Ax)$, and put
\[
 L=1+\|A\|_1,\qquad \Delta=\{x\in\R_+^d:\|x\|_1=1\},\qquad
 C_N=3^{\lceil LN\rceil},\qquad S_N=\sup_{x\in\Delta}\|\varphi_N(x)\|_1
\]
for integers $N\ge1$. The field $F$ is $L$-Lipschitz and $F(0)=0$, so by
Gronwall's inequality, for $0\le t\le N$,
\[
 \|\varphi_t(x)-\varphi_t(y)\|_1\le C_N\|x-y\|_1,\qquad
 \|\varphi_t(x)\|_1\le C_N\|x\|_1,
\]
because $e^{LN}\le C_N$.

\emph{A contraction at a common time certifies attractivity.} If $S_N<\frac14$
for some $N$, then by homogeneity $\|\varphi_N(x)\|_1\le\frac14\|x\|_1$ for
all $x\ge0$, and by the semigroup property $\|\varphi_{kN+s}(x)\|_1\le
C_N4^{-k}\|x\|_1$ for $k\ge0$ and $0\le s<N$; so $A$ is globally
attractive. Conversely, if $A$ is globally attractive, \cref{lem:exp-decay}
gives $S_N<\frac18$ for all large $N$.

\emph{A finite rational test.} For integers $q\ge1$ let
\[
 G_q=\Bigl\{\frac kq:\ k\in\Z_{\ge0}^d,\ \sum_ik_i=q\Bigr\}\subset\Delta .
\]
Every point of $\Delta$ is within $\ell^1$-distance $\delta_q=2d/q$ of
$G_q$: round down the first $d-1$ coordinates to multiples of $1/q$ and put
the remaining mass in the last one. For integers $m\ge N$ and $z\in G_q$
compute the Euler iterates
\[
 h=\frac Nm,\qquad y_0(z)=z,\qquad y_{j+1}(z)=y_j(z)+hF(y_j(z))\quad(0\le j<m).
\]
They are rational, and they stay in the orthant because $h\le1$ and
$y+hF(y)=(1-h)y+h\sigma(Ay)$. We claim that
\begin{equation}
 \|y_m(z)-\varphi_N(z)\|_1\le E_{N,m}:=\frac{L^2C_N^2N^2}{2m}.
 \label{eq:euler}
\end{equation}
Put $x_j=\varphi_{jh}(z)$. Since $\|F(\varphi_t(z))\|_1\le LC_N$ for
$t\le N$, the local error satisfies
\[
 \bigl\|x_{j+1}-x_j-hF(x_j)\bigr\|_1\le\int_0^hL\,\|\varphi_{jh+s}(z)-x_j\|_1\,\dd s
 \le\tfrac12L^2C_Nh^2,
\]
so the errors $\eta_j=\|y_j(z)-x_j\|_1$ satisfy
$\eta_{j+1}\le(1+Lh)\eta_j+\frac12L^2C_Nh^2$ with $\eta_0=0$.
Summing and using $(1+Lh)^m\le e^{LN}\le C_N$ gives~\eqref{eq:euler}. Only
the Lipschitz property of $F$ is used, so the switching surfaces of the
ReLU cause no difficulty. Now define the rational number
\[
 U_{N,m,q}=\max_{z\in G_q}\|y_m(z)\|_1+E_{N,m}+C_N\delta_q .
\]
For $x\in\Delta$ choose $z\in G_q$ with $\|x-z\|_1\le\delta_q$; then
$\|\varphi_N(x)\|_1\le\|\varphi_N(z)\|_1+C_N\delta_q\le\|y_m(z)\|_1+E_{N,m}
+C_N\delta_q$. Hence $S_N\le U_{N,m,q}$, and the strict rational inequality
$U_{N,m,q}<\frac14$ certifies global attractivity. Conversely,
$U_{N,m,q}\le S_N+2E_{N,m}+C_N\delta_q$, so if $S_N<\frac18$ then
$U_{N,m,q}<\frac14$ for all sufficiently large $m$ and $q$.

\emph{The procedure.} Enumerate all triples $(N,m,q)$ with $N,q\ge1$ and
$m\ge N$, compute $U_{N,m,q}$ by exact rational arithmetic, and halt as
soon as $U_{N,m,q}<\frac14$. By the preceding paragraphs this halts if and
only if $A$ is globally attractive.
\end{proof}

Consequently, the complementary set of matrices that are \emph{not}
globally attractive is $\Pi^0_1$-complete, meaning that its complement is
$\Sigma^0_1$-complete. The semidecision procedure just constructed concerns
the fluid equation. For the Hawkes process, \cref{cor:main} proves
$\Sigma^0_1$-hardness of $\inv$, meaning that every semidecidable problem
reduces to it. Whether $\inv$ itself is semidecidable remains open here.

\section{Formal verification}
\label{sec:verification}

The principal results of this paper have been formalized in the Lean~4 proof
assistant \citep{deMouraUllrich2021}, using the mathlib library
\citep{mathlib2020}. The formal development was written by the AI system
Astra~6.0 Ultra, running in Codex, under the direction of the authors; the
Acknowledgments describe the use of AI systems in this work.
\Cref{app:formal} lists the formal counterparts of the
results; the supplementary file \texttt{FORMAL-CROSSWALK.md} gives source
locations, versions and the records of the checks described below.

\paragraph{What is formalized} The formal definitions are those of
\cref{sec:model}: the driving noise consists of independent Poisson random
measures with a compatible filtration; a solution satisfies the integral
equation~\eqref{eq:mild} at all times on a single event of probability
one, with predictable left limits and finitely many accepted atoms on
bounded intervals; and an invariant probability is a probability measure
on the orthant that is invariant at every real time, with no moment
condition. Inputs are rational matrices of arbitrary positive dimension,
coded by natural numbers, and computability is mathlib's notion based on
partial recursive functions \citep{Carneiro2019}. The formal version of
\cref{thm:main} states that the set of codes of matrices whose Hawkes
process has an invariant probability is not computable. It has no
hypotheses: the machine family, the matrix, both stochastic implications,
and the existence and uniqueness in law of the process are all proved
rather than assumed. The versions with first and second moments, the
primitive recursive reduction (\cref{thm:hard-family}) and the
$\Sigma^0_1$-completeness of global attractivity (\cref{thm:fluid}) are
formalized as well. The formal proofs use classical logic, as does this
paper; the maps $c\mapsto\Tm_c$ and $\Tm\mapsto A_\Tm$ and the certificate
test of \cref{sec:certificates} are explicit functions on codes whose
primitive recursiveness is proved, and the computed matrix is proved equal
to the matrix of the analytic construction.

\paragraph{Axioms and source compilation} The checked formal proofs have
transitive dependencies only on \texttt{propext},
\texttt{Classical.choice} and \texttt{Quot.sound}: propositional
extensionality, choice and soundness of quotients. These are the
foundational axioms allowed by the audit policy. No unfinished proof,
additional mathematical axiom, or native-evaluation trust axiom occurs
in the inspected dependencies. In particular, the construction and the
stochastic implications are theorems, not fields of an assumed
correctness interface. The project modules needed for the final results
were rebuilt from source using Lean~4.19.0 and pinned dependency versions.
The build retained the pinned compiled dependency caches; it did not
rebuild mathlib and the other dependencies from source.

\paragraph{Replay and independent checking} Seven selected modules were
replayed against their imported environments by Lean's kernel using
\texttt{lean4checker} \citep{lean4checker}. Separately, $37$ selected
declarations and their recursive type and proof dependencies were
exported and checked by \texttt{nanoda}, an independently implemented
Rust type checker \citep{nanoda}. This is software independence, not a
claim of independent human peer review or a formal proof of the checker.
The earlier whole-environment fresh Lean replay was not rerun in the
claim-focused audit. SHA-256 comparisons linked its project and
dependency artifacts to the new build; this records input identity,
not an additional execution of that replay. The supplementary crosswalk
gives the targets and limitations of each check. Coverage is not
identical across the checks.

\paragraph{Scope} The proofs in this paper are written for human readers
and do not follow the formal proofs line by line; \cref{app:formal}
identifies the formal statements that correspond to the main results and
to the principal intermediate results. Results quoted from the
literature, the comparison with linear Hawkes processes in
\cref{app:linear}, and the formulation of the strong Markov property at
general stopping times in \cref{app:poisson} are not part of the
formalization. Nor is the abstract form of \cref{prop:survival}: the
formal proof of escape applies the stopped error-sum argument directly to
the cycles of \cref{sec:unstable}. The explicit source family is verified;
its identification with a historical family and an unused lemma about
composition across all tape backgrounds are not. Neither is required by
the proof presented here.

Formal verification shows that the formal theorems follow
from the formal definitions; whether the definitions express what is
intended has to be checked by reading them, and they were written to
follow \cref{def:noise,def:solution,def:invariant,def:attractive} as
closely as possible. An audit, itself carried out with AI systems,
inspected this correspondence, and the first author has compared the
formal definitions and the formal statement of \cref{thm:main} with
\cref{sec:model}. The checks concern the identified source snapshot and
do not certify novelty or extend the conclusions to ergodicity or
convergence. The text of the paper was revised after the checks were
run; the formal source was not changed. The complete formal development will be made publicly available.

\section{Discussion}
\label{sec:discussion}

\Cref{thm:main} rules out a universal exact decision procedure for the
existence of an invariant probability in the specified class of Hawkes
processes. The input is an arbitrary finite dimension and a signed
rational interaction matrix; the other parameters are fixed. This is a
worst-case statement. It gives no running-time bound and says nothing
about typical fitted matrices, and a particular model may well have an
invariant probability that is easy to establish. Sufficient conditions such as
those of Br{\'e}maud and Massouli{\'e}~\cite{BremaudMassoulie1996},
Costa et al.~\cite{CostaGrahamMarsalleTran2020} and
Sulem, Rivoirard and Rousseau~\cite{SulemRivoirardRousseau2024}, and exact
criteria on restricted classes such as the linear case of
\cref{app:linear}, therefore remain the practical tools. What the theorem
adds is that the search for one criterion covering all signed matrices
cannot succeed: when a sufficient condition fails, the question stays open
for that model, and no finite list of algorithmically checkable conditions
can settle every case.
\Cref{cor:main} adds a limitation on incomplete procedures: no algorithm
can eventually certify the absence of an invariant probability in every case where
it is absent, while never giving a false certificate.

An invariant probability is a property of the model's evolution at all
times. Time-independent coefficients do not imply its existence, and a
nonexplosive process need not possess one. When an invariant probability
exists, initializing the process with it gives a stationary process; uniqueness,
ergodicity and convergence from other initial states are separate
questions.

Simulation, finite-horizon prediction and statistical estimation address
different questions. They can be informative for specific models, but a
finite trajectory does not supply a universal exact test for the existence
of an invariant probability. The practical consequence is that exact certification
requires restrictions on the model, and it matters which ones.

Our construction leaves the following questions unanswered.
\begin{itemize}
\item \emph{Fixed and low dimension.} The dimension $d_c$ of our matrices
 grows with the program $c$. Is the stationarity problem undecidable in
 some fixed dimension, and what is the smallest such dimension? For
 discrete-time piecewise-affine maps the corresponding questions (global
 convergence, global asymptotic stability, mortality) are undecidable in
 dimension two if the maps may be discontinuous
 \citep{BlondelEtAl2001Affine}, and in dimension three for continuous maps
 \citep{BlondelEtAl2001Saturated}; but our construction uses many
 coordinates for the clock, the controller and the error detectors. The
 fixed-dimension question and the planar case $d=2$ are the subject of
 work in progress.
\item \emph{The exact complexity.} We showed that $\inv$ is
 $\Sigma^0_1$-hard. Is it semidecidable? We have not found a complete
 procedure for certifying the existence of an invariant probability. In
 contrast, global attractivity of the homogeneous fluid equation is
 semidecidable, and hence $\Sigma^0_1$-complete (\cref{thm:fluid}).
\item \emph{Restricted classes.} Neural applications motivate models with
 inhibition, but our input class imposes no further structure: no sign
 constraint per neuron (Dale's law), no absolute refractory period and no
 upper bound on firing rates. We do not know whether the problem remains
 undecidable under such restrictions, or for other links and kernels.
\end{itemize}

\begin{appendix}
\section{The linear case}
\label{app:linear}

This appendix proves the comparison used in the introduction. For linear
Hawkes processes with nonnegative interactions, positive baseline rates,
unit jumps and unit exponential decay, an invariant probability exists
exactly when the interaction matrix has spectral radius below one. For
rational input this condition is decidable by exact arithmetic. When the
spectral radius is at least one, the necessity argument excludes every
invariant probability, including those without finite moments. Thus the
comparison addresses the same question as the main theorem.
This background comparison is not part of the formal development.

Let $A\in\R^{d\times d}$ have nonnegative entries and let
$b\in(0,\infty)^d$. Consider the Hawkes process with rates
\[
 \lambda_i(x)=b_i+(Ax)_i,
\]
unit jumps and unit decay, constructed by thinning as in
\cref{def:solution}. The rates are nonnegative, Lipschitz and of linear
growth, so \cref{prop:wellposed} and \cref{lem:fluid-approx} (including the
Feller property) hold with the same proofs.

\begin{proposition}\label{prop:linear}
The linear Hawkes process above has an invariant probability if and only if
$\rho(A)<1$. No moment condition is imposed on the invariant probability.
\end{proposition}

\begin{proof}
\emph{If $\rho(A)<1$.} A stationary linear Hawkes process exists by
Br{\'e}maud and Massouli{\'e}~\cite[Theorem~7]{BremaudMassoulie1996} (for one type of event this goes
back to Hawkes and Oakes~\cite{HawkesOakes1974}), and its memory process has the required
dynamics; we give a direct argument for the memory process. Since
$\rho(A^{\mathsf T})<1$, the vector $w=(I-A^{\mathsf T})^{-1}\one=
\sum_{k\ge0}(A^{\mathsf T})^k\one$ satisfies $w\ge\one$ and
$w-A^{\mathsf T}w=\one$. For $V(x)=w^{\mathsf T}x$ the generator gives
\[
 \mathcal LV(x)=-w^{\mathsf T}x+w^{\mathsf T}(b+Ax)=w^{\mathsf T}b-\one^{\mathsf T}x .
\]
Stopping at the $n$th event and letting $n\to\infty$, as in the proof of
\cref{lem:fluid-approx}, we obtain
$\E_xV(X(t))+\int_0^t\E_x\|X(s)\|_1\,\dd s\le V(x)+t\,w^{\mathsf T}b$, so
the occupation measures $\nu_t=t^{-1}\int_0^tP_s(x,\cdot)\,\dd s$ satisfy
$\int\|y\|_1\,\nu_t(\dd y)\le V(x)/t+w^{\mathsf T}b$. They are tight, and
the argument in the proof of \cref{prop:stable} produces an invariant
probability.

\emph{If $\rho:=\rho(A)\ge1$.} Suppose that $\pi$ is invariant. By the
Perron--Frobenius theorem for nonnegative matrices, without any
irreducibility assumption \citep[Theorem~8.3.1]{HornJohnson2013}, applied
to $A^{\mathsf T}$, there is $v\ge0$, $v\ne0$, with
$v^{\mathsf T}A=\rho v^{\mathsf T}$. Write
$Y=v^{\mathsf T}x$ and $m=\max_iv_i>0$, and for $s>0$ put
$f_s(x)=e^{-sY}$ and $\kappa_i(s)=1-e^{-sv_i}$. Then
\[
 \mathcal Lf_s(x)=e^{-sY}\bigl(sY-\kappa(s)^{\mathsf T}b-\kappa(s)^{\mathsf T}Ax\bigr).
\]
This function is bounded: $sYe^{-sY}\le e^{-1}$, and since $0\le\kappa(s)\le
sv$, the jump part is bounded by $e^{-sY}(sv^{\mathsf T}b+s\rho Y)\le
sv^{\mathsf T}b+\rho e^{-1}$. In particular the expected total size of the
jumps of $f_s(X)$ on $[0,t]$, which is
$\E\int_0^te^{-sY(u)}\kappa(s)^{\mathsf T}(b+AX(u))\,\dd u$, is finite, so
the compensated sum of these jumps is a martingale, and
$f_s(X(t))-f_s(X(0))-\int_0^t\mathcal Lf_s(X(u))\,\dd u$ is a martingale.
Taking expectations with $X(0)\sim\pi$ and using invariance gives
$\int\mathcal Lf_s\,\dd\pi=0$. From $1-e^{-z}\ge z-z^2/2$ we get
$\kappa(s)\ge s(1-sm/2)v$, and since $Ax\ge0$,
$\kappa(s)^{\mathsf T}Ax\ge s(1-sm/2)\rho Y$. Using $1-\rho\le0$,
\[
 0=\int\mathcal Lf_s\,\dd\pi\le\int e^{-sY}\Bigl(\frac{m\rho}2s^2Y-
 \kappa(s)^{\mathsf T}b\Bigr)\pi(\dd x),
\]
that is,
\[
 \frac{\kappa(s)^{\mathsf T}b}s\int e^{-sY}\,\dd\pi\le
 \frac{m\rho}2\int sYe^{-sY}\,\dd\pi .
\]
As $s\downarrow0$, the left-hand side tends to $v^{\mathsf T}b>0$, while the
right-hand side tends to zero by dominated convergence, because $Y$ is
finite $\pi$-almost everywhere and $0\le sYe^{-sY}\le e^{-1}$. This
contradiction covers the critical case $\rho=1$ as well.
\end{proof}

\begin{remark}[A sufficient condition with inhibition]\label{rem:positive-part}
The first half of the proof also applies to the ReLU model~\eqref{eq:model}
with an arbitrary real matrix $A$, provided $\rho(A^+)<1$, where $A^+$ is
the entrywise positive part. Indeed, put $w=(I-(A^+)^{\mathsf T})^{-1}\one\ge\one$.
Since $\sigma(1+(Ax)_i)\le1+(A^+x)_i$ for $x\ge0$, the function
$V(x)=w^{\mathsf T}x$ satisfies $\mathcal LV(x)\le w^{\mathsf T}\one-
\one^{\mathsf T}x$, and the argument above gives an invariant probability
with finite first moment. This is the exponential-kernel analogue of the
conditions of Costa et al.~\cite{CostaGrahamMarsalleTran2020} and
Sulem, Rivoirard and Rousseau~\cite{SulemRivoirardRousseau2024}.
\end{remark}

\paragraph{Exact decidability} For a rational matrix $A\ge0$, the condition
$\rho(A)<1$ holds if and only if the linear inequalities
\[
 w\ge\one,\qquad(I-A)w\ge\one
\]
have a solution $w\in\Q^d$. Indeed, if $\rho(A)<1$ then
$w=(I-A)^{-1}\one=\sum_kA^k\one$ is a solution; conversely, a solution
satisfies $Aw\le w-\one$, so $A$ is a strict contraction in the weighted
maximum norm $\max_i|x_i|/w_i$, and $\rho(A)<1$. Feasibility of rational
linear inequalities is decidable exactly, for example by Fourier--Motzkin
elimination or by linear programming in rational arithmetic
\citep{Schrijver1986}, so the boundary case $\rho(A)=1$ causes no numerical
difficulty.

\paragraph{General kernels} For nonnegative integrable kernels $h_{ij}$ and
positive baseline rates, the condition $\rho(K)<1$ on the matrix of
integrals $K_{ij}=\int_0^\infty h_{ij}(t)\,\dd t$ characterizes the existence
of a stationary linear Hawkes process with finite intensities. Sufficiency
is Br{\'e}maud and Massouli{\'e}~\cite[Theorem~7]{BremaudMassoulie1996}. For necessity, the mean
intensity vector $\bar\lambda$ of a stationary version satisfies
$\bar\lambda=b+K\bar\lambda$ \citep{Hawkes1971Biometrika,Hawkes1971JRSSB},
which is impossible with $\bar\lambda$ finite and $\rho(K)\ge1$: test the
equation against a nonnegative left Perron vector.
This argument does not exclude stationary versions with infinite mean
intensity; for the exponential kernels considered here,
\cref{prop:linear} excludes them as well.

\section{Construction and uniqueness of the process}
\label{app:poisson}

In this appendix we prove \cref{prop:wellposed}, and we show that every
solution has the same path law as the process built jump by jump. Fix
$d\ge1$, $A\in\Q^{d\times d}$ and $x\in\R_+^d$, and put
\[
 \lambda_i(y)=\sigma\bigl(1+(Ay)_i\bigr),\qquad
 \Lambda(y)=\sum_{i=1}^d\lambda_i(y),\qquad
 J_y(t)=\int_0^t\Lambda(e^{-u}y)\,\dd u .
\]
The initial state may be any point of the orthant; it need not be
rational. When we work at stopping times we may complete the filtration
and change paths on a null set; this affects neither compatibility nor
any of the laws involved.

\paragraph{The reference noise} Independent Poisson random measures
$\Pi_1,\dots,\Pi_d$ with intensity $\dd s\,\dd z$ on
$(0,\infty)\times[0,\infty)$ can be built by partitioning the quadrant into
countably many rectangles of finite area, placing a Poisson number of
independent uniform points in each, and taking independent copies for
$i=1,\dots,d$ \citep[Section~3.2]{LastPenrose2018}. Counts of disjoint
sets of finite area are then independent and Poisson distributed. The
point configurations form a standard Borel space, on which all rectangle
counts are measurable. Let $\mathcal R$ be the event that
\begin{enumerate}[(i)]
\item each $\Pi_i$ has finitely many atoms in every box $(0,m]\times[0,m]$,
 $m\in\N$;
\item no two atoms of the family have the same time coordinate;
\item for each $i$, $\Pi_i$ has atoms with $z<\frac12$ at arbitrarily late
 times.
\end{enumerate}
Property (i) holds almost surely because the boxes have finite area, (ii)
because the time coordinates of atoms are diffuse, and (iii) because the
counts in the strips $(n,n+1]\times[0,\frac12)$ are independent and each is
positive with the same positive probability. All three properties are
expressed through countably many boxes, so $\mathcal R$ is measurable, and
it has probability one. We restrict the noise to $\mathcal R$; this changes
neither the law of the noise nor the compatibility of its natural
filtration. We call the result the \emph{reference noise} and write $\nu$
for its law. Note that the boxes in (i) reach down to time zero.

On $\mathcal R$, from any state and after any time there is a next
accepted atom, and it comes strictly later: as the state decays, the
rates $\lambda_i$ tend to one, so by (iii) some later atom lies below its
rate curve, and by (i) the first such atom is attained.

\begin{lemma}[First event]\label{lem:first-event}
Let $y\in\R_+^d$, and let $S$ be the first time coordinate of an atom of
some $\Pi_i$ lying below the curve $s\mapsto\lambda_i(e^{-s}y)$, and $I$
the index of that measure. Then almost surely $0<S<\infty$, $I$ is unique,
and
\[
 \P(S>t)=e^{-J_y(t)},\qquad
 \P(S\in\dd s,\ I=i)=\lambda_i(e^{-s}y)\,e^{-J_y(s)}\,\dd s .
\]
Moreover $S$ and $I$ are measurable functions of $(y,\Pi)$.
\end{lemma}

\begin{proof}
The event $\{S>t\}$ is the event that the $d$ regions
$\{(s,z):0<s\le t,\ z<\lambda_i(e^{-s}y)\}$ contain no atoms; their areas
add up to $J_y(t)$, which gives the first formula. On $\mathcal R$ the time
$S$ is attained, positive and finite, as just explained. The first-arrival
times of the $d$ independent measures are independent and have densities,
so ties have probability zero, and the joint law follows by multiplying
the density of one coordinate by the survival functions of the others.
Counts in the regions above are measurable in $(y,\Pi)$; taking infima over
rational time endpoints shows that $S$ is measurable, and $I$ is the index
of the unique atom at time $S$.
\end{proof}

\begin{lemma}[Restart]\label{lem:restart}
Let $\tau$ be a stopping time of a compatible filtration, and on
$\{\tau<\infty\}$ let $(\theta_\tau\Pi)_i(E)=\Pi_i\{(s,z):s>\tau,\
(s-\tau,z)\in E\}$. Then for every $F\in\mathcal F_\tau$ and every
nonnegative measurable function $\phi$ of the noise,
\[
 \E\bigl[\phi(\theta_\tau\Pi)\one_{F\cap\{\tau<\infty\}}\bigr]
 =\E[\phi(\Pi)]\,\P\bigl(F\cap\{\tau<\infty\}\bigr).
\]
That is, on $\{\tau<\infty\}$ the shifted noise has the law of the original
noise and is independent of $\mathcal F_\tau$.
\end{lemma}

\begin{proof}
For deterministic $\tau$ this is translation invariance of the intensity
together with compatibility, and for finite $\tau$ with countably many
values it follows by decomposing according to the value of $\tau$. For a
finite stopping time $\tau$ use $\tau_n=2^{-n}\lceil2^n\tau\rceil\downarrow
\tau$. The counts of the shifted measures in bounded rectangles converge
almost surely as $n\to\infty$, by (i) and right continuity of the counting
functions. For $F\in\mathcal F_\tau\subseteq\mathcal F_{\tau_n}$ and a
bounded continuous function $\phi$ of finitely many such counts, bounded
convergence gives the identity, and rectangles with rational corners
generate the $\sigma$-field of the noise, so a monotone-class argument
gives it for every $\phi$. For a general stopping time apply this to
$\tau\wedge k$: the event $F\cap\{\tau\le k\}$ belongs to
$\mathcal F_{\tau\wedge k}$, and on it $\theta_{\tau\wedge k}\Pi=
\theta_\tau\Pi$; then let $k\to\infty$.
\end{proof}

\paragraph{Construction (part (a))} On the reference noise put $T_0=0$ and
$Y_0=x$. Given $(T_n,Y_n)$, let $T_{n+1}$ be the time of the first atom
after $T_n$ that is accepted by the decaying state $e^{-(s-T_n)}Y_n$, that
is, of the first atom $(s,z)$ of some $\Pi_i$ with $s>T_n$ and
$z<\lambda_i(e^{-(s-T_n)}Y_n)$; let $I_{n+1}$ be its index, and put
\[
 S_{n+1}=T_{n+1}-T_n,\qquad Y_{n+1}=e^{-S_{n+1}}Y_n+e_{I_{n+1}}.
\]
Every step is well defined on $\mathcal R$, and the sequence of event
times and types is jointly measurable in the initial state and the noise,
by \cref{lem:first-event}. Each $T_n$ is a stopping time, because whether
the next accepted atom has occurred by time $t$ depends only on
$(T_n,Y_n)$ and on the noise up to time $t$. By
\cref{lem:restart,lem:first-event}, conditionally on $\mathcal F_{T_n}$
the pair $(S_{n+1},I_{n+1})$ has the law of \cref{lem:first-event} with
$y=Y_n$.

The post-jump memory states $(Y_n)_{n\ge0}$ form a Markov chain.
Iterating the transition mechanism above from $Y_0=y$ gives a probability
kernel $\mathsf H_{A,y}$ on the complete \emph{marked histories}
$((S_n,I_n))_{n\ge1}$. The waiting-time and mark pairs alone need not be
Markov: their future law depends on the current memory $Y_n$.
By induction, every finite segment of the history of the construction has
the corresponding law under $\mathsf H_{A,x}$. Such segments determine a
measure on the countable product, so the complete history has law
$\mathsf H_{A,x}$. Probabilities of events depending on a finite part of
the history can be expressed as iterated integrals of the densities in
\cref{lem:first-event}. This representation will give the positive
probability of the event sequence prescribed in \cref{lem:accessibility}.

From a history we reconstruct the path: $X(t)=e^{-(t-T_n)}Y_n$ for
$T_n\le t<T_{n+1}$. If $T_n$ has a finite limit, we put $X(t)=0$ from that
limit on; this convention plays no role, because we show next that this
happens with probability zero. The reconstruction is measurable for the
$\sigma$-field generated by evaluations at fixed times, and it is adapted,
since $X(t)$ depends only on the events up to time $t$. Its left limits are
predictable: the process obtained by stopping the construction after $n$
events and letting the state decay afterwards has adapted left-continuous
left limits, and their limit as $n\to\infty$ (where it exists, and zero
elsewhere) is predictable and agrees with the left limits of $X$ when
$T_n\to\infty$. On that event the accepted atoms are exactly the atoms
selected in the construction, and summing their decayed contributions
gives~\eqref{eq:mild} at all times simultaneously.

\paragraph{No explosion (part (e))} Let $\ell=\max_j\sum_i|A_{ij}|$, so
that $\Lambda(y)\le d+\ell\|y\|_1$, and let $N(t)$ be the number of events
in $(0,t]$. Since $\|X(t)\|_1\le\|x\|_1+N(t)$ before explosion, the
compensator of $N$ (or the densities of the successive events) gives
\[
 \E N(t\wedge T_n)\le\int_0^t\bigl(d+\ell\|x\|_1+\ell\,\E N(s\wedge T_n)\bigr)\dd s,
\]
so $\E N(t\wedge T_n)\le(d/\ell+\|x\|_1)(e^{\ell t}-1)$ by Gronwall's
inequality (read $(e^{\ell t}-1)/\ell$ as $t$ if $\ell=0$), uniformly in
$n$. Hence $\P(T_n\le t)\le\E N(t\wedge T_n)/n\to0$, so $T_n\to\infty$
almost surely, the reconstruction is a solution from $x$, and letting
$n\to\infty$ gives
$\E\sup_{s\le t}\|X(s)\|_1\le\|x\|_1+(d/\ell+\|x\|_1)(e^{\ell t}-1)
\le(\|x\|_1+dt)e^{\ell t}$. By part (c) below, the same bound holds for
every solution.

\paragraph{Pathwise uniqueness (part (b))} Let $X$ and $X'$ be two
processes from $x$ driven by the same noise, and work on an event of
probability one on which both satisfy~\eqref{eq:mild} at all times, each
with finitely many accepted atoms on bounded intervals. Fix $T<\infty$.
Each coordinate of either process on $[0,T]$ is at most $x_i$ plus its
number of accepted atoms in $(0,T]$, so there is a finite level $h$ above
every acceptance threshold $\lambda_i(X(s-))$, $\lambda_i(X'(s-))$ for
$s\le T$. Only finitely many atoms of the family lie in $(0,T]\times[0,h]$;
order their time coordinates. Before the first of them both processes equal
$e^{-t}x$. If they agree before one of these times, their left limits there
agree, so every atom at that time is accepted by both or by neither, and the
processes agree up to the next time. By induction they agree on $[0,T]$.
Taking $T=1,2,\dots$ gives equality at all times on a single event of
probability one. This argument is pathwise and uses no filtration.

\paragraph{Uniqueness in law (part (c))} Let $X$ be a solution from $x$ on
an arbitrary probability space, driven by a noise $\Pi'$. Record $\Pi'$ by
its counts on all rectangles with rational corners; this countable record
has the same law as the record of the reference noise. The reference
space is standard Borel, so $\nu$ has a conditional distribution given the
record. Enlarge the probability space of $X$ by a reference noise point
$\eta$ drawn from this conditional distribution given the record of $\Pi'$.
Then the two noises have the same counts on all rational rectangles almost
surely, hence are equal as measures, and part (b) gives
\begin{equation}
 X(t)=X^{\rm ref}(t)\quad\text{for all }t\ge0,\ \text{almost surely},
 \label{eq:poisson-all-time-coupling}
\end{equation}
where $X^{\rm ref}$ is the construction driven by $\eta$. So every
solution from $x$ has the path law of the path reconstructed from a history
with law $\mathsf H_{A,x}$. In particular, if $Q_t^A(x,\cdot)$ denotes the
law at time $t$ of this reconstructed path, then
\begin{equation}
 P_t^A(x,\cdot)=Q_t^A(x,\cdot)\qquad(x\in\R_+^d,\ t\ge0),
 \label{eq:poisson-kernel-equality}
\end{equation}
and $Q_t^A(x,E)$ is measurable in $x$ because $\mathsf H_{A,x}$ is. Hence a
probability measure is invariant for the Hawkes process exactly when it is
invariant for the jump-by-jump construction, with or without a moment
condition.

\paragraph{Markov property (part (d))} Let $\tau$ be a stopping time. On
$\{\tau<\infty\}$, splitting the integral in~\eqref{eq:mild} at $\tau$
shows that $X(\tau+\cdot)$ satisfies~\eqref{eq:mild} from $X(\tau)$ with the
shifted noise $\theta_\tau\Pi$, which by \cref{lem:restart} has the law of
the original noise and is independent of $\mathcal F_\tau$. Applying
\cref{lem:first-event} successively, starting from the
$\mathcal F_\tau$-measurable state $X(\tau)$, gives the conditional law
given $\mathcal F_\tau$ of the first $n$ events after $\tau$, for every
$n$. A monotone-class argument then gives, for every bounded measurable
functional $F$ of paths and every $G\in\mathcal F_\tau$,
\[
 \E\bigl[F(X(\tau+\cdot))\one_{G\cap\{\tau<\infty\}}\bigr]
 =\E\bigl[u_F(X(\tau))\one_{G\cap\{\tau<\infty\}}\bigr],
\]
where $u_F(y)$ is the expectation of $F$ under the law of the path
reconstructed from a history with law $\mathsf H_{A,y}$. This is the strong
Markov property. At deterministic times it gives the semigroup property.
Moreover, if $\P(\tau<\infty)>0$, then under
$\P(\cdot\mid\tau<\infty)$ the filtration
$(\mathcal F_{\tau+t})_{t\ge0}$ is compatible with $\theta_\tau\Pi$: the
restriction of the shifted noise to $(0,t]\times[0,\infty)$ is
$\mathcal F_{\tau+t}$-measurable, and \cref{lem:restart} at the stopping
time $\tau+t$ shows that its restriction to $(t,\infty)\times[0,\infty)$ is
independent of $\mathcal F_{\tau+t}$.

\paragraph{Random initial states} For a probability measure $\pi$ on
$\R_+^d$, draw $y$ with law $\pi$, then a history with law
$\mathsf H_{A,y}$, and reconstruct the path. Its law at time $t$ is
$\pi P_t^A$. Equivalently, take an initial state with law $\pi$,
independent of the reference noise, and run the construction; by Fubini's
theorem and the absence of explosion from each fixed state, this gives a
solution from almost every initial state. No moment condition on $\pi$ is
needed.

\paragraph{The escape event} By~\eqref{eq:mild}, $X(t)\ge e^{-(t-s)}X(s)$
for $s\le t$, so up to a null set
\[
 \{\|X(t)\|\to\infty\text{ as }t\to\infty\}
 =\{\|X(n)\|\to\infty\text{ as }n\to\infty\}.
\]
The event on the right involves countably many evaluations, so the escape
event is measurable for the completed $\sigma$-field. By the all-time
equality~\eqref{eq:poisson-all-time-coupling}, its probability is the
same for every solution from $x$ and is determined by
$\mathsf H_{A,x}$; equality of the laws at each fixed time would not be
enough for this. The history law also makes this probability measurable in
$x$, as used in \cref{lem:tail}.

\section{Formal counterparts of the results}
\label{app:formal}

The tables list the Lean declarations corresponding to the definitions and
main results, and to the principal intermediate results used in their
proofs. Names are given without the common prefix \lean{Hawkes.}, except
for the halting problem, which is taken from mathlib. The declarations for
the main results have no hypotheses beyond the definitions; the
intermediate results carry hypotheses on the dimension, the initial state
or the solution, which are discharged in the reduction.

\begin{center}
\footnotesize
\renewcommand{\arraystretch}{1.18}
\begin{tabularx}{\textwidth}{@{}>{\raggedright\arraybackslash}p{0.33\textwidth}>{\raggedright\arraybackslash}X@{}}
\toprule
\textbf{In this paper} & \textbf{Lean declaration} \\
\midrule
\multicolumn{2}{@{}l}{\emph{Definitions}}\\
Driving noise (\cref{def:noise}) &
 \lean{Probability.Poisson.IsPoissonRandomMeasure},
 \lean{Probability.Poisson.IsIndependentPoissonRandomMeasureFamily},
 \lean{Probability.Poisson.IsCompatiblePoissonNoise} \\
Solution (\cref{def:solution}) &
 \lean{Probability.Poisson.IsPoissonHawkesSolution} \\
Invariant probability (\cref{def:invariant}) &
 \lean{Probability.Poisson.HasPoissonInvariantProbability};
 with a moment condition:
 \lean{Probability.Poisson.HasPoissonInvariantProbabilityEuclideanMoment} \\
Global attractivity (\cref{def:attractive}) &
 \lean{FluidAttractive} \\
Coded inputs and the decision problem &
 \lean{RawMatrix.Code}, \lean{RawMatrix.decode},
 \lean{RawPoissonStochastic.ValidInvariant} \\
\midrule
\multicolumn{2}{@{}l}{\emph{Main results}}\\
\Cref{thm:main} &
 \lean{RawPoissonStochastic.poisson_invariant_probability_undecidable};
 for Boolean deciders on all inputs of positive dimension:
 \lean{RawPoissonStochastic.poisson_invariant_probability_no_computable_decider_on_positive_matrices} \\
\Cref{thm:hard-family} &
 \lean{RawPoissonStochastic.effective_poisson_invariant_matrix_family},
 \lean{RawPoissonStochastic.ordinary_halting_poisson_invariant_reduction} \\
\Cref{cor:main} &
 \lean{RawPoissonStochastic.poisson_invariant_Euclidean_first_moment_undecidable},
 \lean{RawPoissonStochastic.poisson_invariant_Euclidean_second_moment_undecidable},
 \lean{RawPoissonStochastic.poisson_invariant_probability_re_hard},
 \lean{RawPoissonStochastic.poisson_invariant_probability_complement_not_re} \\
\Cref{thm:fluid} &
 \lean{RawCertificate.validAttractive_sigma01_complete},
 \lean{RawCertificate.validAttractive_undecidable} \\
\bottomrule
\end{tabularx}
\end{center}

In the second declaration for \cref{thm:main}, ``positive'' refers to
the dimension of the matrix, not to its entries.

\begin{center}
\footnotesize
\renewcommand{\arraystretch}{1.18}
\begin{tabularx}{\textwidth}{@{}>{\raggedright\arraybackslash}p{0.33\textwidth}>{\raggedright\arraybackslash}X@{}}
\toprule
\textbf{Proof obligation} & \textbf{Lean declaration} \\
\midrule
\multicolumn{2}{@{}l}{\emph{Principal intermediate results}}\\
Halting problem \citep{Turing1937} &
 \lean{ComputablePred.halting_problem} (mathlib) \\
Existence, uniqueness in law, escape event and invariance (\cref{app:poisson}) &
 \lean{Probability.Poisson.poisson_solution_exists},
 \lean{Probability.Poisson.IsPoissonHawkesSolution.coupled_reference_equal},
 \lean{Probability.Poisson.IsPoissonHawkesSolution.unique_in_law},
 \lean{Probability.Poisson.IsPoissonHawkesSolution.escape_measure},
 \lean{Probability.Poisson.hasPoissonInvariantProbability_iff_driven} \\
\Cref{prop:machines} &
 \lean{RawRecursive.effective_source_mortality_family} \\
\Cref{thm:flows} &
 \lean{RawSourceStochastic.matrixCode_primrec},
 \lean{RawSourceStochastic.matrixCode_correct},
 \lean{RawSourceStochastic.decoded_matrix_attractive_iff_mortal},
 \lean{Assembly.immortal_slowSourceFluid_exponential_growth} \\
\Cref{prop:stable} &
 \lean{Probability.Poisson.fluidAttractive_hasPoissonInvariant_second_moment} \\
\Cref{thm:unstable} &
 \lean{Probability.Poisson.finiteBackground_sourceStochastic_poisson_all_solution_escape},
 \lean{Probability.Poisson.finiteBackground_sourceStochastic_poisson_no_invariant} \\
\Cref{lem:tail} &
 \lean{Probability.memory_no_invariant_of_discrete_escape} \\
Certificate procedure (\cref{sec:certificates}) &
 \lean{RawCertificate.test_primrec},
 \lean{RawCertificate.scan_primrec},
 \lean{RawCertificate.valid_attractive_re} \\
\bottomrule
\end{tabularx}
\end{center}

\paragraph{Correspondence of constructions}
\begin{sloppypar}
The matrix of the formal construction is
\lean{Assembly.sourceStochasticFluidMatrix}; by
\lean{RawSourceStochastic.matrixCode_correct}, the computed code is
exactly its encoding. The shortcut $A_\Tm=(0)$ for machines without
transitions in \cref{sec:encoding} is for exposition and need not agree
with the formal construction. The growth estimate of
\cref{thm:flows}(b) is formalized, for the construction with the slowdown
factor $\varepsilon$, as a lower bound $Ce^{t/4}$ with $C>0$; since the
fluid equation is positively homogeneous, rescaling the initial state gives
$C=1$. The invariance and escape
statements for the formal family are obtained from the fluid statements by
\lean{Probability.Poisson.sourceStochastic_poisson_transfer} together with
the escape theorem in the table. The explicit machine construction has
the mortality and known finite-background witness properties stated in
\cref{prop:machines}; the proof does not use a historical identification
of this family or the unverified all-background composition lemma.
\end{sloppypar}

\paragraph{Scope and evidence}
The formal existence, uniqueness and escape results supply the process
properties used by the reduction. The formulation of the strong Markov
property at general stopping times in \cref{app:poisson} is not a single
formal statement. Likewise, the formal escape proof establishes the
required stopped error estimate directly for the constructed process;
\cref{prop:survival} is an expository result
proved in this paper rather than a separately certified Lean theorem.

The supplementary file \texttt{FORMAL-CROSSWALK.md} records source
locations, versions, hashes and the checks described in
\cref{sec:verification}. It specifies which declarations each check covers.
That document distinguishes the project source rebuild, transitive axiom
checks, selected-module Lean replay and independent Rust checking. It
also records the earlier whole-environment fresh replay and the artifact
hash comparisons linking it to the later build. The comparison is not a
new replay, and these records are not new verification runs for the
present editorial revision.

\section{Construction of the machines}
\label{app:machines}

This appendix proves \cref{prop:machines}. \Cref{sec:counter} constructs
the reversible counter machine, \cref{sec:tape-machine} the Turing machine
that simulates it, and \cref{sec:bounded-calls,sec:mortality} show that the
Turing machine is mortal when the program halts. The proof of
\cref{prop:machines} is at the end.

\subsection{Reversible aperiodic counter machines}
\label{sec:counter}

A \emph{two-counter machine} $\M$ has a finite set of states $S_\M$.
Its configurations are triples $(s,a,b)\in S_\M\times\N\times\N$. A
transition depends only on the state and on which of the counters are
zero; it changes the state and increments, decrements or leaves unchanged
one of the counters (the table never decrements a zero counter). If no
transition is defined, the machine halts. We write $\M(u)=v$ if $\M$ takes
configuration $u$ to $v$ in one step. Two machines $\M$ and $\M^{-1}$ with
the same states form a \emph{reversible pair} if
\begin{equation}
 \M(u)=v\quad\Longleftrightarrow\quad\M^{-1}(v)=u
 \qquad\text{for all configurations } u,v,
 \label{eq:reversible-pair}
\end{equation}
and $\M$ is \emph{aperiodic} if $\M^n(u)\ne u$ for every configuration
$u$ and every $n\ge1$. Note that~\eqref{eq:reversible-pair} is required on
all configurations, not just on those reachable from a designated start.

\begin{lemma}\label{lem:counter}
From a program $c$ one can construct, primitive recursively, a reversible
pair $(\M_c,\M_c^{-1})$ and a state $s_0$ such that:
\begin{enumerate}[(a)]
\item $\M_c$ is aperiodic (and hence so is $\M_c^{-1}$, because
 $\M_c^{-n}(u)=u$ implies $\M_c^n(u)=u$ by~\eqref{eq:reversible-pair});
\item the run of $\M_c$ from $z_0=(s_0,0,0)$ is finite if and only if
 $c(0)\halts$.
\end{enumerate}
\end{lemma}

The construction combines standard techniques: bounded search, Bennett's
history technique for reversibility \citep{Bennett1973}, and Minsky's
encoding of many counters into two \citep{Minsky1967}; for reversible
two-counter machines see Morita~\cite{Morita1996}. The proof describes the
subroutines and the checks at their entry and exit states. The formal
development expands these subroutines into finite transition tables.

\begin{proof}
\emph{Step 1: a bounded search.} By Kleene's normal form theorem
\citep[Theorem~IV]{Kleene1943} there is a primitive recursive predicate
$\mathrm{Halt}(c,n)$, meaning that program $c$ halts on input $0$ within
$n$ steps, such that $c(0)\halts$ if and only if $\mathrm{Halt}(c,n)$ holds
for some $n$. Every primitive recursive function is computed by a counter
machine whose loops are bounded loops \citep{MeyerRitchie1967}: each loop
first copies its bound into a private counter and decrements that counter
once per iteration. We use such a machine, the \emph{tester}, with the
additional property that it clears every temporary counter before using
it. By induction on the loop structure, the tester then terminates from
every initial content of its private counters, and it writes the truth
value of $\mathrm{Halt}(c,n)$ into a result counter when started with $c$
and $n$ in its input counters. A \emph{search controller} writes the code
of $c$ into a counter (a straight-line prefix of $c$ increments) and then
runs the tester with $n=0,1,2,\dots$, halting when the result is $1$. Only
the prefix depends on $c$. The resulting $k_1$-counter machine $\M_1$ halts
from its designated start, with all counters zero, if and only if
$c(0)\halts$.

\emph{Step 2: restarts with a growing step budget.} From an arbitrary
configuration, $\M_1$ need not behave well; for instance, the counter
holding the code of $c$ may have been altered. We add two counters, an
\emph{available} and a \emph{spent} budget. Every simulated step of
$\M_1$ moves one unit from the available to the spent counter. When the
available counter is zero, the machine clears all counters of $\M_1$,
sets the available counter to one more than the spent counter, clears the
spent counter and restarts $\M_1$ at its designated start. Each of these
clearing and refilling loops decreases some counter, so from an arbitrary
configuration the new machine $\M_2$ either halts or restarts the intended
search after finitely many steps, and the budgets of successive restarts
increase by one. From the designated start of $\M_2$ (all counters zero)
the restarts have budgets $1,2,3,\dots$; if $\M_1$ halts from its start in
$H$ steps, the first restart with budget at least $H$ halts, and if
$c(0)\nhalts$ the run is infinite. Properties (a) and (b) do not depend on
this step; we include it because it is part of the construction as it has
been formally verified.

\emph{Step 3: reversibility and aperiodicity.} Let $\M_2$ have $q_2$ states
and $k_2$ counters, and put $b_2=q_22^{k_2}+1$. We add a \emph{history},
held in a pair of counters. Before each step of $\M_2$, the old state and
the zero/nonzero pattern of the counters are recorded as a digit
$d\in\{1,\dots,b_2-1\}$ by the update $\eta\mapsto b_2\eta+d$ of the history
value $\eta$. The digit determines which instruction of $\M_2$ was executed,
so the previous configuration can be recovered from the current one; this
is Bennett's technique \citep{Bennett1973}. The update is carried out by a
loop that moves the history from one of its two counters to the other,
decrementing the first by $1$ and incrementing the second by $b_2$ in each
iteration; the inverse loop computes quotient and remainder. Entry and exit
states of this subroutine are shared only between configurations that
agree in the represented history value and in the stage of the
computation, so two different configurations cannot be mapped to the same
one through an exit that does not test its counters. Hence the resulting
machine $\M_3$ is injective on configurations, and since each of its steps
is determined by the state and the zero pattern, its inverse is again a
counter machine $\M_3^{-1}$; the two form a reversible pair.

Aperiodicity follows from a rank. To every configuration of $\M_3$ assign
the pair $(v,j)$, where $v$ is the history value that the update in
progress will produce when it is completed (between updates, the current
history value), and $j$ is the number of steps of the update performed so
far, the step of $\M_2$ counting as the last step of the update. Both are
determined by the configuration, including configurations in the middle
of the subroutine. A step of $\M_3$ either increases $j$ and leaves $v$
unchanged, or completes an update and begins the next one, which will
produce the value $b_2v+d>v$. So the pair increases strictly in the
lexicographic order along every run, and no configuration can recur.

\emph{Step 4: two counters.} Let $\M_3$ have $k_3$ counters; this number
does not depend on $c$. Choose distinct primes $p_1,\dots,p_{k_3}$ once and
for all, and encode counter values $(v_1,\dots,v_{k_3})$ by the single number
\[
 n=p_1^{v_1}\cdots p_{k_3}^{v_{k_3}}-1 .
\]
The shift by one makes the all-zero valuation correspond to $n=0$. One
physical counter holds $n$; the other is scratch, and the roles alternate.
Counter $i$ is zero if and only if $p_i$ does not divide $n+1$; an
increment is $n\mapsto p_i(n+1)-1$ and a decrement is $n\mapsto(n+1)/p_i-1$.
These are carried out by transfer loops between the two physical counters
\citep{Minsky1967}. Every natural number $n$ decodes to a valuation through
the exponents of $p_1,\dots,p_{k_3}$ in $n+1$; other prime factors are
carried along unchanged and do not disturb the simulation. To keep the
machine reversible, each simulated step first writes into the control
state a record of the old state and zero pattern, then performs the
arithmetic, and finally erases the record by running backwards the
subroutine that, at the new configuration, identifies the unique
instruction that can have led to it. Both the forward and the backward
tables check, on entry to each subroutine, the scratch counter and the
record, and halt if the check fails. Inside each subroutine a transfer
counter decreases, so a run that starts at an arbitrary internal state
halts or reaches a state at which a complete simulated step begins. Each
complete simulated step is reversed exactly by the backward table.

Call the result $\M_c$, with inverse $\M_c^{-1}$, and let $s_0$ be the
start state. Property~\eqref{eq:reversible-pair} holds by construction.
A periodic run of $\M_c$ would pass through the beginning of a complete
simulated step and would project to a periodic run of $\M_3$, which does
not exist; this gives~(a). The run from $z_0$ simulates the run of $\M_2$
from its designated start, which gives~(b).

Only the code-writing prefix of Step~1 depends on $c$; the tester, the
prime basis and the subroutines are fixed. Producing the tables of
$\M_c$ and $\M_c^{-1}$ from $c$ uses only bounded iteration, so the map is
primitive recursive.
\end{proof}

\subsection{The tape machine}
\label{sec:tape-machine}

Fix a reversible aperiodic pair $(\M,\M^{-1})$ with $q$ states, start
state $s_0$ and start configuration $z_0=(s_0,0,0)$. We construct a
Turing machine $\Tm$ that simulates $\M$ on its tape.

\paragraph{Frames} The tape alphabet consists of four symbols
$\sym{u},\sym{v},\sym{m},\sym{e}$ and a finite set of \emph{tag symbols}
$\sym{t}_\alpha$, described below. The blank symbol is $\sym{u}$. A
\emph{frame} is a block of the form
\begin{equation}
 \sym{t}_\alpha\,\sym{u}^a\,\sym{m}\,\sym{v}^b\,\sym{e},
 \qquad a,b\in\N,
 \label{eq:frame}
\end{equation}
and represents the pair of counter values $(a,b)$. It has length
$a+b+3$. Its two \emph{segments} are the blocks $\sym{u}^a$ and
$\sym{v}^b$, delimited by the tag, the \emph{middle marker} $\sym{m}$ and
the \emph{end marker} $\sym{e}$. The tag records what to do when the
computation in this frame is finished: either nothing (the \emph{root}
tag; the machine then halts) or return to a suspended computation in an
enclosing frame. Nothing is assumed about the tape outside a frame.

\paragraph{The main loop} While working in a frame, the machine keeps in
its control a \emph{macro-state}: the current state $s\in S_\M$ of the
simulated counter machine, a direction (forward or backward), the
\emph{background symbol} $\beta\in\{\sym{u},\sym{v}\}$ into which the
frame may grow, and the data of the step being executed (two zero-test
bits, the next state and the counter operation). One iteration of the
main loop executes one step of $\M$ (forward direction) or of $\M^{-1}$
(backward direction). It starts with the head on the tag and proceeds as
follows; the numbers $0,\dots,5$ label the six \emph{searches}, explained
below.
\begin{enumerate}[1.]
\item \emph{Measure.} Search right across $\sym{u}$'s for $\sym{m}$
 (search~0), and then right across $\sym{v}$'s for $\sym{e}$ (search~1).
 Record whether $a=0$ (the marker $\sym{m}$ follows the tag directly) and
 whether $b=0$.
\item Search left across $\sym{v}$'s for $\sym{m}$ (search~2).
\item \emph{Dispatch.} Look up the transition of $\M$ (forward) or $\M^{-1}$
 (backward) at the current state and zero pattern.
 \begin{itemize}
 \item If the direction is backward and the frame represents $z_0$
  (state $s_0$ and $a=b=0$), \emph{return} (see below).
 \item Otherwise, if no transition is defined, halt.
 \item Otherwise perform the counter operation by local edits, as in the
  table below: an operation on the second counter goes to the end marker
  (search~4, right across $\sym{v}$'s for $\sym{e}$), edits there, and
  comes back to the middle marker (search~5, left across $\sym{v}$'s for
  $\sym{m}$). An operation on the first counter combines an edit at the
  middle marker with an edit at the end marker.
 \end{itemize}
\item Search left across $\sym{u}$'s for a tag (search~3), update the state,
 and start the next iteration.
\end{enumerate}
The local edits are
\begin{equation}
 \renewcommand{\arraystretch}{1.15}
 \begin{array}{lll}
 \text{operation} & \text{edit} & \text{where}\\\hline
 b\mapsto b+1 & \sym{e}\,\beta\ \mapsto\ \sym{v}\,\sym{e} & \text{at the end marker}\\
 b+1\mapsto b & \sym{v}\,\sym{e}\ \mapsto\ \sym{e}\,\beta & \text{at the end marker}\\
 (a,b+1)\mapsto(a+1,b) & \sym{m}\,\sym{v}\ \mapsto\ \sym{u}\,\sym{m} & \text{at the middle marker}\\
 (a+1,b)\mapsto(a,b+1) & \sym{u}\,\sym{m}\ \mapsto\ \sym{m}\,\sym{v} & \text{at the middle marker.}
 \end{array}
 \label{eq:edits}
\end{equation}
An increment of the first counter is the first edit followed by the
third; a decrement of the first counter is the fourth edit followed by the
second. Before each edit the machine checks the symbols involved, and
halts if they are not as displayed, with one exception: in the forward
direction, a symbol other than $\beta$ to the right of $\sym{e}$ in the
first edit is a \emph{collision}, treated as follows.

\paragraph{Collisions} The first edit lets the frame grow by one cell
into the cell to the right of $\sym{e}$, which must carry the background
symbol~$\beta$. If it carries any other symbol, the frame has
\emph{collided} with the rest of the tape. In the forward direction the
machine then switches to the backward direction, without changing the
counters or the state, and continues; from then on it runs $\M^{-1}$ and
retraces its computation. A collision in the backward direction halts the
machine. Restoring the tape by running a reversible computation backwards
is also the device used by Kari and Ollinger~\cite{KariOllinger2008} for reversible Turing
machines.

\paragraph{Searches and calls} A naive search, which moves across a
segment until it finds a delimiter, could run forever on a tape that
contains no delimiter. Following Hooper~\cite{Hooper1966}, each search instead
uses the cells it crosses as working space for a fresh computation of
$\M$ from $z_0$. Let the search move in some direction across cells
carrying the symbol $x\in\{\sym{u},\sym{v}\}$, looking for a delimiter.
It inspects the next cell. If this is a delimiter, the search is complete.
If it is neither $x$ nor a delimiter, the machine halts. If it is $x$, the
search inspects the next two cells in the same way. If all three cells
carry $x$, the search makes a \emph{call}: it overwrites the three cells,
from left to right, by $\sym{t}_\alpha\,\sym{m}\,\sym{e}$, where the
\emph{return address} $\alpha$ records the number of the search (0 to 5)
and the caller's macro-state, and it starts the main loop in the new
frame with state $s_0$, forward direction and background symbol $x$. The
new frame represents $z_0$, so the call starts a fresh computation of
$\M$ from $z_0$. When this computation returns, the search continues
with the next cell beyond the three cells (to their right for a
right-going search, to their left for a left-going search).

\paragraph{Returns} When the main loop finds that the frame represents
$z_0$ in the backward direction, the frame should consist of the three
cells $\sym{t}_\alpha\sym{m}\sym{e}$; the machine checks that the tape
really shows these three symbols, and halts otherwise. If $\alpha$ is the
root tag there is no transition and the machine halts. Otherwise the
machine overwrites the
three cells with the symbol $x$ across which the calling search was moving
($\sym{u}$ for searches 0 and~3, $\sym{v}$ for the others), restores the
caller's macro-state from $\alpha$, and resumes the calling search. We call
this a \emph{return}, and say that the three cells are \emph{released}.

Note that the child frame lies inside the segment that the caller was
searching: a right-going call is placed on the next three cells and grows
to the right, towards the delimiter that the search has not yet found; a
left-going call is placed on the next three cells to the left and grows to
the right, into cells that the search has already crossed.

\paragraph{The machine is finite} A macro-state consists of two states of
$\M$ (current and next), a direction, a background symbol, two zero bits,
and one of six counter operations, so there are $D=96q^2$ macro-states.
There are $6D$ return addresses, and with the root tag the alphabet has
$6D+5$ symbols. Every search, edit, call and return is implemented by a
fixed finite set of control states that read, cache and rewrite a window
of at most three cells; one explicit implementation uses
$9\cdot32D\cdot(6D+5)^3+26\cdot6D$ control states. From an arbitrary
control state, including one in the middle of an action and with arbitrary
cached symbols, the machine halts or completes the current action within a
bounded number of steps, after which it reads the actual tape again. All
transitions not described above are undefined, so the machine halts there.
The table of $\Tm$ is computed from the tables of $\M$ and $\M^{-1}$ by
enumerating these finitely many cases.

\subsection{Calls in bounded space}
\label{sec:bounded-calls}

Say that a call is made \emph{on a block of length $N$} if the three cells
it overwrites are the first three of exactly $N$ consecutive cells carrying
the caller's symbol $x$, counted in the direction in which the child frame
grows (that is, to the right), followed by a cell that does not carry~$x$.
We allow $N=\infty$. (We use the word \emph{block} for such sets of cells,
and keep the word \emph{run} for runs of machines.)

\begin{lemma}\label{lem:bounded-call}
Consider a call made on a block of finite length $N\ge3$. Then the machine
either halts, or the call returns after finitely many steps; in the
latter case, at the moment of return all $N$ cells carry $x$ again and no
cell outside them has been changed. If the run of $\M$ from $z_0$ is
infinite, the call returns.
\end{lemma}

\begin{proof}
We use strong induction on $N$, and prove both statements together.

While the child computation runs, its frame lies within the $N$ cells. Its
searches move across its own segments, so any call they make is placed on
a block of cells inside the child's frame, bounded by one of the child's
delimiters; such a block has length less than $N$. By the induction
hypothesis, each of these nested calls halts the machine or returns after
finitely many steps, restoring the cells it used, and if the run of $\M$
from $z_0$ is infinite, it returns. So each iteration of the child's main
loop either halts the machine or completes after finitely many steps, and
performs one step of $\M$ or $\M^{-1}$ on the configuration represented by
the frame.

The frame starts at $z_0$ in the forward direction. As long as the frame
fits in the $N$ cells we have $a+b+3\le N$, so the configurations of $\M$
that occur lie in a finite set. Because $\M$ is aperiodic, the forward run
visits each configuration at most once, so after finitely many steps it
either halts (and so does the machine) or attempts to increment beyond the
$N$ cells. The first such attempt is a collision, since the cell beyond
the block does not carry $x$. Let $w_0=z_0,w_1,\dots,w_k$ be the
configurations visited in the forward direction. After the collision the
machine runs $\M^{-1}$ from $w_k$; by~\eqref{eq:reversible-pair} this
visits $w_{k-1},w_{k-2},\dots$ in turn. It cannot meet $z_0$ before
reaching $w_0$, since $w_j=z_0$ with $j>0$ would mean $\M^j(z_0)=z_0$.
None of the backward steps collides, because each of $w_{k-1},\dots,w_0$
fits in the $N$ cells. At $w_0=z_0$ the frame returns. Every cell vacated by
a decrement edit was rewritten with the background symbol $x$, and no edit
touches cells outside the $N$ cells, so the last assertion of the first
statement holds. If the run of $\M$ from $z_0$ is infinite, the forward run
cannot halt and the nested calls all return, so the collision, the
retracing and the return all occur.
\end{proof}

\subsection{Mortality when the program halts}
\label{sec:mortality}

In this subsection we assume that $c(0)\halts$, and we write $\M=\M_c$.
By \cref{lem:counter}(b) the run of $\M$ from $z_0$ halts after some
number $H$ of steps. Put $N_0=H+3$.

\begin{lemma}\label{lem:uniform-bound}
Assume $c(0)\halts$.
\begin{enumerate}[(a)]
\item A call made on a block of length $N\ge N_0$, including $N=\infty$,
 halts the machine.
\item If, in a run of $\Tm$ that never halts, the machine starts an
 iteration of the main loop in a frame~\eqref{eq:frame}, then $a<N_0$
 and $b<N_0$.
\end{enumerate}
\end{lemma}

\begin{proof}
(a) After $j$ steps from $z_0$ the counters of $\M$ satisfy $a+b\le j$, so
the whole halting run of $\M$ from $z_0$ fits in a frame of length at most
$H+3=N_0$. Within the first $N_0$ cells of the block, the child therefore
never collides. Its nested calls are made on blocks bounded by its own
delimiters, so by \cref{lem:bounded-call} each of them halts the machine
or returns. Hence either a nested call halts the machine, or the child
reaches the halting configuration of $\M$, where no transition is
defined. Only the first $N_0$ cells are used, so the cells beyond them
play no role.

(b) Search~0 starts at the tag and moves right across $\sym{u}^a$. If
$a\ge3$, its first call is made on the block $\sym{u}^a$, which has length
$a$ and is followed by $\sym{m}$. If $a\ge N_0$, part~(a) shows that the
machine halts. The same argument applies to $b$ and search~1.
\end{proof}

The previous lemmas concern computations that start in the intended way.
An arbitrary configuration may instead start in the middle of an edit, in
a frame with a forged tag, or in a search whose caller does not exist. The
next lemma shows that such configurations cannot sustain an infinite run
either. We say that a return \emph{releases an interval of length $L$} if,
immediately after the return, the three released cells belong to a block
of $L$ consecutive cells carrying the caller's symbol~$x$, extending to the
right from the leftmost released cell.

\begin{lemma}\label{lem:recovery}
Assume $c(0)\halts$, and consider a run of $\Tm$, from an arbitrary
configuration, that never halts.
\begin{enumerate}[(a)]
\item If the machine starts an iteration of the main loop in a frame of
 length $W$, then later this frame returns and releases an interval of
 length at least $W$.
\item The run contains a return.
\item If a return releases an interval of length $L$, then later the
 machine starts an iteration of the main loop in a frame of length at
 least $L+2$.
\end{enumerate}
\end{lemma}

\begin{proof}
(a) The frame represents some configuration $(s,a,b)$ of $\M$, with an
arbitrary state and direction. Let $\beta$ be its background symbol and
consider the cells to the right of its end marker. If only finitely many
of them carry $\beta$ before a different symbol occurs, the configurations
represented by the frame lie in a finite set until a collision occurs. If
all of them carry $\beta$, then by \cref{lem:uniform-bound}(b) the counters
stay below $N_0$ at the start of every iteration, so again the represented
configurations lie in a finite set. In both cases the nested calls made by
the searches are made on blocks bounded by the frame's own delimiters, so by
\cref{lem:bounded-call} they return (the run never halts). Since $\M$ and
$\M^{-1}$ are aperiodic, and neither halting nor a backward collision
occurs, the frame cannot stay in the forward direction forever, and in the
backward direction it must eventually reach $z_0$. It then returns; its
tag cannot be the root tag, because the machine would halt.

Let the frame occupy the cells $j,\dots,j+W-1$ when the iteration starts.
Its tag cell $j$ is never edited. When the frame returns it occupies the
cells $j,j+1,j+2$, and every cell among $j+3,\dots,j+W-1$ was vacated by a
decrement edit and carries $\beta$. The return writes the caller's symbol
$x$ on the cells $j,j+1,j+2$. Suppose that $\beta\ne x$ and $W>3$, so that
cell $j+3$ carries $\beta$; note that $\beta\in\{\sym{u},\sym{v}\}$ is not
a delimiter of any search. If the resumed search is right-going (number
0, 1 or~4), it inspects cell $j+3$ next and the machine halts. If it is
left-going (number 2, 3 or~5), it crosses cells carrying $x$ until it
finds its delimiter to the left of cell $j$. Afterwards, and at the latest
during the measuring searches of the next iteration, a right-going search
across $x$'s starts at that delimiter: search~0 if $x=\sym{u}$, and
search~4 or search~1 if $x=\sym{v}$. It crosses the cells up to $j+2$,
which all carry $x$, and then inspects cell $j+3$, so the machine halts.
Since the run never halts, $\beta=x$ or $W=3$, and in either case the
return releases an interval of length at least $W$.

(b) From an arbitrary control state the machine halts or, within a bounded
number of steps, completes its current action. Suppose it is then inside a
search. Each call that the search makes is made on a block of some length
$N$; if $N\ge N_0$ (in particular if $N=\infty$) the machine halts by
\cref{lem:uniform-bound}(a), and otherwise the call returns by
\cref{lem:bounded-call}. A right-going search that never met a delimiter
would make a call on an infinite block, and a left-going one would make
calls on blocks whose lengths grow by three from each call to the next,
eventually exceeding $N_0$. Hence the search completes. The main loop then
continues, possibly with forged data in its macro-state; every edit is
guarded, so the machine either halts, or returns, or within finitely many
steps starts a new iteration of the main loop. At that point the measuring
searches 0 and~1 check that the tape carries a frame~\eqref{eq:frame}, or
the machine halts. By part~(a) this frame later returns.

(c) Let the return resume a search with number $k\in\{0,\dots,5\}$ in a
frame $\Phi$ (the caller), and let $I$ be the released interval, a block
of $L$ cells carrying $x$. The caller now continues its iteration of the
main loop; its macro-state may be forged, but its edits are guarded. The
caller cannot return before it starts its next iteration: a return checks
that the tag, $\sym{m}$ and $\sym{e}$ are adjacent, whereas the block $I$
of at least three cells lies between two of the caller's delimiters. All
searches of this iteration either complete or halt the machine, as in
part~(b).
We follow the caller to the start of its next iteration and check, for
each $k$, that the block $I$ is still contained, except possibly for one
cell, in one of the caller's segments.
\begin{itemize}
\item $k=0$ (right across $\sym{u}$'s for $\sym{m}$, measuring). The
 search continues across the rest of $I$ and finds $\sym{m}$ beyond it.
 The iteration then measures the second segment, dispatches and performs
 edits at $\sym{m}$ and $\sym{e}$. The only edit that can remove a
 $\sym{u}$ from the first segment is $\sym{u}\sym{m}\mapsto\sym{m}\sym{v}$,
 which removes the cell next to $\sym{m}$. Search~3 then crosses the first segment, including
 $I$ minus at most one cell, and finds the tag. So the next iteration
 starts with $a\ge L-1$.
\item $k=1$ (right across $\sym{v}$'s for $\sym{e}$, measuring). The search
 finds $\sym{e}$ beyond $I$; the edits remove at most one $\sym{v}$ from
 the second segment (at $\sym{e}$ by $\sym{v}\sym{e}\mapsto\sym{e}\beta$,
 or at $\sym{m}$ by $\sym{m}\sym{v}\mapsto\sym{u}\sym{m}$); the next
 iteration starts with $b\ge L-1$.
\item $k=2$ (left across $\sym{v}$'s for $\sym{m}$). The block $I$ lies in
 the second segment, between $\sym{m}$ and $\sym{e}$. The search finds
 $\sym{m}$ to the left of $I$, the iteration dispatches and edits as
 before, and the next iteration starts with $b\ge L-1$.
\item $k=3$ (left across $\sym{u}$'s for a tag). The block $I$ lies in the
 first segment, the search finds the tag to its left, and the next
 iteration starts at once with $a\ge L$.
\item $k=4$ (right across $\sym{v}$'s for $\sym{e}$, executing an
 operation). The search finds $\sym{e}$ beyond $I$ and performs its
 edit; together with a possible edit $\sym{m}\sym{v}\mapsto\sym{u}\sym{m}$
 afterwards, at most one cell of $I$ is removed, and the next iteration
 starts with $b\ge L-1$.
\item $k=5$ (left across $\sym{v}$'s for $\sym{m}$, after an edit at
 $\sym{e}$). The search finds $\sym{m}$ to the left of $I$; a possible
 edit $\sym{m}\sym{v}\mapsto\sym{u}\sym{m}$ removes at most one cell of
 $I$, and the next iteration starts with $b\ge L-1$.
\end{itemize}
In each case the frame at the start of the next iteration has length
$a+b+3\ge L+2$. (Since the run never halts, the measuring searches of that
iteration confirm, as in part~(b), that the tape carries a
frame~\eqref{eq:frame} at that tag, so that part~(a) applies to it.)
\end{proof}

\begin{proof}[Proof of \cref{prop:machines}]
Let $\Tm_c$ be the tape machine built from the reversible pair
$(\M_c,\M_c^{-1})$ of \cref{lem:counter}.

(a) Suppose $c(0)\halts$ and that some run of $\Tm_c$ never halts. By
\cref{lem:recovery}(b) it contains a return, which releases an interval of
some length $L_0\ge3$. By \cref{lem:recovery}(c) the machine later starts
an iteration in a frame of length $W_1\ge L_0+2$, which by
\cref{lem:recovery}(a) later releases an interval of length
$L_1\ge W_1>L_0$. Repeating, we obtain frames of lengths
$W_1<W_2<W_3<\cdots$. But by \cref{lem:uniform-bound}(b) every such frame
has length $a+b+3\le2N_0+1$. This contradiction shows that $\Tm_c$ is
mortal.

(b) Suppose $c(0)\nhalts$. Start $\Tm_c$ in the main loop, with state
$s_0$, forward direction and background $\sym{u}$, on the tape that
carries $\sym{t}_{\mathrm{root}},\sym{m},\sym{e}$ in cells $0,1,2$ and the
blank $\sym{u}$ everywhere else. The frame represents $z_0$, and the run of
$\M_c$ from $z_0$ is infinite. The cells to the right of the frame all
carry the background $\sym{u}$, so the frame never collides. Every call
made by its searches is made on a block bounded by one of its delimiters and
therefore returns, by the second statement of \cref{lem:bounded-call}.
Hence every iteration of the main loop completes after finitely many steps,
and the iterations simulate the infinite run of $\M_c$ from $z_0$. The run
of $\Tm_c$ is infinite, and all but three cells of its initial tape are
blank.

Finally, $c\mapsto\Tm_c$ is primitive recursive: it is the composition of
the primitive recursive map of \cref{lem:counter} with the map
$(\M,\M^{-1})\mapsto\Tm$, which enumerates finitely many explicitly
bounded cases. No search for a halting time or for an infinite run is
involved.
\end{proof}

\section{Notation}
\label{app:notation}

The tables list the main symbols of \cref{sec:flows,sec:survival,sec:unstable}, with the place where each is introduced. Symbols used only
within one proof are omitted.

\begin{center}
\footnotesize
\renewcommand{\arraystretch}{1.12}
\begin{tabularx}{\textwidth}{@{}>{\raggedright\arraybackslash}p{0.25\textwidth}X>{\raggedright\arraybackslash}p{0.15\textwidth}@{}}
\toprule
\multicolumn{3}{@{}l}{\emph{The construction (\cref{sec:flows})}}\\
\midrule
$\Sigma=\{1,\dots,m\}$, $\sqcup$, $Q$, $\mathcal J$ & alphabet, blank,
 number of labels (pairs of a state and a scanned symbol), labels at which
 the machine does not halt & \cref{sec:encoding}\\
$B$; $P_i$, $J_i$, $\mathcal V$ & base of the stack encoding; push map,
 band of stack values with top symbol $i$ ($J_0$: empty stack), union of
 the bands & \cref{sec:encoding}\\
$\Dom$, $\Core$ & admissible register domain; inner region containing the selected run encodings & \cref{sec:encoding}\\
$F_\Dom$; $f$, $\check f$ & step map on $\Dom$; ReLU circuits with $f=F_\Dom$
 on $\Dom$ and $\check f\circ f={\rm id}$ on $\Dom$ & \cref{sec:encoding},
 \cref{lem:circuits}\\
$\theta$, $\Theta$, $x^{(n)}(\theta)$ & encoding parameters, open box of their allowed values,
 encoding of the $n$th configuration of the run & \cref{lem:encode-run}\\
$\pulse_K(u,\ell)$; $\sat$, $\clip$ & pulse; truncation to $[-1,1]$, clipping
 to $[-a,a]$ & \cref{sec:gadgets,sec:system}\\
$(p,q)$, $E$ & global clock and its energy & \cref{sec:gadgets}\\
$u_0$; $u_k$, $\beta_k$, $s_k$ & validation clock; local clock of shear $k$,
 its height and the start of its window & \cref{sec:gadgets,sec:parameters}\\
$x$; $z$, $\zeta$, $\tau_k$ & machine register; buffer, hidden registers and
 temporaries (the workspace) & \cref{sec:system}\\
$n_s$, $\ell_k$, $c_k$ & number of shears, input form and output vector of
 shear $k$ & \cref{sec:system}\\
$v$, $w$ & direction filter, stall detector & \cref{sec:system}\\
$y$, $\Phi$ & core, computational field & \cref{sec:system}\\
$R_K(a,t)$, $\kappa$, $p_{\rm rst}$ & cleanup function, cleanup strength, position
 of the cleanup interval & \cref{sec:system,sec:parameters}\\
$K_i$ & saturation levels & \cref{sec:system,sec:parameters}\\
$\delta$; $Z_\iota$, $T(z,s)$ & error signal; linear forms and tents of the
 validation detectors & \eqref{eq:error-signal}\\
$r$, $h$, $g$ & scale coordinate, accumulator, inhibitor &
 \eqref{eq:signed-system}\\
$\bar y$, $H$, $b$ & $y/r$, $h/r$, $g/r$ & \eqref{eq:normalized}\\
$\varepsilon$ & slowdown factor; computational time is $\varepsilon$ times
 physical time & \eqref{eq:normalized}, \eqref{eq:kappa-eps}\\
$p_*$ & validation section, $p=\frac72$ on the increasing passage &
 \cref{sec:parameters}\\
$L$, $p_w$, $K_{\rm clk}$, $T_*$ & constants of the clock layout &
 \cref{sec:parameters}\\
$k_f$; $k_w$, $W_{\rm st}$ & gain of the filter; gain and threshold of the
 stall detector & \cref{sec:parameters}\\
$L_{\rm ar}$, $L_{\rm fast}$, $\kappa_{\rm det}$ & Lipschitz bounds, baseline
 cleanup strength & \eqref{eq:kappa-eps}\\
$\mathcal E_{\rm can}$ & clock energies of canonical cycles &
 \eqref{eq:energy-band}\\
$\hat y$; $\nu$, $o^\pm$ & $(y,h)$; coordinates of the realization &
 \cref{sec:realization}\\
$X=(r,g,\nu,o^+,o^-)$ & state of the Hawkes process & \cref{sec:realization}\\
$\mathsf G$, $\mathsf L$, $\mathsf S$, $\mathsf H$ & matrices of the
 realization; projection $\mathsf SX=(\hat y,r,g)$; $A_\Tm=\mathsf H\mathsf S$
 & \cref{sec:realization}\\
\bottomrule
\end{tabularx}
\end{center}

\begin{center}
\footnotesize
\renewcommand{\arraystretch}{1.12}
\begin{tabularx}{\textwidth}{@{}>{\raggedright\arraybackslash}p{0.25\textwidth}X>{\raggedright\arraybackslash}p{0.15\textwidth}@{}}
\toprule
\multicolumn{3}{@{}l}{\emph{The survival argument (\cref{sec:survival,sec:unstable})}}\\
\midrule
$R_n$, $F_n$, $S_n$, $V_n$, $\theta_n$, $\xi_n$ & scale, fast deviation,
 slow deviation, neutral coordinates, encoding parameters and noise of cycle $n$ &
 \cref{prop:survival}, \cref{sec:escape}\\
$q_f$, $q_m$, $\gamma$, $\Gamma$; $K$ & contraction factors and growth
 factors; constant of the summation estimate & \cref{prop:survival}\\
$\mathcal A_n$, $\Omega_n$, $\Xi$ & cycle $n$ has an admissible entrance;
 cycles $0,\dots,n$ have admissible entrances and satisfy the scale bound;
 stopped weighted error sum & \cref{sec:survival}\\
$W=\mathsf SX$; $\psi_t$, $\varphi_t$ & projected process; flows of the
 signed system and of the fluid equation & \cref{sec:projected}\\
$\varpi=W/r$; $\bar p$, $\bar q$ & normalized projected state; normalized
 clock & \cref{sec:cycle-coordinates}\\
$\eta$, $\eta_{\max}$, strip & offset $\bar p-p_*$; the section strip
 $|\eta|\le\eta_{\max}$, $\bar q>1$ & \cref{sec:cycle-coordinates}\\
$a$, $a_*$; $m$, $M_*(E,\eta)$ & fast coordinates and their canonical value;
 slow coordinates and their periodic value & \cref{sec:cycle-coordinates}\\
$e_f$, $e_s$, $e_{fb}$ & fast and slow deviations; $e_{fb}=e_f+\omega_bb$ &
 \cref{sec:cycle-coordinates,sec:det-cycle}\\
$\chi_n$, $\ell_0$ & encoding parameters as a function of the register; initial stack
 length & \cref{lem:precision}\\
$\Theta_{\rm in}$, $\Theta_{\rm out}$, $\mathcal E_0$, $\mathcal E_{\rm in}$,
 $\mathcal E$, $\mathcal H_{\rm in}$, $\mathcal H$ & nested sets for the
 encoding parameters, the clock energy and the accumulator & \cref{tab:levels}\\
$\Core_f$ & registers $x\in\Core$ with $f(x)\in\Core$ &
 \cref{sec:cycle-coordinates}\\
$c_{\rm down}$, $c_{\rm ori}$ & thresholds that define returns &
 \cref{sec:returns}\\
admissible; $e_{\rm adm}$ & states near a canonical section state;
 the deviation allowed & \cref{sec:returns}\\
$T_{\rm can}$, $T_{\rm hor}$ & bound for canonical return times; time horizon
 of a cycle & \cref{sec:returns}\\
$W^\circ$, $r^\circ$, $T^\circ$; $e_{\rm ret}$, $C_*$ & fluid path from an
 admissible state, its scale coordinate and return time; constants of
 robust returns & \cref{lem:returns}\\
$q_a$, $q_b$, $q_f$, $\omega_b$ & contraction factors per cycle; weight of
 the inhibitor & \cref{sec:det-cycle}\\
$\tau_n$, $e_n$; $e_{\rm cyc}$ & return times, fluid deviation over a cycle;
 noise threshold & \cref{sec:cycle-process}\\
$\mathcal K$, $s_*$, $\mathcal O$, $R_*$, $\mathcal U$ & closure of the
 admissible states, initial deviation, normalized target, scale threshold,
 target set & \cref{sec:escape}\\
$\varrho(X_0)$ & probability of escape to infinity & \cref{lem:tail}\\
\bottomrule
\end{tabularx}
\end{center}

\end{appendix}

\begin{acks}[Acknowledgments]
\emph{Use of AI systems.} As in the old story \citep{Lanier1880}, we knew
the sword was in the stone; Fable pulled it out. The
constructions and estimates that carry the idea of the proofs were found by the AI
systems Claude Fable~5.2 and Astra~6.0 Ultra. The Lean formalization was
written by Astra~6.0 Ultra running in Codex, and the audit described in
\cref{sec:verification} was carried out with AI systems. These systems
were also used to draft and revise the text. The authors have
compared the formal definitions and the formal statement of
\cref{thm:main} with the model and theorem stated in
\cref{sec:introduction,sec:model}. The correctness of the detailed
construction rests on the formal proof. The authors take full
responsibility for the content.
\end{acks}

\begin{supplement}
\stitle{Lean formalization}
\sdescription{The Lean~4 development verifying the main results, with a
crosswalk file that locates each formal statement and records how it was
checked.}
\end{supplement}

\bibliographystyle{spr-ims-number}
\bibliography{references}

\end{document}